\documentclass[11pt,letterpaper]{article}
\usepackage[T1]{fontenc}
\usepackage{lmodern}
\usepackage{amsmath,amssymb,amsthm}
\usepackage{booktabs,array}
\usepackage[margin=1.04in,headheight=14pt]{geometry}
\usepackage{microtype}
\usepackage[titles]{tocloft}
\usepackage[hidelinks,bookmarksnumbered=true,bookmarksdepth=2]{hyperref}
\hypersetup{
  pdftitle={Positive sectional curvature on S2 x S3 x S2},
  pdfauthor={Kefeng Liu and Hao Xu},
  pdfsubject={All coordinate projections of S2 x S3 x S2}
}
\newtheorem{theorem}{Theorem}[section]
\newtheorem{lemma}[theorem]{Lemma}
\newtheorem{proposition}[theorem]{Proposition}
\allowdisplaybreaks[2]
\title{Positive sectional curvature on \(S^2\times S^3\times S^2\)}

\author{Kefeng Liu\qquad Hao Xu}
\date{}

\begin{document}
\makeatletter
\noindent\begin{minipage}{\textwidth}
\centering
{\LARGE\bfseries\@title\par}
\vspace{10pt}
{\large\@author\par}
\end{minipage}
\makeatother
\par\smallskip
\begin{abstract}
We construct a single metric of strictly positive sectional curvature on
\(S^2\times S^3\times S^2\) for which all three individual coordinate
projections are Riemannian submersions. We give explicit formulas for the target metrics and preserve the
three diagonal blocks of the inverse metric throughout the
deformations. On each of two quaternionic
bundles a Jacobi field identifies a distinguished family of
planes. A variation of the connection and of its trivialization
gives positive curvature on the bundles. After a diagonal quotient
we perturb the mixed entries in two stages, using the geodesic flows
on the two-spheres and the relative quaternion to raise the curvature
of the remaining planes. All four metrics can be taken real analytic.
\end{abstract}

\begingroup
\small
\tableofcontents
\endgroup
\section{Introduction}\label{sec:intro}

Consider the standard smooth seven-manifold
\(M=X\times\mathrm{Sp}(1)\times Y\), where \(X=Y=S^2\)
and \(\mathrm{Sp}(1)=S^3\) is the group of unit quaternions.
Write the product coordinates as \(p,\widehat g,q\) and set
\[
  \pi_X(p,\widehat g,q)=p,\qquad \pi_G(p,\widehat g,q)=\widehat g,\qquad
  \pi_Y(p,\widehat g,q)=q .
\]

\begin{theorem}\label{thm:main}
There is a metric \(g_M\) of strictly positive sectional curvature
on \(M\) for which \(\pi_X,\pi_G,\pi_Y\) are all Riemannian
submersions. All four metrics may be chosen real analytic.
The two-sphere targets can be chosen arbitrarily close to unit round
metrics in \(C^\infty\). The three-sphere target has this property
after rescaling by a constant.
\end{theorem}

The smooth construction yields a family \(g_\delta=Q_{e,\delta}^{-1}\)
with fixed base metrics. For fixed preliminary parameters there
are constants \(c_*,C_*,\delta_*>0\) such that
\[
  c_* \delta^2\ \le\
  \min_{\substack{x\in M\\ \Pi\in\operatorname{Gr}_2(T_xM)}}
           \sec_{g_\delta}(\Pi)
  \ \le\ C_* \delta^2
  \qquad (0<|\delta|<\delta_*).
\]

The fiber over either two-sphere is \(S^2\times S^3\). The fiber
over the three-sphere is \(S^2\times S^2\). In all three cases the
fiber dimension is strictly greater than the base dimension.
The Petersen--Wilhelm conjecture predicted that a nontrivial
Riemannian submersion from a closed positively curved manifold has
fiber dimension strictly smaller than the base dimension
\cite{GR,Jiang,LP}. Here all three submersions reverse that
inequality on the same positively curved manifold. A joint
projection onto two factors would impose an additional condition
on a mixed block, discussed in Section~\ref{sec:joint}.

\subsection{The restriction on the inverse metric}
Let \(Q=g^{-1}\) be an inverse metric, also called a cometric.
A submersion \(\pi:(M,g)\to(X,b)\) is Riemannian if and only if
\begin{equation}\label{eq:basic}
 Q_x(\pi^*\xi,\pi^*\eta)
       = b^{-1}_{\pi(x)}(\xi,\eta),
       \qquad \xi,\eta\in T^*_{\pi(x)}X .
\end{equation}
Indeed the pullbacks are exactly the annihilator of the vertical
space. Raising the index identifies this annihilator isometrically
with the horizontal space. The identity says that the dual of the
restriction of \(d\pi\) to this space is an isometry.

In product coordinates it suffices to prescribe three diagonal
blocks of \(Q\). The construction starts with two bundles carrying
right translations of \(\mathrm{Sp}(1)\) as isometries. A separate
choice of group coordinate on each bundle will be crucial for
the third block. Equations \eqref{eq:base} and \eqref{eq:middle}
give the three target cometrics.

\subsection{The product question and the variation of mixed planes}

Hopf asked whether \(S^2\times S^2\) admits Riemannian
metric of strictly positive sectional curvature. In 1972,
Bourguignon, Deschamps and Sentenac~\cite[\S1.0, p.~277]{BDS72}
recorded this conjecture. For the broader question of which manifolds
admit positive sectional curvature, see Yau's 1982
\emph{Problem Section}~\cite{Yau}. 

The starting difficulty for products is local. A plane spanned by
one vector in each of two distinct factors is flat for the product
metric. Berger's first-variation observation \cite{Berger,BDS72} gives
a global obstruction to improving all these planes at once. It is
useful to recall the argument, since the same second derivatives
appear in the construction below.

Let \(g_X+g_Y\) be a metric on a product of closed manifolds of
positive dimension. For any variation of the inverse metric let \(B\)
be its first derivative at this product. Take unit geodesics
\(\gamma(s),\beta(t)\) in the factors and extend their longitudinal
covectors \(a,b\) by Fermi coordinates. On the product of the two
geodesics the first variation of the mixed curvature is
\[
 \tfrac12\partial_t^2 B(a,a)+\tfrac12\partial_s^2 B(b,b)
                       -\partial_s\partial_t B(a,b).
\]
Indeed the initial mixed plane is tangent to a totally geodesic flat,
so the second fundamental form contributes only in degree two in the
Gauss equation. This also follows directly from \eqref{eq:inverse} below.
Each derivative integrates to zero on the product of the two unit
tangent bundles with their Liouville measures, by invariance under
the two geodesic flows. A continuous nonnegative first variation
must therefore vanish everywhere on the mixed planes.

Bourguignon, Deschamps and Sentenac proved that a compact Riemannian
product without nonzero Killing fields admits no analytic variation
from the product metric into strictly positive sectional curvature
for every sufficiently small positive parameter
\cite[Theorem~7.8]{BDS72}. Their 1973 paper explains exactly where
the fixed-plane calculation can fail. If the first factor is
homogeneous and the second has dimension at least two, their
variation makes the first nonzero derivative positive at each
fixed mixed plane \cite[Theorem~4.1]{BDS73}. For a round
two-sphere as first factor and a positively curved second factor,
they exhibit nearby moving planes that defeat the curvature
improvement for the variations studied there
\cite[\S\S5.5--5.7]{BDS73}. Bourguignon returned to these constructions
in \cite{Bourguignon}.

Strake's work \cite{Strake} explains the related
role of totally geodesic flats. For a totally geodesic flat torus
the integral of the
first curvature variation vanishes by the Gauss equation and
Gauss--Bonnet. In the present problem we will keep all variables
describing the motion of the plane until the relevant quadratic
forms have been estimated.

\subsection{Submersions and two-factor constructions}

O'Neill's submersion equation \cite{ON} and Cheeger's deformation by a
group action \cite{Cheeger} give a way to start with fewer flat planes.
In a Cheeger deformation a compact group with a bi-invariant metric is
introduced as an extra factor and then divided out diagonally.
The curvature of a horizontal plane in the quotient gains a
nonnegative term from the vertical part of the bracket of its lifts.
M\"uter analyzed the planes that remain flat \cite{Muter,Ziller}.
For the diagonal action of \(\mathrm{SO}(3)\) on the round
\(S^2\times S^2\), they are tangent to products of great circles with a
common axis. At a pair of points away from the diagonal and
antidiagonal, the axis is unique up to sign. On those two submanifolds
a circle of choices remains.

Symmetry is useful in producing this initial family of planes,
but there is a restriction on how much of it can survive in
dimension four. Hsiang and Kleiner \cite{HK} proved that a closed
orientable positively curved four-manifold with an effective
isometric circle action is homeomorphic to \(S^4\) or
\(\mathbb{CP}^2\). Since \(b_2(S^2\times S^2)=2\), a positively
curved metric on this product must have finite isometry group.
The situation on the five-dimensional bundle used below is
different, as the full right quaternionic action can be retained.

Several earlier constructions showed how far such methods could go.
Wilking \cite{Wilking} obtained almost positive curvature on
\(\mathbb{RP}^2\times\mathbb{RP}^3\), and hence on its Riemannian
cover \(S^2\times S^3\). Bettiol \cite{Bettiol} deformed the
Cheeger metric on \(S^2\times S^2\) to obtain positive biorthogonal
curvature. In fact, for a prescribed positive separation of planes
in the Grassmannian, his metric makes the average of their two
sectional curvatures positive. Stupovski and Torres \cite{ST}
obtained a related result on \(S^2\times S^3\). For strict positivity
one must also control planes arbitrarily close to the exceptional
ones.

In their landmark work, Brendle and Hung \cite{BH} start at a
Cheeger--M\"uter metric on \(S^2\times S^2\). After minimization over
nearby planes, the quadratic curvature term is positive away from a
distinguished torus. A cubic term has the required sign on that torus.
Fang and Wu \cite{FW} gave a short and elegant second-variation construction. They
modify the inertia of the acting rotation group so that the common
normal moves along a flat. A second derivative of a function of that
normal can then supply curvature where a fixed height fails.
Section~\ref{sec:moment} uses this principle for two separate
geodesic flows. See also~\cite{BQ,CGS,DHL22,LP22,LPDeform,LPRound}.

Guo, Fang and Lu \cite{GFL23} constructed positive curvature on
\(S^2\times S^3\) using a circle bundle over \(S^2\times S^2\).
There the derivative of a tensor along a short circle fiber changes
the second fundamental form of a lifted flat. Their construction on
\(S^3\times S^3\) \cite{GFL33} gives a six-dimensional example with
zero Euler characteristic. Deng, Hu and Li \cite{DHL} used a rotating
quaternionic moment to obtain a second-variation proof for that
product. Ottenburger \cite{Ottenburger} treated circle bundles over
\(S^2\times S^2\) with both Chern coefficients nonzero.

The subsequent work on higher-dimensional sphere products introduced
several useful ways of organizing the curvature calculation. Li and
Petersen \cite{LP}, and independently Liu and Xu \cite{LX} construct positive metrics on \(S^n\times S^n\) for
\(2\le n\le7\) with both projections Riemannian submersions. For \(S^6\times S^6\) and \(S^6\times S^7\)
see also \cite{CGLPS,LX66,LX67,Wulle}.

Li, Petersen and Wulle~\cite{LPW}
constructed a metric of positive sectional curvature on
\(S^{15}\times S^{15}\). They applied successive Cheeger
deformations to the round product, beginning with the diagonal
action of \(\mathrm{SO}(16)\). To analyze the remaining flat planes,
they studied how the associated pairs of great circles project
to \(S^8\) under the octonionic Hopf fibration \(S^7\to S^{15}\to S^8\).
Their curvature estimates for the perturbed metric allow both the
base point and the two-plane to vary.

\subsection{The passage to three factors}

The most direct starting point here is Jiang's construction
\cite{Jiang} on the trivial principal bundle
\(S^2\times\mathrm{Sp}(1)\to S^2\), with the right translations as
its full isometry group. A free isometric action of the unit
quaternions allows us to compare two copies of the bundle. On taking
the diagonal quotient, the two group coordinates leave one relative
quaternion \(g=g_1g_2^{-1}\). The product coordinate \(\widehat g\)
is obtained from \(g\) by changing both trivializations.
The two base points remain independent.
This explains both the topology and the source of the flat planes.

In fact, any two positively curved bundles of this type still give
flat planes on the quotient of their product. Horizontal lifts of
two base geodesics span a horizontal, totally geodesic flat.
To control its perturbations we construct the two bundle metrics
explicitly. Their connections rotate at different speeds. The
difference of these speeds enters the final curvature calculation.

Each bundle metric will have both projections Riemannian in
suitable product coordinates. The quotient construction gives
all three projections, and a correction to the vertical part of
the inverse metric keeps them throughout the subsequent variations.
The proof proceeds in four steps.

\begin{enumerate}
\item In Sections~\ref{sec:base}--\ref{sec:quotient} we construct
the two bundle metrics, prove positivity on all their planes and
couple the horizontal directions by a parameter \(e\). Estimate
\eqref{eq:alignment-cost} controls eight directions in which the
plane can move. The remaining flat planes have matching angular axes.
\item Sections~\ref{sec:variation} and~\ref{sec:shift} analyze the
coefficient of \(\delta^2\) in the second deformation. There are
now two additional variables accounting for motion away from
alignment. An identity shifts the angular and transverse components
of the plane, leaving one scalar estimate on each base.
\item Sections~\ref{sec:data} and~\ref{sec:assembly} specify
the tensors. We show how to obtain two different second derivatives
of a normalized cometric from a single mixed block in the original
coordinates.
\item In Sections~\ref{sec:limits}--\ref{sec:final} the geodesic
flow of the first sphere and two conformal vector fields reduce
the remaining zeros to one pair of orientations on that sphere.
The other sphere's direction remains free. The comparison
quaternion and the motion of this second direction give a positive
lower bound after all plane variations.
\end{enumerate}

The order of parameter choices is part of the construction. Fix
\(\lambda,\kappa\) as in Lemma~\ref{lem:side}, and choose
\begin{equation}\label{eq:order}
 \rho_X,\ h_X,\ \tau\ \text{successively small},\qquad
 \rho_Y,\ e,\ \alpha,\ |\delta|\ \text{successively small}.
\end{equation}
Take the small parameters positive, allowing either sign of
\(\delta\), and impose
\[
      0<h_X\le\rho_X^3,\qquad h_Y=\rho_Y^3,\qquad r=h_Y^{-6}.
\]
For instance, once \(h_X>0\) is fixed and \(\rho_Y\) is sufficiently
small, \(\min(h_X,h_Y)=h_Y\). In particular
\(r\min(h_X,h_Y)^2=h_Y^{-4}\to\infty\). Thus the lower bounds on
\(r\) in Propositions~\ref{prop:bundle} and~\ref{prop:aligned}
are compatible with this choice.
Here \(r\) is an inverse vertical scale. We analyze the variations in reverse order with all preceding
parameters fixed. In particular,
as \(\rho_Y\) tends to zero the scale \(r\) grows at a prescribed
rate. This rate also determines the accuracy needed in a primitive
along the lifted geodesic flow.

\subsection{Curvature in covectors and minimization}\label{sec:calculus}

Let \(Q\) be a cometric, that is, the inverse of a Riemannian
metric \(g\). Write \(Qa\) for the vector associated to a covector
\(a\). We use
\[
 R(U,V)W=\nabla_U\nabla_VW-\nabla_V\nabla_UW-\nabla_{[U,V]}W,
 \qquad
 \mathcal K(a,b)=g\big(R(Qa,Qb)Qb,Qa\big).
\]
For independent covectors the sectional curvature is
\(\mathcal K(a,b)/(Q(a,a)Q(b,b)-Q(a,b)^2)\). Thus cometric
coordinates cover all planes, and at a zero the positivity test is
unchanged by any smooth positive factor. For vectors in Euclidean
coordinates \(uv^t\) denotes the outer product.

\begin{lemma}[Curvature formula in inverse metric coordinates]\label{lem:inverse}
In any coordinate chart let \(a,b\) have constant components. Put
\(U=Qa,\ V=Qb,\ F=Q(a,a),\ G=Q(b,b),\ L=Q(a,b)\) and
\(J_{ab}=D_U(Qb)\), with the analogous conventions for the other
ordered pairs. With ordinary coordinate derivatives we have
\begin{equation}\label{eq:inverse}
\begin{aligned}
\mathcal{K}(a,b)={}&\tfrac12 D^2F(V,V)+\tfrac12 D^2G(U,U)-D^2L(U,V)\\
 &+\tfrac12\{dG(J_{aa})+dF(J_{bb})-dL(J_{ab}+J_{ba})\}\\
 &+\tfrac14\{ Q(dL,dL)-Q(dF,dG)-3g(J_{ab}-J_{ba},J_{ab}-J_{ba})\}.
\end{aligned}
\end{equation}
\end{lemma}

\begin{proof}
This is a form of Mario's formula \cite{MMM}, in the closed
one-form version of \cite[Theorem~2.2]{MMM2}. Locally \(U,V\)
are gradients, so symmetry of the Hessians gives
\[
 2\nabla_U V=Q\,dL+[U,V],\qquad
 2\nabla_U U=Q\,dF,\qquad 2\nabla_V V=Q\,dG .
\]
Write \(B=[U,V]\). Differentiating the scalar products in the
definition of \(R\) gives
\[
\begin{aligned}
 \mathcal K={}&\tfrac12 U^2G-V(UL-\tfrac12 VF)
 -g(\nabla_V V,\nabla_U U)\\
 &+g(\nabla_U V,\nabla_V U)-g(\nabla_U V,B).
\end{aligned}
\]
Here the last term uses \(g(\nabla_B V,U)=g(\nabla_U V,B)\).
Upon substitution the terms containing \(dL(B)\) combine with
\(-VU L\) to give \(-\tfrac12(VU+UV)L\).
The remaining quadratic terms give the last line of \eqref{eq:inverse} because
\(B=J_{ab}-J_{ba}\). Expanding the iterated derivatives gives the
first two lines. We will need the bracket square even in the limit
of a small vertical scale.
\end{proof}

\begin{lemma}[Minimization near a family of zeros]\label{lem:compact}
Let \(F_t\) be smooth in a real parameter and in the points of a
compact manifold. Suppose \(F_0\ge0\) has a smooth compact zero
set \(Z\), the Hessian is positive definite normal to \(Z\), and
\(\partial_t F_t|_{t=0}=0\) on \(Z\). In normal coordinates \(y\)
along \(Z\), write the terms of total degree two in \((y,t)\) as
\[
 M_z(y)+tL_z(y)+t^2 C_z,\qquad z\in Z,
 \qquad \mu(z)=\min_y\{M_z(y)+L_z(y)+C_z\}.
\]
\begin{enumerate}
\item If \(\mu>0\), then \(F_t\ge c t^2\) for all sufficiently small
\(|t|\) and some \(c>0\).
\item Suppose \(\mu\ge0\) vanishes precisely on a compact
submanifold \(Z'\subset Z\) with positive normal Hessian in \(Z\).
Suppose also that \(F_t\) and its spatial differential vanish on
\(Z'\) for all small \(t\). Then for small nonzero \(t\) the
function \(F_t\) is nonnegative with zero set \(Z'\) and has positive
normal Hessian there.
\end{enumerate}
\end{lemma}

\begin{proof}
In the first case the homogeneous quadratic form in \((y,t)\) is
positive definite. For \(t\ne0\) divide by \(t^2\) and replace \(y\)
by \(y/t\). For \(t=0\) use the hypothesis on \(M_z\).
The minimum on the compact unit normal sphere bundle with the extra
real coordinate is positive. Taylor's formula absorbs the uniform
remainder of order three on a neighborhood of \(Z\).
The complement is compact and \(F_0\) is positive there.

For the second case solve \(\partial_y F_t=0\) by the implicit
function theorem. The solution \(y_t(z)\) is the unique local
minimum in each sufficiently small fiber disk, with \(y_0(z)=0\).
The minimized value and its first parameter derivative vanish at zero.
Taylor's formula with integral remainder gives
\[
 F_t(z,y_t(z))=t^2\big(\mu(z)+t\,R(z,t)\big)
\]
with \(R\) smooth. In particular the quotient by \(t^2\) converges
in \(C^2\). On \(Z'\) the minimum occurs at \(y=0\) and both its
value and differential vanish. Taylor expansion transverse to \(Z'\)
in \(Z\), followed by compactness away from \(Z'\), proves the
assertion for the minimized value. In coordinates \(y-y_t(z)\)
the mixed Hessian of the minimum with the fiber variables is zero.
Strict convexity in those variables gives the full normal assertion.
\end{proof}

Two observations allow us to use this lemma in plane coordinates.
The argument is local along \(Z\) and hence applies on a finite
collection of charts, including charts on finite covers of \(Z\).
Also \(d_{x,t}F(z,0)=0\) along \(Z\times\{0\}\). Differentiating
this equality along \(Z\) shows that the full Hessian annihilates
\(T_z Z\times\{0\}\) in either entry. Thus any complement to
\(T_zZ\) gives the same quadratic test after the associated
linear change of variables. A smooth positive factor multiplies
this test by its value at \((z,0)\). In particular we may use the
numerator in one chart and the sectional curvature in another.

We record how to handle a noncompact vector space of auxiliary
variables \(u\). Suppose that the function, over a compact space
of flags \(z\), has the form
\[
 F(z,u)=u^tA(z)u+2b(z)^tu+c(z),\qquad A(z)\ge d I,\quad d>0.
\]
All statements are local in orthonormal frames of a vector bundle.
Writing \(u_0=-A^{-1}b\) and \(\nu=c-b^tA^{-1}b\), we have
\[
 F(z,u)=(u-u_0)^tA(z)(u-u_0)+\nu(z).
\]
Under \(C^2\) convergence of the coefficients to such a function,
the quadratic part stays at least \(dI/2\), the minimizers remain
in a fixed disk, and \(u_0,\nu\) converge in \(C^2\). In the
coordinates \((z,u-u_0(z))\) the Hessian at a critical point on
the minimizing graph is block diagonal with blocks
\(\operatorname{Hess}\nu\) and \(2A\). This justifies applying
Lemma~\ref{lem:compact} after minimization. Equivalently one may
work in the interior of a fixed compact disk containing all the
minimizers.

We will also use a consequence of Taylor's formula. Suppose
nonnegative \(F\) has a compact smooth zero set with positive
normal Hessian, and \(F_j\to F\) in \(C^2\) on a compact domain.
If every \(F_j\) has value and differential zero on that set,
then for large \(j\) it has the same sign and zero set and has
positive normal Hessian there. Indeed a common lower bound on the
second normal derivatives on a small tube gives the claim there by
integration twice. Off the tube use the positive minimum of \(F\).

\

\noindent\textbf{Acknowledgements.}
We thank Yunhui Wu for may helpful discussions.

\medskip
\noindent{\bf Disclosure of AI assistance.}
GPT was used as an assistive tool for literature search
and proof development.
The authors take full responsibility for all content of this paper.

\section{The base spheres and their angular connections}\label{sec:base}

\subsection{Geodesics and their angular momenta}

Let \(X\) and \(Y\) be unit spheres in separate oriented copies of
\(\mathbb R^3\). In a formula on one sphere write \(p\) for its
position, \(\rho=\rho_X\) or \(\rho_Y\), and let
\(\Pi_p=I-pp^t\) denote Euclidean tangent projection. Set
\begin{equation}\label{eq:base}
\begin{gathered}
 A_0=\operatorname{diag}(-1,0,1),\quad (a_1,a_2,a_3)=(-1,0,1),
 \qquad A=-\rho A_0,\qquad 0<\rho<1/2,\\
 D_p=\Pi_p A|_{p^\perp},\qquad B_p=I+D_p,\qquad
              g_\rho^{-1}(\xi,\xi)=|B_p\xi|^2 .
\end{gathered}
\end{equation}
Here and below a covector on the sphere is represented by its
Euclidean dual in \(p^\perp\). The matrix \(B_p\) is positive
definite. Write \(J\) for positive rotation by \(\pi/2\) in
\(g_\rho\). Define the angular isometry
\[
 I_p(b)=p\times B_p^{-1}b,\qquad
 I_p(Jb)=p\times I_p(b).
\]
Together with the map \(t\mapsto tp\) on a trivial line this is a
global oriented orthogonal trivialization of \(TS^2\oplus\mathbb R\).
On a unit geodesic with velocity \(b\) and covector \(\xi=b^\flat\)
put
\[
       n=I_p(b)=p\times B_p\xi,\qquad
       x=p\times n,\qquad b=-B_p x,\qquad Jb=B_p n.
\]
The unit flags are precisely the pairs of perpendicular unit vectors
\(p,n\), independently of \(\rho\). We use \(N=n\) in physical
coordinates when regarding the direction as an angular momentum.
An angular variable in a moving frame may have very different
derivatives.

\begin{lemma}\label{lem:base}
In physical coordinates the geodesic equations are
\begin{equation}\label{eq:motion}
 p'=-B_p x,\qquad n'=n\times A n=\rho W(n),\qquad
 W(n)=(A_0 n)\times n .
\end{equation}
With \(K\) the Gaussian curvature and \(f(p)=p^t A_0p\), one has
\begin{equation}\label{eq:base-curvature}
 Jb=B_p n,\qquad K(p)=1+4\rho f(p)+O(\rho^2).
\end{equation}
The estimates hold with any fixed number of derivatives.
\end{lemma}
\begin{proof}
Use \(\nabla^0\) for the round connection. Put \(v_0=B_p^{-1}b\),
so \(\xi=B_p^{-1}v_0\). On tangent vectors \(w,d\),
\[
         (\nabla^0_w B)d=-(p\cdot A d)w-(w\cdot d)\Pi_p A p.
\]
This follows by differentiating the tangent projection and a
round-parallel extension of \(d\). Varying
\(|B_p^{-1}b|^2/2\) in the direction \(w\) gives the Euler--Lagrange
equation \((\nabla_s^0\xi)\cdot w=-\xi\cdot(\nabla_w^0 B)v_0\).
Indeed the velocity variation pairs with \(\xi\), and integration
by parts gives the left side. Consequently
\[
 \nabla_s^0 v_0=(\nabla_b^0 B)\xi+B_p\nabla_s^0\xi
          =-\Pi_p A p+(p\cdot A v_0)v_0=-(p\cdot A n)n.
\]
Differentiate \(n=p\times v_0\) to get
\(n'=(x\cdot A n)p-(p\cdot A n)x\), as asserted.

The first derivative of \(g_\rho\) at zero is
\(2A_0|_{T_pS^2}=\nabla^2 f+2f g_0\), with the round Hessian.
The Hessian term is the Lie derivative by \(\nabla f/2\) and has
zero effect on the constant curvature. For the conformal term use
\(K_{e^{2u}g_0}=e^{-2u}(1-\Delta_{g_0}u)\) and
\(\Delta_{g_0} f=-6f\). The first variation is \(4f\).
Smooth parameter dependence proves the derivative estimates.
\end{proof}

Each of the six equilibria \(n=\pm e_i\) of the momentum flow
gives an oriented geodesic \(p_i=0\), called an axis \(i\) circle.
The other two components of \(n\) are transverse coordinates on
the flag space there, since \((p,n)\mapsto n\) is a circle bundle.
On this circle the positive angular speed
in the chosen orientation is
\[
    s_i(p)=1+x\cdot A x=1+\rho(a_i+f(p)).
\]
Its period in unit geodesic time is \(2\pi/\omega_i\), where
\[
       \omega_i=\sqrt{(1-\rho a_j)(1-\rho a_k)},\qquad
                         \{i,j,k\}=\{1,2,3\}.
\]
Indeed \(s_i\) has the form
\((1-\rho a_j)\cos^2\theta+(1-\rho a_k)\sin^2\theta\)
up to a phase change. Integrating its reciprocal using
\(\tan\theta\) on a quadrant gives the stated period.

\subsection{A Jacobi field along every geodesic}
Put
\begin{equation}\label{eq:jacobi-field}
 \ell=n\cdot A n,\quad t_A=x\cdot A n,\quad
 u_n=p\cdot A n,\quad u_x=p\cdot A x,\quad
 \gamma^0=c+\operatorname{tr}D_p=c+\rho f(p).
\end{equation}
Here \(c\) is a constant. The notation \(t_A\) denotes a scalar,
independent of the geodesic time \(t\) on the other sphere.
We claim that
\begin{equation}\label{eq:jacobi-ode}
 \ell'=0,\qquad t_A'=(1+\ell)u_n+t_A u_x
           =-\tfrac12 d\gamma^0(Jb),\qquad t_A''+K t_A=0.
\end{equation}
The first two assertions follow from \eqref{eq:motion},
\(x'=(1+x\cdot A x)p+u_n n\) in physical coordinates and
\(Jb=B_p n\). For the last assertion define the symmetric tensor
\(L(b,d)=I_p(b)\cdot A I_p(d)\). The first identity makes it a
Killing tensor. Indeed \((\nabla_bL)(b,b)=0\) for every \(b\).
By polarization
\[
 (\nabla_{Jb}L)(b,b)=-2(\nabla_b L)(b,Jb)=-2t_A'.
\]
For a perpendicular Jacobi field \(yJb\), differentiating the
first integral in the corresponding geodesic variation shows that
\(-2t_A'y+2t_A y'\) is constant. Since \(y''=-Ky\) and \(y\)
may be prescribed at a point, this proves the last assertion.

For a direct check on the curvature, put \(s_A=x\cdot A x\).
Since \(p\cdot A p=-\ell-s_A\), differentiation in the physical
frame gives
\[
 \begin{aligned}
 u_n'&=-(1+2\ell+2s_A)t_A-u_n u_x,\\
 u_x'&=-(1+s_A)(\ell+2s_A)-t_A^2+u_n^2 .
 \end{aligned}
\]
Substitute these identities in the derivative of
\(t_A'=(1+\ell)u_n+t_Au_x\). Comparison with \eqref{eq:jacobi-ode}
gives
\[
 \begin{aligned}
 K&=(1+\ell)(1+2\ell+2s_A)+(1+s_A)(\ell+2s_A)
                  +t_A^2-u_n^2-u_x^2\\
  &=1-4p\cdot A p+3(p\cdot A p)^2+\tfrac12\operatorname{tr}(A^2)
                                               -2|A p|^2 .
 \end{aligned}
\]
In the second equality expand the trace in the frame \(n,x,p\).
The comparison first holds where \(t_A\ne0\). This is dense for
\(\rho>0\), since \(t_A\) is a nonzero real analytic function
on the connected space of unit flags. Continuity gives the formula
on the remaining flags, including the axis circles.

\subsection{A connection in the angular frame}

Let \(\nabla\) be the Levi-Civita connection of \(g_\rho\).
For a function \(k\) on the base define a metric connection
on the trivial three-plane bundle by
\begin{equation}\label{eq:connection}
D_b I(c)=I(\nabla_b c)+k\langle Jb,c\rangle p,\qquad
 D_b p=-k I(Jb).
\end{equation}
The mixed terms cancel when we differentiate the inner product of
\(I(c)\) and \(p\), which verifies compatibility. Along a geodesic
with \(n=I(b)\) and \(x=p\times n=I(Jb)\) we have, in a
\(D\)-parallel frame,
\begin{equation}\label{eq:transport}
n'=0,\qquad p'=-kx,\qquad x'=kp .
\end{equation}
Equation \eqref{eq:motion} describes the physical position in the fixed copy of
\(\mathbb R^3\). Equation \eqref{eq:transport} describes the components of the same
normal in a parallel frame. For example a physical height is
differentiated by \eqref{eq:motion}, while a vector paired with a fixed angular
covector in a parallel frame is differentiated by \eqref{eq:transport}.

\begin{lemma}\label{lem:gauge}
Let \((s,w)\) be oriented Fermi coordinates along this geodesic,
with \(\partial_w=Jb\) at \(w=0\). There the curvature
\(R^D(\partial_s,\partial_w)\) is cross product with the vector
\begin{equation}\label{eq:connection-curvature}
(k^2-K)p+k_s x-k_w n .
\end{equation}
In a gauge obtained by extending the parallel frame along the
transverse geodesics by parallel transport, the connection component
in \(w\) vanishes and the component in \(s\) equals minus \(w\)
times the cross product in \eqref{eq:connection-curvature} up to \(O(w^2)\).
\end{lemma}
\begin{proof}
Apply \eqref{eq:connection} twice at \(w=0\). The intrinsic curvature contributes
\(-Kx\) to \(R^D(b,Jb)n\). The normal terms contribute \(k^2x-k_s p\).
Similarly \(R^D(b,Jb)p=k_s n+k_w x\). These two values determine
the skew endomorphism and give \eqref{eq:connection-curvature}. In the stated gauge the curvature
matrix is \(-\partial_w A_s\) and \(A_s(s,0)=0\), proving the
expansion. We will also use the Fermi cometric entries
\[
 g_\rho^{ss}=1+Kw^2+O(w^3),\qquad
 g_\rho^{sw}=0,\qquad g_\rho^{ww}=1 .
\]
Indeed the length function of the longitudinal Jacobi field has
initial value one, first derivative zero and second derivative
\(-K\).
\end{proof}

In the physical frame write \(D_b=\partial_b-[\chi(b)]_\times\),
where \([v]_\times w=v\times w\). For \(k=\gamma^0+h\psi\),
a calculation we will need is
\begin{equation}\label{eq:chi}
         \chi(b)=(M_0-h\psi I)n,\qquad
                  M_0=(1-c)I-A .
\end{equation}
In fact \(n'=\chi(b)\times n\) follows from \eqref{eq:motion}.
The other identity determining the skew endomorphism is
\[
       \chi(b)\times p=b+kx
         =-t_A n+(k-1-x\cdot A x)x.
\]
Using \(k=c+\ell+x\cdot A x+h\psi\) proves \eqref{eq:chi}.

\subsection{Conformal fields on the two spheres}\label{sec:conformal}

For a conformal field \(V\) on an oriented surface write
\(\nabla_b V=\phi b+\psi Jb\). The two scalar functions here
are half the divergence and half the oriented curl, respectively.
On a unit geodesic set \(a=\langle V,b\rangle\), with tangent \(b\).
Then
\begin{equation}\label{eq:conformal-jacobi}
                a'=\phi,\qquad a''+K a=d\psi(Jb).
\end{equation}
Indeed the \(Jb\) component of \(R(b,Jb)V\) is
\(d\phi(b)-d\psi(Jb)=-K a\). The first derivative \(a'\) is
independent of the direction at a given point. This will permit
one scalar geodesic derivative to occur in a linear angular map.

\begin{lemma}\label{lem:conformal}
On each sphere, with \(\rho\) sufficiently small and positive,
there are conformal fields \(V_1,V_2,V_3,V_H\) with curl coefficients
\[
      \psi_i=p_i+O(\rho)\quad (1\le i\le3),\qquad
      \psi_H=p_1p_2+O(\rho).
\]
The estimates hold in every fixed differentiability order used below.
The function \(\psi_i\) is odd in \(p_i\) and even in the other
coordinates. The function \(\psi_H\) is odd in \(p_1,p_2\)
separately and even in \(p_3\). Along the equator \(p_3=0\)
the fields \(V_1,V_2,V_H\) are normal to that circle.
\end{lemma}

\begin{proof}
Let \(g_0\) be the round metric and \(f(p)=p^tA_0p\).
By the variation in Lemma~\ref{lem:base}, if \(\Phi_\rho\)
is the time-\(\rho\) flow of \(\nabla^{g_0}f/2\), then
\[
        g_\rho=\Phi_\rho^*(e^{2\rho f}g_0)+O(\rho^2).
\]
We first explain why the pullback of a round conformal field
can be corrected by \(O(\rho^2)\) to one for \(g_\rho\).
For a metric \(b\) let \(\mathcal P_b W\) be the trace-free part
of the Lie derivative \(\mathcal L_W b\). Its symbol is invertible
in dimension two. For a unit covector in the first coordinate
direction the symbol has independent entries \(W_1,W_2\) in
positions \(11,12\).

The adjoint kernel for \(g_0\) consists of divergence-free,
trace-free symmetric tensors. Such a tensor \(T\) is Codazzi,
as the two Codazzi equations in an orthonormal frame are exactly
the divergence equations after using the trace condition.
Commuting derivatives gives
\[
 \nabla^a\nabla_a T_{ij}=\nabla^a\nabla_i T_{aj}
       =[\nabla^a,\nabla_i]T_{aj}=2T_{ij}
\]
on the unit sphere. Integration against \(T\) gives \(T=0\).
By the elliptic Fredholm alternative, \(\mathcal P_{g_0}\) on
the \(L^2(g_0)\)-orthogonal complement of its kernel is an
isomorphism onto the trace-free tensors, for example from
\(H^{m+1}\) to \(H^m\). Identify the nearby target spaces by
round trace-free projection. The restriction to this same
complement remains invertible with bounded inverse for small
\(\rho\), by operator norm continuity. Elliptic regularity
gives smooth solutions. The same argument at higher orders
and Sobolev embedding give the stated smooth estimates.
At every fixed order the inverse depends smoothly on \(\rho\)
near zero, by smoothness of inversion on the open set of
invertible bounded operators. The inverses at different orders
agree by uniqueness. Thus the corrected rotation fields below
are smooth at \(\rho=0\) in all the fixed norms used in the proof.

Apply this inverse to subtract the conformal defect of
\(\Phi_\rho^*W\), which is \(O(\rho^2)\) for every fixed round
conformal field \(W\). All operations commute with each coordinate
reflection because these preserve \(g_0,f,g_\rho\). Thus the
corrected field has the same transformation law as \(W\).
For \(V_i\) take \(W=e_i\times p\). Its round curl coefficient is
\(p_i\). For \(V_H\), first take \(W=\nabla^{g_0}p_3\), then divide
the corrected field by \(2\rho\). Under \(g_0\mapsto e^{2\rho f}g_0\)
the curl coefficient of \(W\) changes by
\(-\rho\,df(JW)\), as follows from the conformal connection
formula. Here the round curl coefficient is zero,
\(JW=p\times e_3=(p_2,-p_1,0)\), and
\(-df(JW)=2p_1p_2\). The pullback and the \(O(\rho^2)\)
correction give the stated result after division. In particular
the curl coefficient after division has bounded derivatives in
every fixed order. The field \(V_H\) itself can have size
\(O(\rho^{-1})\). We use this field only on \(X\), and keep
\(\rho_X>0\) fixed when making \(\tau\) small.

For a diagonal reflection matrix \(D\), a rotation field
\(e_i\times p\) transforms by \((\det D)D_{ii}\), and
\(\nabla^{g_0}p_3\) transforms by \(D_{33}\).
The curl coefficient acquires one additional factor \(\det D\).
This proves the parity assertions. At points fixed by reflection
in \(p_3=0\), the three indicated fields have eigenvalue \(-1\)
for that reflection, which proves their normality.
\end{proof}

\subsection{The speeds and sign convention}

Let \(u=(1,1,0)\), \(v=(1,1,1)\). For a constant \(w\in\mathbb R^3\)
write \(V[w]=\sum_i w_i V_i\), \(\chi_w=\sum_i w_i\psi_i\).
Use the following choices of \(c\) and of the function in
\eqref{eq:connection} on the two spheres.
\begin{equation}\label{eq:speeds}
 \begin{aligned}
       c_X&=1+\rho_X-2\omega_3/3,&\qquad
       k&=c_X+\rho_X f(p)+h_X\chi_v(p),\\
       c_Y&=1/2,& l&=c_Y+\rho_Y f(q)+h_Y\chi_v(q).
 \end{aligned}
\end{equation}
Here \(\omega_3\) uses \(\rho_X\). In single-sphere formulas
put \(\gamma=k,l\), respectively, and \(\gamma^0=\gamma|_{h=0}\).
The limiting constants are denoted by \(j=1/3,1/2\), respectively.
We also use \(k_0=1/3,\ l_0=1/2\) for the limiting speeds.
For \(a=u,v\) define a linear functional on tangent angular inputs
\begin{equation}\label{eq:heights}
 d(a)=\sigma\,d\chi_a(Jb),\qquad
          \sigma=-1\text{ on }X,\quad \sigma=1\text{ on }Y.
\end{equation}
We call \(f_\sigma\) the signed curvature vector and use \(f^0\)
for its value at \(h=0\).

When the input needs to be displayed we write \(d(a)[n]\).
We use \(d(a)^\sharp\) for the Euclidean dual of this angular
functional. All linear functionals of \(n\) are extended by zero
on the normal before taking their Euclidean duals.

The relative quaternion on the quotient uses the inverse of the
second group element. Accordingly we use the vector in \eqref{eq:connection-curvature} on
\(X\) and its negative on \(Y\). Both signed vectors are given by
\begin{equation}\label{eq:signed-curvature}
 \begin{gathered}
 f_\sigma=\sigma\big((K-\gamma^2)p-\gamma' x+d\gamma(Jb)n\big),\\
 \mathfrak t=-\sigma t_A,\qquad
             f_\sigma\cdot n=2\mathfrak t'+h d(v).
 \end{gathered}
\end{equation}
For a single bundle the sign on \(Y\) amounts to negating the
vertical covector in the curvature calculation. The second identity
follows from \eqref{eq:jacobi-ode}.

The vector \(f_\sigma\) itself is independent of the flag direction
at a point. Indeed, \(-\gamma' x+d\gamma(Jb)n=-I_p(J\nabla\gamma)\),
and \(f_\sigma\) represents the signed curvature on a positively
oriented orthonormal basis. This fact will be used when a formula
involving \(f_\sigma\) is extended to a tensor.

\section{Redistribution on the momentum sphere}\label{sec:moment}

A single height has zero transverse derivative for a circle of
momenta on the round sphere. For the cometric \eqref{eq:base} we can add a
second derivative along the momentum flow. We need the resulting
estimate to hold for every linear combination of two heights,
including combinations that vanish on an equilibrium axis.

Write \(N=(X_1,X_2,X_3)\) in the fixed physical coordinates. In this
section \(W\) denotes differentiation by the vector field in \eqref{eq:motion}.
Thus
\[
 W=(-X_2X_3,\,2X_1X_3,\,-X_1X_2).
\]

Write \((x,y,z)=(X_3,X_2,X_1)\) temporarily, and set
\[
 F_1=x+y+z,\qquad F_2=y+z,\qquad
 P=x^2y^2+y^2z^2+z^2x^2 .
\]

On \(1/2\le |N|\le 2\), the function \(P\) is comparable to the
squared distance to the union of the coordinate axes. To see this,
take the largest coordinate in absolute value. The two products
involving its square control the squares of the other two coordinates.

For \(a=\eta,\ b=\eta+\zeta\) set
\[
 F=\eta F_1+\zeta F_2=ax+b(y+z),\qquad
 \Psi=\tfrac14 a^2 x^2-b^2(y^2+yz)+abx(z-y).
\]
Define three quadratic forms in \(N\) by the identity in \(\eta,\zeta\)
\begin{equation}\label{eq:corrections}
 \eta^2 T_{11}+2\eta\zeta T_{12}+\zeta^2 T_{22}
            =\frac{\kappa}{\rho^2}(F^2+\lambda\Psi) .
\end{equation}
Here \(\lambda,\kappa>0\) are small constants chosen in that order.

The permutation of the first and third coordinates leaves the
formula \(W=(-yz,2xz,-xy)\) unchanged. We will use
\[
             T_{22}=\frac{\kappa}{\rho^2}
               \big((y+z)^2-\lambda(y^2+yz)\big) .
\]
This form vanishes to second order at the third physical axis.

Here \(N=n\) in physical coordinates. The functionals
\(x,y,z,F_1,F_2\) and their Euclidean duals in the next display
are on all of \(\mathbb R^3\). In particular their representing
vectors are constant in this frame.
Use \(T_{11}\) also for its symmetric matrix. For \(T_{12}\)
choose the ordered representative
\begin{equation}\label{eq:unsymmetrized}
 T_{12}n=\frac{\kappa}{\rho^2}
 \Big(F_1^\sharp(y+z)+\lambda\big(-y^\sharp y
 -\tfrac12(y^\sharp z+z^\sharp y)+\tfrac12 x^\sharp(z-y)\big)\Big).
\end{equation}
Thus \(n\cdot T_{12}n=T_{12}(N)\) by extracting the coefficient
of \(2\eta\zeta\). This choice gives the vector identity
\begin{equation}\label{eq:parallel}
          (T_{12}+\eta T_{11})n=0
          \qquad\text{along axis }i\text{ when }\eta=-u_i .
\end{equation}

On the first two axes \(x=0\) and \(\eta=-1\). The vector
in \eqref{eq:unsymmetrized} then equals \(T_{11}n\) by applying
the symmetric matrix of
\(F_1^2+\lambda(x^2/4-y^2-yz+x(z-y))\) to \(n\).
On the third axis \(y=z=0\) and \(\eta=0\).
In the next lemma the order of the axes refers to the temporary
coordinates \(x,y,z\).

\begin{lemma}\label{lem:poly}
On the annulus \(1/2\le |N|\le 2\) and \(a^2+b^2=1\), there are
\(\lambda,c_0>0\) such that
\begin{equation}\label{eq:poly}
 F^2+(WF)^2+\tfrac{\lambda}{2}W^2\Psi\ \ge\ c_0(F^2+P).
\end{equation}
Here \(W\) differentiates only the momentum.
\end{lemma}
\begin{proof}
First impose both \(F=0\) and \(WF=0\), with \(P>0\).
The two rows
\[
             (x,y+z),\qquad(-yz,x(2z-y))
\]
annihilate \((a,b)^t\). Their determinant condition reads
\[
                 x^2(y-2z)=yz(y+z).
\]
If \(z=0\), this forces \(P=0\). Otherwise write \(t=y/z\).
Then
\[
 \frac{x^2}{z^2}=\frac{t(t+1)}{t-2},\qquad
 t\in[-1,0]\ \text{or}\ t>2 .
\]
Except at \(t=-1\), \((a,b)\) is proportional to \((y+z,-x)\).
Differentiating \(\Psi\) with \(a,b\) held fixed and only then
making these substitutions gives
\begin{equation}\label{eq:ratio}
 \frac{W^2\Psi}{(a^2+b^2)P}
  =\frac{3t^5-7t^4+12t^3+26t^2+18t-4}
         {2(t^2-2)(t^3+2t^2-t+1)} .
\end{equation}
For example this follows by using \(W^2(x^2)=
2(x^2y^2-2x^2z^2+y^2z^2)\) and
\[
\begin{aligned}
 W^2(y^2)&=-2W^2(x^2),&
 W^2(yz)&=-yz(8x^2-y^2+2z^2),\\
 W^2(xy)&=-xy(2x^2-y^2+8z^2),&
 W^2(xz)&=-2xz(x^2-2y^2+z^2).
\end{aligned}
\]
At \(t=-1\) one has \(x=a=0\), and direct substitution in
\(W^2\Psi/((a^2+b^2)P)\) gives \(3\), in agreement with the formula.

The ratio is bounded below by a strictly positive constant.
For \(t=2+w\) with \(w\ge0\), the numerator becomes
\[
        3w^5+23w^4+76w^3+170w^2+282w+216.
\]
For \(t=-w/(1+w)\), multiplication of the numerator by
\(-(1+w)^5\) gives
\[
        18w^5+45w^4+82w^3+86w^2+38w+4 .
\]
The denominator has the same sign as the numerator on each interval,
and the limits at the endpoints, including infinity, are positive.

It remains to check the estimate when the joint zero set of \(F,WF\)
meets the axes. Denote the set \(P=F=0\) on the normalized parameter
space by \(D\). At the first axis \(a=0\), and at the other two
\(b=0\). The differentials of \(F,WF\) are independent there.
Indeed the \(a\) or \(b\) variation on the unit circle gives a nonzero
derivative of \(F\) and zero derivative of \(WF\). In the two
transverse momentum coordinates the differential of \(WF\) is
respectively
\[
      bx(2\,dz-dy),\qquad -ay\,dz,\qquad -az\,dy .
\]
Consequently their joint zero set is smooth near \(D\).
The function \(F^2+P\) is comparable to squared distance to \(D\)
there. The constant and linear terms of \(W^2\Psi\) vanish on \(D\)
by the displayed monomial formulas, including the factors \(a,b\).

On the normal space of \(D\), the quadratic term of
\(F^2+(WF)^2\) is nonnegative. Its kernel consists of vectors tangent
to the joint zero set. Any such vector is realized by a curve in that
set by the rank computation. Along a curve with nonzero normal
derivative, \(P\) has strictly positive quadratic term, because
\(F=0\) on the curve. Thus \eqref{eq:ratio} shows that the quadratic
term of \(W^2\Psi\) is positive definite on this kernel. The same
argument at the boundary of the annulus uses a slightly larger
annulus.

For clarity, divide both \(F^2+(WF)^2\) and \(W^2\Psi\) by
\(F^2+P\) off \(D\). In local normal coordinates \(u=r_1\theta\)
about \(D\), the ratios extend continuously to \(r_1=0\) for
\(|\theta|=1\) by the quadratic terms just computed. The first ratio
is nonnegative and the second is strictly positive where the first
vanishes, including at \(r_1=0\). Compactness of these charts and
of the complement proves \eqref{eq:poly} for small \(\lambda>0\).
\end{proof}

\begin{lemma}\label{lem:redistribution}
For every fixed \(c>0\) we can choose \(\lambda,\kappa>0\)
so that for all real \(\eta,\zeta\), with \(F=\eta F_1+\zeta F_2\),
\begin{equation}\label{eq:redistribution}
c F^2+\tfrac12(\eta^2T_{11}+2\eta\zeta T_{12}+\zeta^2T_{22})''
 \ \ge\ c_1\big(F^2+(\eta^2+\zeta^2)P\big),
\end{equation}
where \(c_1>0\) is independent of small \(\rho\) and the double prime
is the second derivative in unit geodesic time.
\end{lemma}
\begin{proof}
By \eqref{eq:motion} the second derivative term in \eqref{eq:redistribution}
is exactly
\[
    \kappa\big((WF)^2+F W^2F+\tfrac{\lambda}{2}W^2\Psi\big).
\]
Apply Lemma~\ref{lem:poly} by homogeneity, using that
\(a^2+b^2\) and \(\eta^2+\zeta^2\) are comparable. Also
\(|W^2F|\le C\sqrt{\eta^2+\zeta^2}\sqrt P\), since \(W\)
vanishes on the axes. The error \(\kappa |F W^2 F|\) is at most
\(c F^2/4+C(c)\kappa^2(\eta^2+\zeta^2)P\). A sufficiently small
\(\kappa>0\) leaves a positive fraction of both terms in
\eqref{eq:redistribution}.
\end{proof}

\section{Positive curvature on the two quaternionic bundles}\label{sec:bundles}

In the trivialization of Section~\ref{sec:base}, the bundle of
oriented orthonormal frames of the three-plane bundle has the
fiberwise double cover \(S^2\times\mathrm{Sp}(1)\).
We use the lifted connection \eqref{eq:connection}. Identify a vertical velocity at
\(g\) with \(2\dot g g^{-1}\in\operatorname{Im}\mathbb H=\mathbb R^3\).
In these units the map \(g\mapsto\operatorname{Ad}_g\) differentiates
to the cross product. The Euclidean angular inner product gives the
bi-invariant metric of curvature \(1/4\), since for orthonormal
angular vectors the bracket has length one.

Use the connection splitting of vectors and its dual splitting of
covectors. On a side \(i=X,Y\), use \eqref{eq:base} for the horizontal
block and take the mixed block to be zero. We now choose the
vertical block \(R_i\) so that a second projection is Riemannian.
We will use two group coordinates on each bundle. The coordinate
\(g_i\) refers to the trivialization given by \(I_p\) and the
normal \(p\). The coordinate \(\widehat g_i\) is defined below.

\subsection{The group coordinates and the prescribed group metric}

For the moment suppress the index \(i\). Put \(V=V[v]\) from
Section~\ref{sec:base} and write \(\nabla_b V=\phi b+\psi Jb\),
so that \(\psi=\chi_v\). Define
\[
  C_g=-I_p(JV),\quad
  L_h(p)=\exp(h C_g(p)/2)\in\mathrm{Sp}(1),\qquad
  H_h=\operatorname{Ad}_{L_h},\qquad
  \widehat g_i=L_h(p)g_i .
\]
Here \(C_g\) is an imaginary quaternion. The two angular coordinates
of a vertical tangent vector differ by \(H_h\). The horizontal lift
of \(b\) has angular velocity \(H_h\mathcal U_h(n)\) in the
\(\widehat g_i\) coordinate, where
\begin{equation}\label{eq:lifted-velocity}
   \mathcal U_h(n)=(M_0-h\psi I)n+2L_h^{-1} dL_h(b),
                       \qquad n=I_p(b).
\end{equation}
This follows from \eqref{eq:chi} by differentiating \(L_h g_i\).
For fixed \(p\) extend this linear map from \(p^\perp\) to the
whole angular space by \(\mathcal U_h(p)=0\).
Define symmetric matrices in the fixed spatial frame by
\begin{equation}\label{eq:vertical-cometric}
 \begin{aligned}
  \mathcal P_h&=\big(r/2+(1-c)^2\big)I-(2-c)A+h^2 T_{11},\\
  R_h&=H_h^t\mathcal P_h H_h-\mathcal U_h\mathcal U_h^t .
 \end{aligned}
\end{equation}
In this formula \(T_{11}\) is the constant matrix in the
physical coordinates of Section~\ref{sec:moment}. We use the
notation \(\mathcal P_X,\mathcal P_Y,R_X,R_Y\) for the corresponding
matrices on the two sides.

\begin{lemma}\label{lem:fixed-block}
For \(0\le h\le\rho^3\) and large \(r\) these are positive definite
bundle cometrics, invariant by right translations. In the product
coordinates \(p,\widehat g_i\) the diagonal cometric blocks are
\(g_\rho^{-1}\) and \(\mathcal P_h\).
\end{lemma}
\begin{proof}
Right translations preserve \(2\,dg_i\,g_i^{-1}\) and the connection.
The difference of \(R_h\) from \((r/2)I\) is bounded with every
fixed number of derivatives, since \(h^2 T_{11}=O(h^2/\rho^2)\)
and all other nonconstant terms are bounded. This proves positivity.
A pulled-back group covector represented by \(w\) in spatial angular
coordinates has vertical part \(H_h^t w\). Its horizontal part has
squared norm \(|\mathcal U_h^tH_h^t w|^2\). Their sum of squared
norms is \(w^t\mathcal P_h w\) by \eqref{eq:vertical-cometric}.
The restriction to base covectors follows directly from the
connection splitting.
\end{proof}

\subsection{The first two coefficients of the vertical block}
Write \(R^0=R_h|_{h=0}\) and \(R^1=\partial_hR_h|_{h=0}\).
When the conformal field is changed, use \(R^1[V]\) to emphasize
its linear dependence on \(V\). The derivative at zero of
\(h^2T_{11}\) is zero. Throughout, primes on angular vectors and
matrices denote derivatives in a parallel frame for the connection
specified by the parameter in use. The scalar \(\mathfrak t\)
from \eqref{eq:signed-curvature} is independent of \(h\).
For a conformal field set
\[
     a_V=\langle V,b\rangle,\quad d_V=\langle V,Jb\rangle,\qquad
     P_V=\sigma(\mathfrak t'a_V-\mathfrak t\phi).
\]
The last expression extends to an angular quadratic form, since
\(\mathfrak t'\) is linear by \eqref{eq:jacobi-ode} and
\(\mathfrak t\) is quadratic. The identity
\eqref{eq:conformal-jacobi} gives
\begin{equation}\label{eq:Pprime}
      P_V'=-\mathfrak t\,\sigma\,d\psi(Jb).
\end{equation}

\begin{lemma}\label{lem:vertical-expansion}
The following identities hold along unit geodesics.
\begin{equation}\label{eq:baseweak}
 \begin{aligned}
  R^0 n&=(r/2-c\ell-\ell^2-\mathfrak t^2)n
             +\sigma\mathfrak t'p+\sigma\gamma^0\mathfrak t x,\\
  (R^0 n)'&=-\mathfrak t f^0\qquad\text{in the frame for } h=0,\\
  n\cdot R^1[V]n&=2P_V.
 \end{aligned}
\end{equation}
Put \(\mu=1-j\) and \(U_i=\mu^2\), so \(U_X=4/9,\ U_Y=1/4\).
For \(V=V[v]\) there are smooth symmetric matrices \(E_h\)
with
\begin{equation}\label{eq:remainder}
 \begin{aligned}
   R_h&=R^0+hR^1+h^2(T_{11}+E_h),\\
   R^0&=\tfrac r2 I+U_i pp^t+O(\rho),\qquad
   R^1 n=\mu(v\cdot n)p+O(\rho),\\
   n\cdot E_h n&=\mu(v\cdot n)^2+O(\rho+h/\rho^2).
 \end{aligned}
\end{equation}
The estimates hold with any fixed number of flag derivatives,
and \(E_h\) is uniformly bounded in these norms for \(0<h\le\rho^3\).
The formula for \(R^1n\) also holds with \(u\) in place of \(v\)
when the field \(V[u]\) is used.
\end{lemma}
\begin{proof}
At \(h=0\), \(\mathcal U_0=M_0\Pi_p\).
The tangential compression of \(R^0\) is
\((r/2)I-cD_p-D_p^2\), while
\[
     p\cdot R^0 n=-(1+\ell)u_n-t_A u_x=-t_A'.
\]
Use \(D_p^2=(\operatorname{tr}D_p)D_p-(\det D_p)I\)
to obtain the first line of \eqref{eq:baseweak}. Its derivative,
using \eqref{eq:transport} with \(\gamma^0\) and
\(\mathfrak t''=-K\mathfrak t\), gives the second line.

For the linear coefficient let
\(C_g=d_V n-a_V x\). At \(h=0\) the two parallel-frame derivatives
of \(C_g\) are
\[
 D_b C_g=\psi n-\phi x-\gamma^0 a_V p,\qquad
 D_{Jb}C_g=\phi n+\psi x-\gamma^0 d_V p .
\]
These follow from \eqref{eq:connection} and the conformal field
equation. Ordinary differentiation adds
\((M_0 n)\times C_g\) and \((M_0 x)\times C_g\), respectively.
Consequently the first change \(\mathcal U_1^*=\partial_h
\mathcal U_h|_{0}\), given on \(n\) by
\(-\psi n+d C_g(b)\), satisfies
\[
  n\cdot\mathcal U_1^*(n)=-u_n a_V,\qquad
  n\cdot\mathcal U_1^*(x)=\phi-u_x a_V .
\]
Differentiating \(H_h\) gives cross product with \(C_g\), and
\(C_g\times n=a_V p\). Now \eqref{eq:vertical-cometric} gives
\[
 \begin{aligned}
 \tfrac12 n\cdot R^1[V]n
   &=-(2-c)u_n a_V+(1-c-\ell)u_n a_V+t_A(\phi-u_x a_V)\\
   &=-t_A'a_V+t_A\phi=P_V .
 \end{aligned}
\]

To compute the limits in \eqref{eq:remainder}, first omit
\(h^2 T_{11}\). The remaining expression after subtraction of
\((r/2)I\) is smooth at \((\rho,h)=(0,0)\). At this point
\(V=v\times p,\ C_g=v\times p,\ a_V=v\cdot n\) and
\[
 d C_g(b)=\psi n-a_V p,\qquad
 \mathcal U_h(n)=\mu n-h a_Vp
         -\tfrac12 h^2 C_g\times d C_g(b)+O(h^3).
\]
The last expansion follows by expanding \(2L_h^{-1} dL_h\)
through degree two in \eqref{eq:lifted-velocity}. The first change
of \(\mathcal U_h\) has image in the normal line. Also
\(n\cdot(C_g\times d C_g(b))=a_V^2\). The constant, linear and
tangent quadratic terms of \(R_h\) at \(\rho=0\) thus have the
claimed forms. Restoring the omitted term adds
\(H_h^tT_{11}H_h-T_{11}=O(h/\rho^2)\) to the remainder \(E_h\).
This proves \eqref{eq:remainder}.
\end{proof}

It is helpful to replace \(E_h\) outside its tangent block by
\begin{equation}\label{eq:Eextension}
   \overline E_h=\Pi_p E_h\Pi_p+
    \mu\big(vv^t-\Pi_p vv^t\Pi_p\big).
\end{equation}
For \(n\perp p\), \(n\cdot\overline E_h n=n\cdot E_h n\).
By polarization in the tangent plane,
\(\overline E_h=\mu vv^t+O(\rho+h/\rho^2)\) on the entire angular
space, in the fixed physical frame.

\subsection{A quadratic estimate used twice}

In a parallel frame write \(f=f_\sigma\). For an angular covector
\(a\perp n\) and scalars \(z,\eta,\zeta\) let
\[
 C=\eta d(v)+\zeta d(u),\qquad
       D=C+f^0\cdot a,
\]
where \(F=\eta F_1+\zeta F_2\). At \(h=0\) define
\begin{equation}\label{eq:side-form}
\begin{aligned}
 \mathcal{B}_i(a,z,\eta,\zeta)={}&
 K z^2-zD'+D^2/4
 +\tfrac12 a^t(U_i pp^t)'' a +\mu\sigma a\cdot(p C)''\\
 &+\tfrac12(\eta^2T_{11}+2\eta\zeta T_{12}+\zeta^2 T_{22})''.
\end{aligned}
\end{equation}
Primes on a matrix or a vector are taken in the parallel frame.
The tilt covectors and scalar parameters are held fixed in these
derivatives. In particular \(p\) in the angular expressions is
differentiated by \eqref{eq:transport}, while the scalar \(F\) uses \eqref{eq:motion}.

\begin{lemma}\label{lem:side}
The constants in Lemma~\ref{lem:redistribution} can be chosen
so that on both sides, for all sufficiently small \(\rho>0\),
there is a common constant \(c_4>0\), independent of \(\rho\), with
\begin{equation}\label{eq:side-bound}
\mathcal{B}_i\ \ge\ c_4\left(|a|^2+z^2+F^2+(\eta^2+\zeta^2)P\right).
\end{equation}
\end{lemma}
\begin{proof}
First take \(K=1\), let \(j=1/3\) on \(X\) and \(j=1/2\) on \(Y\),
and use \(\gamma^0=j\). Temporarily hold \(C\) constant.
Write \(a_p=a\cdot p,\ a_x=a\cdot x\) and \(g_*=1-j^2\).
Since \(p'=-jx,\ p''=-j^2p\), the first line of \eqref{eq:side-form} becomes
\begin{equation}\label{eq:round-side}
\begin{aligned}
 &z^2+\sigma j g_* z a_x+
 (\tfrac14 g_*^2-U_i j^2)a_p^2+U_i j^2 a_x^2\\
 &\hspace{40mm}+\tfrac14 C^2+\sigma(g_*/2-\mu j^2)C a_p .
 \end{aligned}
\end{equation}
Completing squares in \(z\) and \(C\) leaves
\[
 j^2(U_i-g_*^2/4)a_x^2+
 \big(g_*^2/4-U_i j^2-(g_*/2-\mu j^2)^2\big)a_p^2 .
\]
The two parenthesized differences are, respectively,
\(20/81,8/729\) on \(X\) and \(7/64,1/64\) on \(Y\).
Thus \eqref{eq:round-side} controls \(z^2+|a|^2+C^2\).

For small \(\rho\) we have
\begin{equation}\label{eq:error-C}
 |C-\sigma F|+|C'|+|C''|\le C_5\rho
     \big(|F|+\sqrt{\eta^2+\zeta^2}\sqrt P\big).
\end{equation}
On both spheres use \(F'=\rho WF,\ F''=\rho^2W^2 F\)
and the vanishing of \(W\) at each axis. Compare \(C\) to \(\sigma F\)
using Lemma~\ref{lem:conformal}. The difference and its first two
time derivatives are \(O(\rho)\) in \(C^1\) on the unit flag space
when \(\eta^2+\zeta^2=1\). At axis \(i\) the transverse derivatives
of the \(\psi_j\) with \(j\ne i\) vanish, by reflection in \(p_i=0\)
and \eqref{eq:base-curvature}. When \(\eta=-u_i\zeta\), the
coefficient of \(\psi_i\) is zero, so the difference vanishes on
the full axis geodesic and the same holds for its time derivatives.
Near these sets the quantity \(|F|+\sqrt P\) controls distance to
them uniformly, since \(F_1\) is bounded away from zero on all
axes and \(N\) gives the transverse coordinates there.
This proves \eqref{eq:error-C} by the mean value estimate,
compactness and homogeneity.

The changes of \(K\), its derivatives, and the speed \(\gamma^0\)
from their round values are \(O(\rho)\). Hence the error in the
first line of \eqref{eq:side-form} is bounded by a constant times \(\rho\) times
the expression on the right of \eqref{eq:side-bound} without \(c_4\).
Use a fixed fraction of the positive \(F^2\) coefficient in
Lemma~\ref{lem:redistribution}, and then take \(\rho\) small.
\end{proof}

\subsection{Planes containing a horizontal direction}

Take \(a_0=ds\) along a unit base geodesic and use \(dw\) for its
transverse covector. With \(V\) vertical and the sign convention
of \eqref{eq:signed-curvature}, we claim
\begin{equation}\label{eq:single-plane}
\begin{aligned}
 \mathcal K(a_0,z\,dw+V)={}&K z^2-z f'\cdot V+\tfrac14(f\cdot V)^2\\
 &+\tfrac12 V^t R_i'' V-\tfrac34|R_i' V-z f|^2_{R_i^{-1}} .
 \end{aligned}
\end{equation}
Here \(|v|_A^2=v^t A v\). To see the formula, use the gauge of
Lemma~\ref{lem:gauge} and exponential angular coordinates centered
at the point of the fiber. Along \(w=0\) the cometric in these
coordinates has horizontal block \(I\), mixed block zero and
vertical block \(R_i\) at the angular center. The first transverse
derivative of the raised longitudinal column is \(f\) in its
vertical component. The scalar entries \(F,G,L\) of \eqref{eq:inverse} for the
two covectors \(a_0,z\,dw+V\) therefore satisfy
\[
 dF=0,\quad dL=(f\cdot V)\,dw,\quad
 F_{ww}=2K,\quad G_{ss}=V^t R_i''V,\quad
 L_{sw}=f'\cdot V .
\]
The mixed derivative of \(L\) in the longitudinal and a fiber
direction is zero, since the mixed entry vanishes on the whole
fiber at \(w=0\). We have \(J_{aa}=0,\ J_{ab}=R_i'V,\ J_{ba}=zf\)
with the last two vectors vertical. Substitution gives \eqref{eq:single-plane}.

The scalar tilt \(z\) must be shifted at the same time as the
vertical vector is rescaled. We do this for a slightly more general
expression which will also occur on the seven-manifold. For a
function \(D\) and an angular vector \(j_*\) along a unit geodesic put
\begin{equation}\label{eq:single-general}
  \mathcal C(V,z;D,j_*)=
     Kz^2-z(f\cdot V+D)'+\tfrac14(f\cdot V+D)^2
       +\tfrac12 V\cdot R_h'' V+ V\cdot j_*'' .
\end{equation}
Define
\begin{equation}\label{eq:Gh}
     G_h=\frac{(R_h n)'+\mathfrak t f}{h}.
\end{equation}
This is bounded with every fixed number of flag derivatives. Indeed
by \eqref{eq:baseweak} its numerator is zero at \(h=0\). The
derivative in the numerator uses \(\gamma\) in the parallel frame,
which changes smoothly with \(h\). More precisely,
\begin{equation}\label{eq:Gbound}
     G_h=\mu\big((v\cdot N)p\big)' +O(\rho+h/\rho^2).
\end{equation}
For the terms containing \(R^0\) the change of parallel-frame
derivative on \(R^0 n\) is \(O(h\rho)\), because
\(R^0 n-(r/2)n=O(\rho)\) and \(n\) stays parallel for every \(h\).
Also \(\mathfrak t=O(\rho)\) and \(f-f^0=O(h)\).
For the other terms use \eqref{eq:remainder}, including the bound
\(h T_{11}=O(h/\rho^2)\). This proves \eqref{eq:Gbound}.

\begin{lemma}[The Jacobi field and the scalar tilt]\label{lem:weak}
For \(V=a+(\eta/h)n\), \(a\perp n\), write
\(z=\bar z-\eta\mathfrak t/h\) and \(D_*=f\cdot a+\eta d(v)+D\).
Then
\begin{equation}\label{eq:weak}
\begin{aligned}
 \mathcal C(V,z;D,j_*)={}&K\bar z^2-\bar z D_*'+\tfrac14 D_*^2
    +\tfrac12 a\cdot R_h''a+a\cdot(\eta G_h'+j_*'')\\
 &+\tfrac12\eta^2\big(T_{11}(N)+n\cdot E_h n\big)''
       +\frac{\eta}{h}\big((\mathfrak t D)' + (n\cdot j_*)''\big),\\
 R_h' V-z f={}& R_h'a+\eta G_h-\bar z f .
\end{aligned}
\end{equation}
In the derivatives on the right we hold \(a,\eta,\bar z\) fixed.
On the left we first take the derivatives with \(V,z\) fixed and
then substitute their values at the point.
\end{lemma}
\begin{proof}
Put \(w=\eta/h\). Then \(f\cdot V+D=D_*+2w\mathfrak t'\).
The first three terms of \eqref{eq:single-general} become
\[
 K\bar z^2-\bar z D_*'+D_*^2/4
 +w(\mathfrak t D_*)'
 +\tfrac12 w^2(\mathfrak t^2)'',
\]
using \(\mathfrak t''+K\mathfrak t=0\).
The scalar \(n\cdot R_h n\) is
\[
 r/2-c\ell-\ell^2-\mathfrak t^2+
               2hP_{V[v]}+h^2(T_{11}(N)+n\cdot E_h n).
\]
In \(\tfrac12 w^2(n\cdot R_h n)''\) the term in \(\mathfrak t^2\)
therefore cancels, and \eqref{eq:Pprime} cancels
\(w\eta(\mathfrak t d(v))'\). The remaining cross term with \(a\)
uses \((R_h n)''+(\mathfrak t f)'=hG_h'\). This proves the
first identity. The second follows from \eqref{eq:Gh}.
\end{proof}

Use \eqref{eq:weak} with \(D=j_*=0\). The expression differs from
\(\mathcal B_i(a,\bar z,\eta,0)\) by at most
\[
      C(\rho+h/\rho^2)(|a|^2+\bar z^2+\eta^2).
\]
Indeed \eqref{eq:remainder} and \eqref{eq:Gbound} give this estimate
for the matrix and vector terms. For the scalar use
\((v\cdot N)'=O(\rho)\), \((v\cdot N)''=O(\rho^2)\).
When comparing parallel derivatives for \(h>0\) with those for
\(h=0\), take both frames to agree at the point. In the physical
frame the two covariant derivatives differ by cross product with
\(h\chi_v n\). The same comparison on a matrix uses a commutator,
which annihilates the large scalar part \((r/2)I\). Hence no
term of size \(rh\) enters the comparison.
The bracket loss in \eqref{eq:single-plane} is bounded by
\(C(|a|^2+\bar z^2+\eta^2)/r\). The quantity \(F_1^2+P(N)\)
has a positive minimum on the unit sphere. Hence by
Lemma~\ref{lem:side}, for small \(\rho>0,\ 0<h\le\rho^3\) and
large \(r\), we have
\begin{equation}\label{eq:mixed-bound}
  \mathcal K(a_0,z\,dw+V)
   \ge c_6(\bar z^2+|a|^2+\eta^2)
   \ge c_7 h^2 (z^2+|V|^2).
\end{equation}
In the last step use \(h z=h\bar z-\eta\mathfrak t\).
The second, weaker estimate will suffice for all planes with two
vertical components.

\subsection{Planes with two vertical components}

\begin{proposition}\label{prop:bundle}
For sufficiently small \(\rho_i>0\), \(0<h_i\le\rho_i^3\)
and \(r\) sufficiently large with \(r h_i^2\) sufficiently large
on both sides, the two metrics
defined by \eqref{eq:base}, \eqref{eq:connection}, \eqref{eq:speeds} and \eqref{eq:vertical-cometric} have strictly positive sectional
curvature on every two-plane.
\end{proposition}

\begin{proof}
Put \(r_0=r/2\). At the center of the preceding coordinates use the
Euclidean norm of the horizontal and angular covector components.
We first record the sizes of the components of the curvature tensor
on covectors. Let \(\mathcal R\) be its symmetric bilinear form
on bivectors, so that
\(\mathcal R(a\wedge b,a\wedge b)=\mathcal K(a,b)\).
Uniformly in the flag, small \(\rho>0\) and \(0\le h\le\rho^3\),
\[
\begin{array}{c|cccc}
 \text{number of vertical slots} &0&1&2&3\\ \hline
 \text{bound} &O(1)&O(1)&O(r_0)&O(r_0).
\end{array}
\]
On the space of vertical bivectors the restriction is
\((r_0^3/4)I+O(r_0^2)\).

\smallskip
\noindent\emph{Bounds on components.}
The cometric is the sum of \(r_0\) times the vertical bi-invariant
cometric and a tensor bounded in \(C^2\), also after one derivative
in \(h\). The first derivatives of the bi-invariant part vanish at
the exponential center. Its second derivatives occur only in the
vertical block with two vertical differentiations. The horizontal
block is independent of the group coordinates and the mixed block
is identically zero on the fiber over the base point.

Here is the resulting order count in \eqref{eq:inverse}. A velocity of order \(r_0\)
comes from a vertical input. In the Hessian line two such velocities
differentiate twice in the fiber, giving zero on any block with a
horizontal slot. One such velocity can contribute \(O(r_0)\) only
if there is another vertical slot. In the \(J\) terms a derivative
in an order-\(r_0\) velocity is vertical valued and requires a
vertical column. Its square costs an extra factor \(O(1/r_0)\)
from the covariant metric. A factor \(r_0\) in the cometric
pairing of two gradients requires two vertical derivatives of
vertical entries. These counts also bound each polarized component. In fact, for
four fixed covectors \(\alpha,\beta,\gamma,\zeta\), write
\([uv]\) for the coefficient of \(uv\). The curvature symmetries
and the first Bianchi identity give
\[
\begin{aligned}
6\mathcal R(\alpha\wedge\beta,\gamma\wedge\zeta)
  =[uv]\big(&\mathcal K(\alpha+u\gamma,\beta+v\zeta)\\
            &-\mathcal K(\alpha+u\zeta,\beta+v\gamma)\big).
\end{aligned}
\]
Every term retained on the right uses each of the four covectors
once. Thus polarization preserves the number of vertical inputs.
For four vertical slots the only term of order \(r_0^3\) is the
curvature of the scaled bi-invariant cometric. All remaining terms
have order at most \(r_0^2\). The estimates with one \(h\)-derivative
follow by the same count, since the leading cometric is independent
of \(h\).

\smallskip
\noindent\emph{Absorbing the cross terms.}
The purely vertical planes have already been treated. For any other
plane choose an orthonormal covector basis for the auxiliary direct
sum norm that diagonalizes the squared horizontal projection.
Order its horizontal singular values decreasingly and divide both
covectors by the larger one. With a suitable base direction and
choice of sign, the basis has the form
\[
 a_0+U,\quad z\,dw+V,\qquad U\perp V,\quad |U|\le |V|,\quad |z|\le1.
\]
Orthogonality of the vertical parts follows from that of the full
covectors and of their horizontal projections. Expand the bivector as
\[
 a_0\wedge(z\,dw+V)+zU\wedge dw+U\wedge V .
\]
The positive terms in \eqref{eq:mixed-bound} and the vertical
square contribute at least
\[
     c_7 h^2(z^2+|V|^2)+(r_0^3/8)|U|^2 |V|^2,
\]
since \(U\perp V\). By the component bounds, all other terms
are bounded in absolute value by
\[
  C\big(z^2 |U|+r_0|z| |U| |V|+r_0 z^2 |U|^2+
      r_0 |z| |U|^2 |V|+ r_0 |U| |V|^2\big).
\]
If \(|U|\le \varepsilon h^2\), the first term is at most
\(\varepsilon h^2 z^2\). Otherwise \(|V|\ge |U|>\varepsilon h^2\),
so \(z^2|U|\le(\varepsilon h^2)^{-3}|U|^2|V|^2\).
The third term in the display is no larger than the second.
The fourth is bounded by the last one when \(|U|\le |V|\) and
\(|z|\le1\). The second and last are together bounded by
\[
 \varepsilon h^2(z^2+|V|^2)
        +C_\varepsilon r_0^2 h^{-2}|U|^2|V|^2 .
\]
Choose \(\varepsilon\) small enough that the terms proportional
to \(\varepsilon h^2\) use at most half of the first positive
term. The remaining losses in the coefficient of
\(|U|^2|V|^2\), divided by \(r_0^3\), are bounded by
\[
       C_\varepsilon\big((r_0 h^2)^{-3}+(r_0 h^2)^{-1}\big).
\]
They are less than \(1/8\) once \(r_0h^2\) is sufficiently large,
uniformly in the other parameters. The result is strict because
\(z\,dw+V\ne0\).
\end{proof}

\section{The diagonal quotient and the horizontal coupling}\label{sec:quotient}

The diagonal right action on the product of the bundles is free and
isometric. The map
\[
 (p,g_1,q,g_2)\longmapsto (p,g_1g_2^{-1},q)
\]
has exactly its orbits as fibers and has the smooth section
\((p,g,q)\mapsto(p,g,q,1)\). It therefore identifies the quotient
diffeomorphically with the standard product \(X\times S^3\times Y\).

Write \(g=g_1g_2^{-1}\), \(O=\operatorname{Ad}_g\). The two
connections induce a horizontal distribution over \(X\times Y\).
Since
\[
 2\dot g g^{-1}
     = 2\dot g_1g_1^{-1}-O(2\dot g_2 g_2^{-1}),
\]
a vertical covector \(V\) on the quotient pulls back to
\((V,-O^tV)\). Its squared norm is the sum of the two squared
norms. The quotient cometric \(Q_0\) is consequently the direct sum
of the horizontal cometrics and the vertical matrix
\begin{equation}\label{eq:quotient}
R=R_X+O R_Y O^t .
\end{equation}
We work in the \(X\) angular frame and transport all \(Y\) angular
vectors by \(O\), and endomorphisms by conjugation by \(O\).
In particular \(q\) in an angular expression denotes the transported
normal \(Oq\). Scalar functions of a physical position or a physical
momentum always use their own fixed coordinates before transport.
When both versions appear in the same formula we write
\(q_{\rm phys}\) for the physical point and \(q=Oq_{\rm phys}\)
for the transported normal, and similarly for the angular input.

The diffeomorphism to the product of Theorem~\ref{thm:main} uses
the group coordinate
\begin{equation}\label{eq:physical}
      \widehat g=\widehat g_1\widehat g_2^{-1}
                   =L_{h_X}(p)\,g\,L_{h_Y}(q)^{-1}.
\end{equation}
The inverse is obtained by reversing the left and right
multiplications. Denote \(\operatorname{Ad}_{\widehat g}\)
by \(\widehat O\).
A covector pulled back from the middle sphere in the indicated
product coordinates pulls back to the two bundles with components
\(w,-\widehat O^t w\) in the two hatted group coordinates.
Consequently Lemma~\ref{lem:fixed-block} gives the restriction
of \(Q_0\) to the middle sphere as the cometric
\begin{equation}\label{eq:middle}
       b_G^{-1}(\widehat g)
             =\mathcal P_X+\widehat O\mathcal P_Y\widehat O^t .
\end{equation}
In particular the metric of \(Q_0\) makes all three projections
Riemannian submersions. Throughout the curvature computation we
continue using \(g\) in the original trivializations.

\subsection{Correcting a variation to preserve the middle sphere}
Let \(\mathcal V\) be the tangent space of the group fiber over
\((p,q)\). The restriction \(D_G=d\pi_G|_{\mathcal V}\) is
invertible by \eqref{eq:physical}. Write \(i_{\mathcal V}\)
for inclusion. For a symmetric contravariant tensor \(B\) set
\begin{equation}\label{eq:preserve}
  \mathcal J(B)=B-
    (i_{\mathcal V}D_G^{-1})^{\otimes2}
                  (d\pi_G)^{\otimes2}B .
\end{equation}
All operations are pointwise. The second term has two vertical
slots, and the pushforward of \(\mathcal J(B)\) by \(d\pi_G\)
vanishes. On covectors it agrees with \(B\) whenever at least one
argument annihilates \(\mathcal V\). Thus it preserves both
base restrictions of \(B\) as well as all its mixed entries
in the connection splitting. This correction will be applied
to each variation. It is smooth and linear, with bounds uniform
in \(r\), since \eqref{eq:physical} is independent of \(r\).

\subsection{The horizontal zero planes}

Let \(a=ds,\ b=dt\) be the longitudinal covectors of unit base
geodesics and let \(w,z\) denote the respective transverse Fermi
coordinates. Put
\[
\begin{aligned}
 n&=I_X(a^\sharp),& x&=p\times n,& f_1&=f_-,\\
 m&=O I_Y(b^\sharp),& y&=q\times m,& f_2&=f_+ .
\end{aligned}
\]
Here sharps use the two base metrics. Take the two parallel gauges
of Lemma~\ref{lem:gauge} and use exponential angular coordinates
centered at the comparison quaternion in these gauges.
On the surface \(w=z=0\) with the comparison quaternion held fixed
in parallel frames, \(n,m\) are constant, \(p_s=-kx\),
\(q_t=-ly\), \(p_t=q_s=0\). In particular \(R_{st}=0\).
The physical quaternion in the fixed trivialization generally varies
along this surface.

\begin{lemma}\label{lem:quotient}
The metric \(Q_0^{-1}\) has nonnegative curvature. Its zero planes are
exactly the planes spanned by a horizontal direction from each base.
They form a smooth compact family of dimension nine in the bundle of
two-planes on \(M\).
\end{lemma}
\begin{proof}
The horizontal submersion formula of O'Neill \cite{ON} gives the
curvature numerator on the quotient as the numerator of a horizontal
lift plus \(3/4\) times the squared norm of the vertical part of the
bracket of horizontal extensions. Both terms are nonnegative.
By Proposition~\ref{prop:bundle}, a lifted zero plane must have
projections of rank at most one in the two factors. Each rank must
be one, since the full plane has rank two. Thus the lifted plane is
the direct sum of two lines, one in each factor. Horizontality
for the diagonal action, tested on each line separately, makes both
lines horizontal for their own bundle.

Conversely, the horizontal lifts of base geodesics are geodesics.
Their product is a horizontal totally geodesic flat surface, whose
projection is an immersed totally geodesic flat surface locally.
Each plane just described therefore has zero curvature. Its two
directions determine the two unoriented base flags uniquely.
On the finite cover obtained by orienting these directions there
are three parameters for each flag and three for the comparison
quaternion, giving the dimension and smoothness.
\end{proof}

Let \(B_{\rm mix}\) be the symmetric tensor with square
\begin{equation}\label{eq:coupling}
2\, I_X(\xi_X^\sharp)\cdot OI_Y(\xi_Y^\sharp)
\end{equation}
in the induced connection splitting. Set
\(Q_e=Q_0+e\mathcal J(B_{\rm mix})\).
It is positive definite for sufficiently small \(|e|\), by
compactness. Its horizontal and vertical spaces remain orthogonal
in the connection splitting. The correction has affected only the
vertical block.
We call a pair \emph{aligned} if \(m=\pm n\). For an aligned plane
we choose the signs of the covectors so that \(m=n\).
For fixed oriented base flags the quaternions realizing \(m=n\)
form a circle, a coset of the stabilizer of a unit imaginary
quaternion. The aligned family is thus smooth of dimension seven,
even when the transported normals are parallel. The remaining
choice of simultaneous sign reversal is discrete.

\subsection{Expansion at a horizontal pair}\label{sec:normalformula}

We first give a computation for \(Q_0\) which will be used for two
different variations. Order the five normal coordinate slots as
\((w,z,\text{angular})\), with unit coordinate vectors \(e_w,e_z\)
in the first two slots. Use \(D=\operatorname{diag}(1,1,R)\) on
these slots. A nearby plane in the cotangent bundle is a graph
over the two longitudinal covectors. The variations of \(a\)
along \(dw\) and of \(b\) along \(dz\) are already parametrized
by the two flags. The remaining eight variables are the graph
directions \(a+\epsilon A,\ b+\epsilon B\), where
\begin{equation}\label{eq:tilts}
A=(0,a_z,A_v),\qquad B=(b_w,0,B_v).
\end{equation}
A subscript \(v\) on a tilt is its three-dimensional vertical part.

Consider a cometric \(Q_0+\epsilon Q_1+\epsilon^2 Q_2\).
Suppose that on the whole lifted surface the first change of
the longitudinal block has zero diagonal and mixed entry \(c(s,t)\)
with \(c_{st}=0\). Assume that both first diagonal changes have
zero normal gradient there. Let \(X_0\) be the normal gradient of
\(Q_1(a,b)\), and let \(U,V\) be the normal parts of \(Q_1a,Q_1b\).
Define
\[
\begin{aligned}
 \mathcal P&=(f_1\cdot A_v)e_w,\qquad
 \mathcal Q=(f_2\cdot B_v)e_z,\\
 \mathcal X&=X_0+(f_1\cdot B_v)e_w+(f_2\cdot A_v)e_z,\\
 u_1&=U+DA,\qquad v_1=V+DB,\\
 C_1 u&=(0,0,u_w f_1),\qquad C_2u=(0,0,u_z f_2),\\
 L_a&=(u_1)_s+C_1u_1,\qquad L_b=(v_1)_t+C_2v_1,\\
 L_c&=(v_1)_s+C_2u_1,\qquad L_d=(u_1)_t+C_1v_1 .
\end{aligned}
\]
All surface derivatives hold the graph covectors fixed in the
specified coordinates. Subscripts \(w,z\) on coordinate vectors
select components, while those on scalar functions denote
derivatives.

\begin{lemma}\label{lem:second}
The coefficient of \(\epsilon\) in the curvature numerator is zero.
The part of the coefficient of \(\epsilon^2\) involving the normal
variables and the normal derivatives of \(Q_1\) is
\begin{equation}\label{eq:second-coefficient}
\begin{aligned}
 \mathcal{E}={}&K_X(v_1)_w^2+K_Y(u_1)_z^2\\
 &+v_1\cdot(2\mathcal P_t-\mathcal X_s)
       +u_1\cdot(2\mathcal Q_s-\mathcal X_t)\\
 &+\tfrac12 A^tD_{tt} A+\tfrac12 B^tD_{ss}B-A^tD_{st}B\\
 &+(U_{tt}-V_{st})\cdot A+(V_{ss}-U_{st})\cdot B\\
 &+L_a\cdot\mathcal Q+L_b\cdot\mathcal P
                             -\tfrac12(L_c+L_d)\cdot\mathcal X\\
 &+\tfrac14\left(\mathcal X^tD\mathcal X
       -4\mathcal P^tD\mathcal Q-3|L_c-L_d|^2_{D^{-1}}\right).
\end{aligned}
\end{equation}
The purely longitudinal contribution of \(Q_1\) is
\(-\tfrac12(c^2)_{ss}-\tfrac12(c^2)_{tt}\).
The term coming from \(Q_2\) is
\begin{equation}\label{eq:linearized}
\mathcal{L}(Q_2)=\tfrac12(Q_{2,11})_{tt}
                     +\tfrac12(Q_{2,22})_{ss}-(Q_{2,12})_{st}.
\end{equation}
Here indices \(1,2\) refer to the ordered longitudinal covectors.
\end{lemma}

\begin{proof}
The longitudinal block of \(Q_0\) is the identity along the
surface. Its three entries have zero full first derivative there.
The longitudinal columns have zero normal component there and their
normal derivatives in the normal slots are \(C_1,C_2\), by
Lemma~\ref{lem:gauge}. The normal Hessians of the longitudinal
entries \(F,G,L\) at order zero are respectively
\(2K_Xe_we_w^t,\ 2K_Ye_ze_z^t,\ 0\).
Their Hessians with at least one surface direction vanish.
The only possible linear term in \eqref{eq:inverse} is \(-c_{st}=0\).

We collect the second-order terms in \eqref{eq:inverse}. The normal parts of the
first velocity changes are \(u_1,v_1\), and the normal parts of
the first gradients of \(F,G,L\) are
\(2\mathcal P,2\mathcal Q,\mathcal X\).
Two velocity changes against an initial Hessian give the first line
of \eqref{eq:second-coefficient}. One velocity change against a first changed Hessian gives
the second line, since differentiation in the surface variables
commutes with taking a normal derivative. On the surface the
coefficients of order two in the three entries, apart from \(Q_2\),
are
\[
 \begin{array}{c|l}
 F&A^tD A+2U\cdot A\\
 G&B^tD B+2V\cdot B\\
 L&A^tD B+U\cdot B+V\cdot A .
 \end{array}
\]
Their second surface derivatives give the third and fourth lines.
The normal components of \(J_{aa},J_{bb},J_{ab},J_{ba}\)
at first order are respectively \(L_a,L_b,L_c,L_d\). The remaining
two lines follow from the gradient and bracket terms of \eqref{eq:inverse}.

For the longitudinal part the two velocity changes are
\((0,c),(c,0)\). The ordinary Hessian terms give
\(-c(c_{ss}+c_{tt})\), and the first derivative terms give
\(-c_s^2-c_t^2\). Their sum is the displayed longitudinal
contribution. Finally the second change \(Q_2\) occurs only in the
linearized curvature expression \eqref{eq:linearized}.
\end{proof}

\subsection{Eliminating unaligned pairs}

\begin{proposition}\label{prop:aligned}
For the choices of Proposition~\ref{prop:bundle}, with
\(r\min(h_X,h_Y)^2\) sufficiently large and then
\(e>0\) sufficiently small, the metric \(Q_e^{-1}\) is nonnegatively curved. Its
zero planes are exactly the aligned pairs. The sectional curvature
has positive definite normal Hessian along this family.
\end{proposition}

\begin{proof}
Use Lemma~\ref{lem:second} with \(\epsilon=e\) for \eqref{eq:coupling}.
The mixed entry \(c=n\cdot m\) is constant along each surface, and
\begin{equation}\label{eq:coupling-data}
\begin{gathered}
 U=(0,n\cdot y,0),\qquad V=(x\cdot m,0,0),\\
 X_0=(-k p\cdot m,-l q\cdot n,m\times n).
\end{gathered}
\end{equation}
Indeed \(D_{Jb}I(b)=-\gamma p\) at the central geodesic in the Fermi
frame. The angular derivative in direction \(v\) of \(n\cdot m\)
is \(n\cdot(v\times m)=v\cdot(m\times n)\).

The correction in \eqref{eq:preserve} has no effect on these
entries. A tensor with two vertical slots annihilates each
longitudinal covector everywhere in the chart. Its first change
in a normal-normal entry can first enter the curvature computation
at order three, as is also seen directly in \eqref{eq:second-coefficient}.

Put \(L_*^2=a_z^2+b_w^2+|A_v|^2+|B_v|^2\) and
\(h_*=\min(h_X,h_Y)\).
First discard \(U,V,X_0\) in \eqref{eq:second-coefficient}. The resulting quadratic
part in the tilts is the sum of the two expressions preceding the
last square of \eqref{eq:single-plane}, for \((b_w,B_v)\) on \(X\) and
\((a_z,A_v)\) on \(Y\), plus the bracket term
\[
 -\tfrac34\big|R_sB_v+a_z f_2-R_t A_v-b_w f_1\big|_{R^{-1}}^2 .
\]
In fact \(D_{st}=0,\ \mathcal P_t=\mathcal Q_s=0\) and
\((L_b)_w=(L_a)_z=0\). The estimates used for \eqref{eq:mixed-bound} bound the
absolute value of this last term by \(CL_*^2/r\).
The expressions preceding that square control
\(h_*^2 L_*^2\) by \eqref{eq:mixed-bound}. Thus for large
\(r h_*^2\) the result is at least \(c_8 h_*^2 L_*^2\).
Taking the metric fixed and varying the plane alone shows that
\(Q_0^{-1}\) has positive normal Hessian on its zero family.

Now put \(d_*=|n\times m|\). The full second-order coefficient satisfies
\begin{equation}\label{eq:alignment-cost}
\mathcal E\ \ge\ c_8 h_*^2 L_*^2-C d_* L_*+(r/4-C)d_*^2 .
\end{equation}
To verify the uniformity, the horizontal entries in \eqref{eq:coupling-data} and their
first two surface derivatives are \(O(d_*)\). For instance,
\(x,p\) stay perpendicular to \(n\), while \(y,q\) stay
perpendicular to \(m\). The angular part of \(X_0\) is constant.
Thus the large terms \(RA_v,RB_v\) in the second line of \eqref{eq:second-coefficient}
pair to zero in the angular slots. Also
\((L_b)_w=(L_a)_z=0\) still holds, so no bound on the possibly
large individual entries of \(\mathcal P,\mathcal Q\) is needed.
All remaining mixed terms use
\(R_t A_v,R_s B_v,f_2\cdot A_v,f_1\cdot B_v\), each \(O(L_*)\),
or a scalar tilt. Finally the vertical block in
\(\mathcal X^tD\mathcal X/4\) gives
\(r d_*^2/4+O(d_*^2)\). This proves \eqref{eq:alignment-cost} with constants uniform
for small \(\rho_X,\rho_Y\) with \(h_i\le\rho_i^3\). Its
minimum in the graph variables is bounded below by a positive
multiple of \(d_*^2\) when \(r h_*^2\) is sufficiently large.

We check exact stationarity of the retained zeros. At alignment
the longitudinal columns for \(Q_e\) are constant tangent vectors
on the surface and the three longitudinal entries have zero full
gradient. Hence the surface is totally geodesic and flat. Indeed
the columns are gradients, so the identity at the start of the
proof of Lemma~\ref{lem:inverse} gives zero covariant derivatives
of these fields in the surface directions. For any graph variation
the first changes in the longitudinal entries vanish on the
surface, because the initial columns have no normal component.
For flag and point variations, using the corresponding parallel
gauges, the longitudinal entries are constant on each surface.
Their first derivatives along the surface are always zero.
In \eqref{eq:inverse} the original Hessians with a tangential slot vanish at
alignment, and the first gradients and all four \(J\)'s vanish
there. These observations give zero first variation in every
direction, including motion of the point.

Rotation of \(O\) alone gives two independent components of the
difference of the unit axes at alignment. Thus \(d_*^2\) has positive
normal Hessian within the original zero family. The minimized
coefficient vanishes there by \eqref{eq:coupling-data} with zero tilts.
The second assertion of Lemma~\ref{lem:compact}, applied first to
the eight graph variables, proves the proposition.
\end{proof}

\section{The second deformation and motion of the plane}\label{sec:variation}

On an aligned pair use covectors normalized by
\begin{equation}\label{eq:normalization}
\binom{\widehat a}{\widehat b}=E^{-1}\binom{a}{b},\qquad
 E=\begin{pmatrix}1&e\\ e&1\end{pmatrix}.
\end{equation}
Their velocities for \(Q_e\) are \(\partial_s,\partial_t\).
The cometric of Theorem~\ref{thm:main} will be
\begin{equation}\label{eq:deformation}
Q_{e,\delta}=Q_e+\delta\mathcal J(H)+\delta^2\mathcal J(Q_2) .
\end{equation}
This section describes the tensor prescriptions and derives the
curvature formula. The functions and angular maps used in them
are specified in Sections~\ref{sec:data} and~\ref{sec:assembly}.

\subsection{Prescribing the mixed terms}

The tensors \(H,Q_2\) below are specified before applying
\eqref{eq:preserve}. In particular, the statement that an entry
of one of these tensors vanishes refers to the uncorrected tensor.

Let \(j_1,j_2,S\) be linear maps of the common angular space,
smooth in the point of the product, with \(S\) skew-adjoint.
For horizontal covector inputs put
\(n_1=I_X(\xi_X^\sharp),\ n_2=O I_Y(\xi_Y^\sharp)\).
All diagonal blocks of \(H\) are zero. Its \(12\) bilinear entry is
\begin{equation}\label{eq:horizontal-change}
                  -S(n_1)\cdot n_2 .
\end{equation}

Its two bilinear horizontal-vertical entries on a vertical covector
\(V\) are
\begin{equation}\label{eq:vertical-change}
(j_1+e j_2)(n_1)\cdot V,\qquad
    (j_2+e j_1)(n_2)\cdot V .
\end{equation}
The vertical-vertical block is zero. Each bilinear mixed entry
contributes twice its value to the square of a sum.

On an aligned plane \(n_1=n_2=n\) for the unit longitudinal inputs.
The restriction of \(H\) to the plane vanishes by skew symmetry.
Its two vertical columns in the normalized covectors
\(\widehat a,\widehat b\) are \(j_1(n),j_2(n)\) by
\eqref{eq:vertical-change}. The first variation of curvature is zero
since the longitudinal restriction vanishes on the whole surface.

We will prescribe \(Q_2\) by a single quadratic form \(\Theta(n)\)
on the common angular space, smooth in the point of \(M\).
For each \(e>0\) the normalized longitudinal matrix will be
\begin{equation}\label{eq:subspace}
       \begin{pmatrix}\Theta&-c_e\Theta\\-c_e\Theta&\Theta\end{pmatrix},
        \qquad c_e=\frac{1+e^2}{2e}.
\end{equation}
Multiplication on both sides by \(E\) makes both diagonal entries
zero. The new off-diagonal entry is
\(- (1-e^2)^2\Theta/(2e)\). We define \(Q_2\) globally by taking
only its mixed \(12\) block, namely the polarization of this last
quadratic form on \(n_1,n_2\). This gives the matrix
\eqref{eq:subspace} on every aligned pair, including at parallel
normals. By \eqref{eq:linearized} it contributes exactly
\begin{equation}\label{eq:theta}
    \mathcal L_e(\Theta)=\tfrac12(\Theta_{ss}+\Theta_{tt})
                                        +c_e\Theta_{st}
\end{equation}
to the coefficient of \(\delta^2\). All three submersion
conditions \eqref{eq:basic} hold identically by \eqref{eq:preserve}.
The extra vertical block in \(Q_e\) is \(O(e)\). Each of the two
corrections in \eqref{eq:deformation} is vertical in both slots.
The same argument as in Proposition~\ref{prop:aligned} therefore
shows that they have zero contribution to the first and second
coefficients at an aligned plane, including the plane motions
described next.

\subsection{The ten transverse directions}\label{sec:rescale}

In addition to the eight tilts \eqref{eq:tilts}, we must allow the two angular
directions to become unaligned. In the parallel frames rotate the
comparison by the exponential of the rotation vector
\(\delta(n\times Z)/e\), where \(Z\perp n\) is constant along the
central surface. Take the lift through the initial comparison
quaternion. This replaces \(m=n\) by
\[
                   m_\delta=n+\delta Z/e+O_e(\delta^2).
\]
At the moved point use \(\widehat a+\delta A,\widehat b+\delta B\).
For each fixed \(e>0\) the factor \(1/e\) is a change of scale.
To check that no directions are missed, first omit the factor
\(1/e\). At \(e=0\) the ten graph entries of a plane over
\(\operatorname{span}(a,b)\) consist of the eight entries in
\eqref{eq:tilts}, the \(dw\) entry of the first covector and
the \(dz\) entry of the second. The two omitted entries correspond
to changing the base flags at a fixed point. Within the family of
horizontal pairs the differential of \(m-n\), valued in \(n^\perp\)
at alignment, is onto by rotation of \(O\) alone. Thus the eight
entries of \eqref{eq:tilts} and the two rotations give a complement
to the tangent space of the aligned family. Independence persists
for small fixed \(e\) by continuity and compactness. Restoring
the factor \(1/e\) changes no ranks. As a check, the full two-plane
bundle has dimension
\(7+2(7-2)=17\), and the aligned family dimension seven. These ten
variables therefore give a complement to its tangent space.

Denote by \(\mathcal F_e\) the coefficient of \(\delta^2\)
in the resulting numerator, including the movement just described.
It is a polynomial of degree at most two in \((A,B,Z)\).
Its homogeneous quadratic part is the normal quadratic term of
the curvature of \(Q_e^{-1}\) and is positive definite by
Proposition~\ref{prop:aligned}. On an aligned flag define
\begin{equation}\label{eq:limiting-data}
\begin{gathered}
 S_*=Z+ S(n),\\
 U=(0,-S_*\cdot y,j_1(n)),\qquad V=(S_*\cdot x,0,j_2(n)),\\
 X_0=\big(-k p\cdot S_*,\,
                l q\cdot S_*,\, S_*\times n\big).
\end{gathered}
\end{equation}
Here \(m=n\) and \(y=q\times n\).

\begin{lemma}\label{lem:pole}
For fixed earlier parameters with \(h_i>0\), subtract from
\(\mathcal F_e\) the term \(\mathcal L_e(\Theta)\) and the expression
\begin{equation}\label{eq:pole}
\frac{1}{e(1-e^2)^2}\,
 Z\cdot\big(e(S_{ss}+S_{tt})+(1+e^2)S_{st}\big)
\end{equation}
where \(S\) and its derivatives are evaluated on \(n\) in parallel
frames. The difference extends smoothly to \(e=0\), with value
\begin{equation}\label{eq:smooth-part}
\mathcal E(U,V,X_0,A,B),
 \qquad \mathcal E\ \text{as in \eqref{eq:second-coefficient}}.
\end{equation}
The statement holds coefficient by coefficient in the plane
variables, with derivatives in the aligned flags.
\end{lemma}

\begin{proof}
Use the same geodesic coordinates for the rotated surfaces and
center the angular coordinates at the varying comparison quaternion.
More explicitly, let \(g_c\) be the central quaternion in the two
parallel gauges. Use the angular chart
\[
     v\longmapsto
     \exp(v/2)\exp\big(\delta(n\times Z)/(2e)\big)\,g_c .
\]
Here \(v\) is an imaginary quaternion and \(n,Z,g_c\) in this
formula are fixed components in these gauges. Thus re-centering
does not introduce derivatives of the center in the surface
coordinates. At \(v=0\) a change of the chart coordinate by \(u\)
has spatial angular velocity \(u\).
Consider first the terms of degree one in \(\delta\) contributed by
the rotation of \(Q_e\). The longitudinal entries have zero first
change since \(n\cdot Z=0\). The derivative of the mixed part \eqref{eq:coupling}
has a factor \(e\) which cancels the factor \(1/e\) from the
rotation. Differentiating \eqref{eq:coupling-data}, using
\((n\times Z)\times y=-n(Z\cdot y)\), gives the limiting normal
columns
\[
 (0,-Z\cdot y,0),\qquad (Z\cdot x,0,0)
\]
and mixed gradient \((-k p\cdot Z,l q\cdot Z,Z\times n)\).
The uncoupled horizontal squares are independent of this rotation.
The first rotation derivative of \(R\) is a normal-normal block.
It acts on a graph variable one order later in a velocity, and
requires two graph variables to enter a longitudinal scalar entry.
Neither occurrence contributes to the second-order formula of
Lemma~\ref{lem:second}.

For the change from \eqref{eq:horizontal-change} note that
\[
 d\big(-S(n)\cdot m\big)\big|_{m=n}
                      = S(n)\cdot(dn-dm).
\]
The derivative of a skew-adjoint matrix remains skew-adjoint.
The contributions therefore have the same form as the preceding
ones with \(S(n)\) replacing \(Z\). The vertical parts are
\(j_1(n),j_2(n)\) by \eqref{eq:vertical-change}. Normalization by \(E^{-1}\) is smooth
at \(e=0\) and in the limit leaves the diagonal gradients zero.

We now check the second longitudinal changes, where a factor
\(1/e\) could still remain. The coefficient of \(\delta^2\) in
\(e\,n\cdot m_\delta\) is \(-|Z|^2/(2e)\), constant on the
whole surface, so \eqref{eq:linearized} kills it. The remaining
unnormalized mixed entry at second order is
\(-S(n)\cdot Z/e\). Use
\[
 E^{-1}\begin{pmatrix}0&1\\1&0\end{pmatrix}E^{-1}
   =\frac1{(1-e^2)^2}
     \begin{pmatrix}-2e&1+e^2\\1+e^2&-2e\end{pmatrix}.
\]
Applying \eqref{eq:linearized} yields precisely \eqref{eq:pole}.
All second longitudinal contributions involving a tilt are those
in the third and fourth lines of \eqref{eq:second-coefficient} for the corresponding
first data. All zeroth-order blocks and their derivatives are smooth at
\(e=0\). In particular the correction \(e\mathcal J(B_{\rm mix})
-eB_{\rm mix}\) is retained in the initial normal block for
fixed \(e\) and tends to zero with its derivatives. The calculation
uses smooth operations in local flag charts, which proves the
stated derivative assertion.
\end{proof}

\subsection{The formula at fixed coupling}\label{sec:fixed}

We record the full rule for small \(e\ne0\) to check stationarity of the
zeros that survive an intermediate limit. In the rotated charts
write the pulled back family as
\(Q^0+\delta Q^1+\delta^2Q^2+O(\delta^3)\).
It includes the motion of the center. Use \(a_1=\widehat a\),
\(a_2=\widehat b\). Write \(d_N,D_N^2\) for derivatives in the
five normal coordinates in this paragraph.
Let \(D\) be the normal block of \(Q^0\), \(C_i\) the normal
derivative of the normal part of \(Q^0a_i\), and
\(W_{ij}=D_N^2Q^0(a_i,a_j)\). Let \(U,V\) be the normal parts
of \(Q^1a_1,Q^1a_2\). Replace the three gradients used for \eqref{eq:second-coefficient} by
\[
 \begin{aligned}
 \mathcal P &=\tfrac12 d_NQ^1(a_1,a_1)+C_1^t A,\\
 \mathcal Q &=\tfrac12 d_NQ^1(a_2,a_2)+C_2^t B,\\
 \mathcal X &=d_NQ^1(a_1,a_2)+C_1^t B+C_2^t A .
 \end{aligned}
\]
Use the corresponding \(u_1,v_1,L_a,L_b,L_c,L_d\) and replace
the first line of \eqref{eq:second-coefficient} by
\[
       \tfrac12 v_1^t W_{11}v_1+\tfrac12 u_1^t W_{22}u_1
                                           -u_1^t W_{12}v_1 .
\]
The other lines are unchanged. Add \eqref{eq:pole} and
\(\mathcal L_e(\Theta)\) to obtain \(\mathcal F_e\).

Here are explicit formulas for the initial blocks in this rule.
Use \(\mathcal U_X=\mathcal U_{h_X}\) and
\(\mathcal U_Y=O\mathcal U_{h_Y}O^t\) in the common frame.
Then
\[
 D=\begin{pmatrix}1&e\,x\cdot y\\ e\,x\cdot y&1\end{pmatrix}
     \ \oplus\
     \big(R+e(\mathcal U_X\mathcal U_Y^t+
                         \mathcal U_Y\mathcal U_X^t)\big).
\]
Indeed, on a vertical velocity the differential of \(\pi_G\)
is \(H_{h_X}\) in angular units. After removing this rotation,
its values on the two horizontal lifts of angular inputs \(u,v\)
are \(\mathcal U_X u,-\mathcal U_Y v\), respectively, by
\eqref{eq:lifted-velocity} and \eqref{eq:physical}.
Thus the subtraction in \eqref{eq:preserve} gives the plus sign
in the last block of \(D\).

For a normal direction \(d=(d_w,d_z,v)\), define
\[
 \Delta_d=-k d_w p+l d_z q-v\times n,\qquad
 \lambda_d=K_Xd_w^2+K_Yd_z^2-|\Delta_d|^2 .
\]
The column derivatives and longitudinal Hessians are
\[
\begin{aligned}
 (C_1d\ \ C_2d)
   &=
   \begin{pmatrix}
   0 & e(p\cdot v-l d_z\,q\cdot x)\\
   -e(q\cdot v+k d_w\,p\cdot y)&0\\
   0&0
   \end{pmatrix}E^{-1}
   +\begin{pmatrix}0&0\\0&0\\d_w f_1&d_z f_2\end{pmatrix},\\
 \big(W_{ij}[d,d]\big)_{i,j=1,2}
   &=E^{-1}
       \begin{pmatrix}2K_Xd_w^2&e\lambda_d\\
                       e\lambda_d&2K_Yd_z^2\end{pmatrix}E^{-1}.
\end{aligned}
\]
The last row of each column matrix is vector valued.
To verify the first formula before normalization, differentiate
\(e\,n\cdot y\) and \(e\,x\cdot m\). The transverse angular
vectors \(x,y\) have zero covariant derivative in their own
transverse directions by \eqref{eq:connection}, and rotation acts
on \(m,y\) by \(v\times\). The vertical rows follow from
Lemma~\ref{lem:gauge} since the normalized velocities are
\(\partial_s,\partial_t\).
For the Hessians, let \(n_1,n_2\) be the angular images of
\(ds,dt\) at the varying point, without unit normalization.
The first change of \(n_1-n_2\) is \(\Delta_d\).
Their squared norms are the two longitudinal Fermi cometric entries.
Differentiating
\(2n_1\cdot n_2=|n_1|^2+|n_2|^2-|n_1-n_2|^2\)
twice at \(n_1=n_2\) gives the off-diagonal term.

For the first-order data at fixed \(e\), use
\(S_*,X_0\) from \eqref{eq:limiting-data}, and let \(U_H,V_H\)
denote the two transverse components of \(U,V\) in this paragraph.
Writing \(L=\left(\begin{smallmatrix}0&1\\1&0\end{smallmatrix}\right)\),
we have
\[
 \begin{aligned}
    (U_H\ \ V_H)&=
          \begin{pmatrix}0&S_*\cdot x\\ -S_*\cdot y&0\end{pmatrix}E^{-1},
          & U_v&=j_1(n),\qquad V_v=j_2(n),\\
    d_NQ^1(a_i,a_j)&=(E^{-1}LE^{-1})_{ij}X_0 .
 \end{aligned}
\]
Indeed, differentiating the coupling under the rotation cancels
its factor \(e\) exactly. Before normalization this gives the
displayed transverse matrix with \(Z\) in place of \(S_*\).
The skew term adds the same matrix with \(S(n)\), while the
gradient calculation in Lemma~\ref{lem:pole} gives \(L_{ij}X_0\)
before normalization. The vertical columns follow from
\eqref{eq:vertical-change}. In particular these first data vanish
identically along a surface if \(Z=0\) and \(S(n),j_1(n),j_2(n)\)
vanish along that surface, regardless of their transverse derivatives.

To verify the rule, the initial matrix on \(a_1,a_2\) is \(E^{-1}\) with
velocities exactly the coordinate vectors. Its entries are constant
on the surface with zero first gradients, and the longitudinal-normal
block vanishes there. Expanding \eqref{eq:inverse} as in Lemma~\ref{lem:second}
now gives the stated normal terms. There is no tangential
contribution from the first change, since the longitudinal block
of \(H\) vanishes along the aligned surface. The two second-order
rotation terms were treated in Lemma~\ref{lem:pole}.

In particular, apart from \eqref{eq:pole} and \(\mathcal L_e(\Theta)\), all
terms are quadratic in the first normal data, their surface
derivatives and the plane motions. If these data vanish along the
whole pair of geodesics and the plane variables are zero, this
quadratic expression has zero value and zero differential. We will
use this fact to return to a fixed \(e>0\) before introducing the
quaternionic term.

\section{An identity for the angular terms}\label{sec:shift}

The following calculation separates the two sides of the problem.
It is an identity along a surface in the aligned family.
For this section write
\[
           F=f_1,\quad G=f_2,\quad R=R_X+R_Y
\]
using the transported second summand in \eqref{eq:quotient}.
In parallel frames \(F,R_X\) depend only on \(s\) and \(G,R_Y\)
only on \(t\). In particular \(R_{st}=0\).
The letters \(P,Q\) in this calculation denote angular vectors.
The momentum polynomial \(P\) of Section~\ref{sec:moment} will
be written \(P(N)\).

Suppose \(S_X,P,j_X\) are functions of \(s\) and \(S_Y,Q,j_Y\)
are functions of \(t\) in the parallel frame. The vectors
\(S_X,S_Y,P,Q\) are perpendicular to \(n\). We assume
\begin{equation}\label{eq:primitives}
       T_X=S_X\times n=-P_s,\quad T_Y=S_Y\times n=-Q_t,
       \qquad S=S_X+S_Y,\quad T=T_X+T_Y .
\end{equation}
We will apply the identity exactly to the first side. On the
second side the equations hold to the order needed in a limit.
For the first-order columns in \eqref{eq:limiting-data} take
\begin{equation}\label{eq:columns}
 \begin{aligned}
       j_1&=-R Q+E_1,&\qquad E_1&=-F(p\cdot Q)+j_Y,\\
       j_2&=-R P+E_2,& E_2&= G(q\cdot P)+j_X .
 \end{aligned}
\end{equation}
For \(i=X,Y\) set
\[
 M_i=p\cdot S_i,\quad V_i=x\cdot S_i,\quad
 H_i=q\cdot S_i,\quad J_i=y\cdot S_i .
\]
Write \(M,V,H,J\) for their respective sums over \(i\).
These scalar letters are local to the calculation. In particular
\(V\) in the next formulas denotes \(x\cdot S\).
Define three comparison entries
\begin{equation}\label{eq:desired}
 \begin{aligned}
   A_*&=Q\cdot RQ+(p\cdot Q)(F\cdot Q)-2j_Y\cdot Q+J_Y^2,\\
   B_*&=P\cdot RP-(q\cdot P)(G\cdot P)-2j_X\cdot P+V_X^2,\\
   C_*&=P\cdot RQ-j_X\cdot Q-j_Y\cdot P+k S_X\cdot Q+l S_Y\cdot P\\
      &\hspace{20mm}+\tfrac12(l P\cdot S_X+k Q\cdot S_Y).
 \end{aligned}
\end{equation}
The entries in this display need not satisfy \eqref{eq:subspace}.
We will realize their curvature contribution by
\eqref{eq:theta} in the appropriate limits.

Let \(W_i\) be a vertical covector, \(z_i\) a scalar, and
\(D_i\) a scalar function along the corresponding geodesic.
For a prescribed angular column \(j_i\), write
\begin{equation}\label{eq:separated-side}
 \begin{aligned}
 \mathcal B_i^*(W_i,z_i;D_i,j_i)
   ={}&K_i z_i^2-z_i(f_i\cdot W_i+D_i)'
               +\tfrac14(f_i\cdot W_i+D_i)^2\\
     &+\tfrac12 W_i\cdot R_i'' W_i + W_i\cdot j_i'' .
 \end{aligned}
\end{equation}
Here \(f_X=F,\ f_Y=G\), and the primes refer to the corresponding
geodesic time. All tilt arguments of this expression are
\emph{held fixed} during differentiation.

\begin{proposition}[Two angular shifts]\label{prop:shift}
In \eqref{eq:second-coefficient} use the data
\eqref{eq:limiting-data} at \(Z=0\) with \eqref{eq:primitives}
and \eqref{eq:columns}. Define
\begin{equation}\label{eq:shift}
 \begin{aligned}
  W_X&=B_v-P,& z_X&=b_w+V_X,& D_X&=F\cdot P-kM_X-(V_X)_s,\\
  W_Y&=A_v-Q,& z_Y&=a_z-J_Y,& D_Y&=G\cdot Q+lH_Y+(J_Y)_t .
 \end{aligned}
\end{equation}
Then
\begin{equation}\label{eq:identity}
 \begin{aligned}
 &\mathcal E+\tfrac12(A_*)_{tt}+\tfrac12(B_*)_{ss}-(C_*)_{st}\\
 &\quad=\mathcal B_X^*(W_X,z_X;D_X,j_X)
                    +\mathcal B_Y^*(W_Y,z_Y;D_Y,j_Y)\\
 &\qquad\quad-\tfrac34\big|
       (R_X)_s W_X+(j_X)_s+z_Y G
       -(R_Y)_t W_Y-(j_Y)_t-z_X F\big|^2_{R^{-1}} .
 \end{aligned}
\end{equation}
\end{proposition}

\begin{proof}
We keep the original tilts \(A_v,B_v,a_z,b_w\) constant throughout
the expansion. We specify when to freeze the shifted ones.

\paragraph{Terms containing angular derivatives.}
Write \(w=b_w+V=z_X+V_Y,\ z=a_z-J=z_Y-J_X\).
The vertical parts of \(u_1,v_1\) in \eqref{eq:second-coefficient}
are \(R W_Y+E_1,R W_X+E_2\). The vertical parts of \(L_c,L_d\)
are respectively \(R T_X+C,\ R T_Y+D\), where
\[
     C=R_s W_X+(E_2)_s+zG,\qquad
     D=R_t W_Y+(E_1)_t+wF .
\]
Since \((q\cdot P)_s=J_X,\ (p\cdot Q)_t=V_Y\), the difference
\(C-D\) is exactly the vector in the last line of \eqref{eq:identity}.

First use the temporary second-order entries
\[
 A'=Q\cdot RQ-2E_1\cdot Q,\quad
 B'=P\cdot RP-2E_2\cdot P,\quad
 C'=P\cdot RQ-E_2\cdot Q-E_1\cdot P .
\]
The angular terms in the third and fourth lines of
\eqref{eq:second-coefficient}, together with their contribution
\((A')_{tt}/2+(B')_{ss}/2-(C')_{st}\), become
\[
\begin{aligned}
 &\tfrac12(W_Y\cdot RW_Y+2E_1\cdot W_Y)_{tt}
  +\tfrac12(W_X\cdot RW_X+2E_2\cdot W_X)_{ss}\\
 &\hspace{12mm}-(W_Y\cdot RW_X+E_2\cdot W_Y+E_1\cdot W_X)_{st}.
\end{aligned}
\]
Here \(W_X,W_Y\) vary under differentiation. Expanding with
\((W_X)_s=T_X,\ (W_Y)_t=T_Y\), the terms involving
\((T_X)_s,(T_Y)_t\) cancel the vertical part of the second line of
\eqref{eq:second-coefficient}. The terms quadratic in \(T_X,T_Y\)
are
\[
 T_X\cdot RT_X+T_Y\cdot RT_Y-T_X\cdot RT_Y .
\]
These cancel the corresponding terms
\(-T\cdot RT/4-3(T_X-T_Y)\cdot R(T_X-T_Y)/4\) from the last
two lines. The terms linear in \(T_X,T_Y\) from the differentiated
display are
\[
 (2T_X-T_Y)\cdot(C-zG)+(2T_Y-T_X)\cdot(D-wF).
\]
Those from the last two lines are
\(-T\cdot(C+D)/2-3(T_X-T_Y)\cdot(C-D)/2\).
Thus, in addition to the stated bracket square, the angular terms are
\begin{equation}\label{eq:angular-remainder}
\begin{aligned}
 &\tfrac12 W_X\cdot R_{ss}W_X+\tfrac12 W_Y\cdot R_{tt}W_Y\\
 &\quad+W_X\cdot\big((E_2)_{ss}-(E_1)_{st}\big)
       +W_Y\cdot\big((E_1)_{tt}-(E_2)_{st}\big)\\
 &\quad+zG\cdot(-2T_X+T_Y)+wF\cdot(T_X-2T_Y).
\end{aligned}
\end{equation}

\paragraph{Transverse terms.}
Put \(X_0'=F\cdot B_v-kM,\ Y_0'=G\cdot A_v+lH\).
The horizontal components of \(L_c,L_d\) are
\((V_s,0),(0,-J_t)\). Completing the transverse squares in
\eqref{eq:second-coefficient} gives
\[
\begin{aligned}
 &K_X w^2-w(X_0'-V_s)_s+(X_0'-V_s)^2/4
                 +V_t F\cdot A_v-\tfrac12(V^2)_{ss}\\
 &+K_Y z^2-z(Y_0'+J_t)_t+(Y_0'+J_t)^2/4
                 -J_s G\cdot B_v-\tfrac12(J^2)_{tt}.
\end{aligned}
\]
For example, \(b_w V_{ss}=(w-V)V_{ss}\), and replacing the
three terms involving \(X_0',V_s\) by the square subtracts
\(V_s^2\). These two effects give the derivative of \(V^2\).

Write \(d_X=F\cdot W_X+D_X,\ d_Y=G\cdot W_Y+D_Y\). We have
\[
\begin{aligned}
 X_0'-V_s&=d_X-2kM_Y,& (V_Y)_s&=k M_Y,\\
 Y_0'+J_t&=d_Y+2lH_X,& (J_X)_t&=l H_X,\\
 F\cdot T_Y&=K_X V_Y+(V_Y)_{ss},&
 G\cdot T_X&=-K_Y J_X-(J_X)_{tt}.
\end{aligned}
\]
The last two follow by using \eqref{eq:signed-curvature} and
\(T_Y=M_Y x-V_Yp,\ T_X=H_X y-J_Xq\).
Substitute these identities and the expressions for \(w,z\),
including the last line of \eqref{eq:angular-remainder}.
Since \((d_X)_s=F_s\cdot W_X+F\cdot T_X+(D_X)_s\)
and \((d_Y)_t=G_t\cdot W_Y+G\cdot T_Y+(D_Y)_t\),
the result is the two scalar lines of \eqref{eq:separated-side}
with \(W_X,W_Y\) now frozen, plus
\[
\begin{aligned}
 &-\big(V_Y d_X\big)_s+\big(J_Xd_Y\big)_t
       +k^2M_Y^2-K_XV_Y^2+l^2H_X^2-K_YJ_X^2\\
 &\qquad +(V_Y)_t F\cdot A_v-(J_X)_s G\cdot B_v
           -\tfrac12(V^2)_{ss}-\tfrac12(J^2)_{tt}.
\end{aligned}
\]
In the two products being differentiated here \(W_X,W_Y\) must
be \emph{frozen}. For instance the term \(-V_Y F\cdot T_X\)
from the original derivative has already canceled with the
corresponding term in \(wF\cdot(T_X-2T_Y)\).

The terms linear in the frozen \(W_X,W_Y\) cancel those from the
extra columns in the middle line of \eqref{eq:angular-remainder},
leaving \((j_X)_{ss}\cdot W_X+(j_Y)_{tt}\cdot W_Y\).
For instance the \(W_X\) terms cancel by
\[
 (G(q\cdot P))_{ss}+(F(p\cdot Q))_{st}
             =G(J_X)_s+(F V_Y)_s .
\]
For the scalar terms use
\[
\begin{aligned}
 k^2 M_Y^2-K_XV_Y^2-\tfrac12(V_Y^2)_{ss}
             &=-V_Y F\cdot T_Y,\\
 l^2 H_X^2-K_YJ_X^2-\tfrac12(J_X^2)_{tt}
             &= J_X G\cdot T_X .
\end{aligned}
\]
After including the corrections \((V_X^2)_{ss}/2+(J_Y^2)_{tt}/2\),
the remaining scalar expression is
\begin{equation}\label{eq:scalar-remainder}
 \begin{aligned}
  &(V_Y F\cdot Q)_t-(J_X G\cdot P)_s\\
  &\quad-(V_X V_Y)_{ss}-(J_X J_Y)_{tt}
                    -(V_Y D_X)_s+(J_X D_Y)_t .
 \end{aligned}
\end{equation}

\paragraph{The remaining mixed derivative.}
The remaining diagonal corrections from \(A_*-A'\) and \(B_*-B'\)
are \(-(p\cdot Q)(F\cdot Q)\) and \((q\cdot P)(G\cdot P)\).
Adding their respective second derivatives divided by two to the
first line of \eqref{eq:scalar-remainder} gives
\[
 \tfrac12\big(V_Y F\cdot Q-(p\cdot Q)F\cdot Q_t\big)_t
 +\tfrac12\big((q\cdot P)G\cdot P_s-J_X G\cdot P\big)_s
   =\tfrac12(kQ\cdot S_Y+lP\cdot S_X)_{st}.
\]
For the equality expand in \(p,x\) and \(q,y\), respectively, using
\(F\cdot x=k_s,\ G\cdot y=-l_t\).
The second line of \eqref{eq:scalar-remainder} is the \(st\)
derivative of
\[
\begin{aligned}
 &-(V_X(p\cdot Q))_s-((q\cdot P)J_Y)_t
                       -(p\cdot Q)D_X+(q\cdot P)D_Y\\
 &\qquad=-(F\cdot P)(p\cdot Q)+(G\cdot Q)(q\cdot P)
                                    +k S_X\cdot Q+l S_Y\cdot P .
\end{aligned}
\]
The sum inside these \(st\) derivatives is exactly \(C_*-C'\).
This proves \eqref{eq:identity}.
\end{proof}

\section{The angular fields and their primitives}\label{sec:data}

We specify the first variation \eqref{eq:horizontal-change},
\eqref{eq:vertical-change}. The individual vectors in
\eqref{eq:columns} will be values of linear maps of the common
angular input \(n\). We use their sum \(S_X+S_Y\) for \(S\).
A quantity with an angular argument is transported into the
common frame whenever necessary. In this section \(S_X\) and
\(S_Y\) are names of the two parts of a field. Partial derivatives
are written with \(s,t\).

\subsection{The conformal field and the first height}

On \(X\) put \(V_c=V_1+V_2+\tau V_H\) with the fields of
Lemma~\ref{lem:conformal}. Use \(\phi,\psi\) from
\(\nabla_b V_c=\phi b+\psi Jb\). Put \(a_c(n)=\langle V_c,b\rangle\)
for \(n=I_p(b)\) and extend the functional by zero on the normal.
Take
\begin{equation}\label{eq:Xmap}
 \begin{aligned}
     P(n)&=p\,a_c(n),\\
     S_X(n)&=k\big(p\,a_c(n)-(p\cdot n)a_c^\sharp\big)
                                            +\phi(p\times n).
 \end{aligned}
\end{equation}
The map \(S_X\) is skew-adjoint. Along every aligned surface these
data are independent of \(t\) in parallel frames. Since
\((a_c)_s=\phi\), \(P_s=-k a_c x+\phi p=-S_X\times n\).
In particular \(M_X=k a_c,\ V_X=\phi\).
Equation \eqref{eq:shift} and the curvature identity
\eqref{eq:conformal-jacobi} give
\begin{equation}\label{eq:x-height}
 D_X=-K_X a_c-(a_c)_{ss}=d_X(u)+\tau D_1,\qquad
 D_1=\sigma\,d\psi_H(Jb),\quad \sigma=-1 .
\end{equation}
Here and henceforth \(d_X(u),d_Y(v)\) mean the functionals
of \eqref{eq:heights} on their indicated sides.

\subsection{Fitting the first column on the axes}

For the construction of \(j_X\), write
\(\Pi=\Pi_p,\ R_u^1=R^1[V[u]],\ R_v^1=R^1[V[v]]\) and
\(D_u=\operatorname{diag}(1,1,0)\) in the first physical frame.

\begin{lemma}\label{lem:column}
There is a smooth linear map \(J_u\) on the first angular space
such that for all unit flags
\[
     n\cdot J_u(n)=P_{V[u]},\qquad
     J_u(n)=\mu (u\cdot n)p+O(\rho_X)
\]
with any fixed number of flag derivatives. On each axis \(i\)
it satisfies \(J_u(n)=u_i R_v^1 n\).
\end{lemma}
\begin{proof}
Along an axis \(i\), \(\mathfrak t=\mathfrak t'=0\), and
\(n\) is an eigenvector of \(A\). We claim
\(R^1[V_j]n=0\) there for \(j\ne i\).
By the reflection law of Lemma~\ref{lem:conformal} the field \(V_j\)
is perpendicular to the axis geodesic. Thus \(a_{V_j}=\phi_j=0\),
and \(C_g=d_{V_j} n\) for this choice of field.
The derivative of \(H_h^t\mathcal P_0 H_h\) kills \(n\) because
\(\mathcal P_0 n\) is parallel to \(n\).
Further \(\partial_h\mathcal U_h(n)|_0=0\), as
\((d_{V_j})'=\psi_j\) and \(n\) is constant in physical coordinates.
The formula for \(n\cdot\mathcal U_1^*(x)\) in the preceding
calculation gives zero. Together these facts prove the claim,
so \(R_u^1 n=u_i R_v^1 n\) along each axis.

Define
\[
       J_u(n)=pp^t R_u^1 n+\tfrac12\Pi R_u^1\Pi n+
                                      \lambda_p(p\times n),
\]
where \(\lambda_p\) is prescribed along each axis circle by
\(\lambda_p=x\cdot R_u^1 n/2\). This value is unchanged on reversing
the flag and is \(O(\rho_X)\) in smooth norms by \eqref{eq:remainder}.
At an intersection of two circles the prescribed value is zero.
Indeed, \(p=\pm e_k\) for some \(k\), so \(A p\) is normal and
\(t_A'=0\) for every unit tangent angular input. For each \(i\)
choose a coordinate index \(j\) distinct from both \(i\) and \(k\).
Reflection in \(p_j=0\) fixes the point and reverses the field
\(V_i\) under pushforward. As an isometry it preserves divergence
under pushforward, so \(\phi_i(p)=0\). Hence \(P_{V[u]}=0\) for
every such input. By polarization in \eqref{eq:baseweak} we obtain
\(\Pi R_u^1\Pi=0\).

For the extension, in coordinates at a crossing the two circles
are the coordinate lines. Add the two prescribed functions of the
respective coordinates, which both vanish at the origin. Elsewhere
extend by a tubular projection. A fixed smooth partition of unity
joins these extensions preserving the smooth bounds. The definition
of \(J_u\) now gives \(n\cdot J_u(n)=P_{V[u]}\).
On the axes this scalar is zero. The choice of \(\lambda_p\)
supplies the missing half of the component along \(x\), proving
the remaining assertion.
\end{proof}

Write \(E=E_{h_X}\) and \(\overline E=\overline E_{h_X}\) locally
in the next display. The matrix \(E\) used for normalization in
\eqref{eq:normalization} will not occur in it. Put
\begin{equation}\label{eq:fit}
 \begin{aligned}
  J_b(n)&=J_u(n)+h_X\big(T_{12}n+
                 \overline E D_u n+pp^t(E-\overline E)D_u n\big),\\
  B_b(n)&=T_{22}(N_X)+(D_u n)\cdot\overline E D_u n .
 \end{aligned}
\end{equation}
On axis \(i\), \(D_u n=u_i n\), hence
\begin{equation}\label{eq:fit-axis}
               J_b(n)=u_i (R_{h_X}-R^0)n/h_X .
\end{equation}
To see this use Lemma~\ref{lem:column}, \eqref{eq:parallel},
and \(\Pi(E-\overline E)n=0\). This matching is used with
the first two geodesic derivatives along the full axis circle.

Define the extra column on \(X\) by
\begin{equation}\label{eq:harmonic-data}
\begin{aligned}
 G_0(n)&=\sigma(N_1 p_2+N_2 p_1),\qquad L_0=\operatorname{diag}(1,-1,0),\\
 J_0(n)&=\tfrac{\sigma}{2}\big(G_0(n)p+
                       \sigma k_0p_3(p\times L_0n)\big),\\
 j_X(n)&=J_b(n)+\tau J_0(n)
                    +\tfrac{h_X\tau}{2}d_X(v)^\sharp G_0(n).
\end{aligned}
\end{equation}
Here \(L_0\) is in the fixed physical frame of \(X\).
If \(n=\pm e_i\) on an axis circle, then \(n\cdot J_0(n)=0\).
Near the third axis \(n\cdot J_0(n)\) vanishes to second order
in the transverse momentum, since both \(p_3\) and \(L_0 n\)
vanish there.

Let \(\mathcal T\) be the compact submanifold of the aligned flag
space on which the momentum of \(X\) lies on its third axis. This means that
\(p_3=0\), \(n=\epsilon e_3\), \(\epsilon=\pm1\). The flag on
\(Y\) is arbitrary. On \(\mathcal T\) the fields \(V_1,V_2,V_H\)
are normal to the first geodesic, so \(a_c=\phi=0\) all along it.
Also \(d_X(u)=D_1=0\) by reflection, \(T_{12}n=0\) by
\eqref{eq:parallel}, \(J_b(n)=0\) by \eqref{eq:fit-axis}, and
\(G_0=J_0=0\). Thus \(P,S_X,j_X\) and
all their surface derivatives are identically zero there, for every
\(\tau\).

\subsection{The half-angle on the comparison bundle}\label{sec:quaternion}

We now construct the second term, with amplitude \(\alpha\).
The angular rotation \(O=\operatorname{Ad}_g\) forgets the sign of
\(g\), while the middle factor of \(M\) retains it.

Let \(\mathbf i,\mathbf j,\mathbf k\) be the quaternion units in
the physical coordinate directions. Write \(\omega=\omega_3\) on
the first sphere and fix
\[
      D_0=\exp(-\mathbf j\pi/8),\qquad
      \beta=\operatorname{Ad}_{D_0}^{-1}e_3
            =\tfrac{1}{\sqrt2}(1,0,1).
\]
In particular \(W(\beta)=(0,1,0)\).

On the first equator write \(p=(\cos\theta,\sin\theta,0)\).
Choose a periodic primitive \(\varphi\) there by
\[
      \frac{d\varphi}{d\theta}=-\frac{3k(p)-s_3(p)}{2s_3(p)} .
\]
Indeed, on this circle \(k=s_3-1+c_X-\rho_X+h_X\chi_v\).
The time mean of \(s_3\) is \(\omega\) and that of \(\chi_v\)
is zero by reflection. By \eqref{eq:speeds}, the time mean of
\(k\) is \(\omega/3\). Since the positive time element is
\(d\theta/s_3\), the right hand side of the displayed equation
has zero integral. Fix the integration constant by zero mean
and extend smoothly to \(X\) using a tubular projection and a
cutoff. On \(\mathcal T\) this gives
\(\epsilon\varphi_s=-(3k-s_3)/2\).
The quaternion used below is \(g\) of \eqref{eq:quotient},
before the change \eqref{eq:physical}.
Set
\begin{equation}\label{eq:phase}
 \begin{aligned}
      d&= D_0\,\bar g\,\exp(\mathbf k\,\varphi(p)),\\
      S^\circ(n)&=\operatorname{Re}(d)(n\times p)
          -(\operatorname{Im}(d)\cdot n)p+(p\cdot n)\operatorname{Im}(d),
          \qquad S_Y=\alpha S^\circ .
 \end{aligned}
\end{equation}
This is skew-adjoint in \(n\), and \(S^\circ\) changes sign
under \(g\mapsto-g\). In the next lemma abbreviate \(S^\circ(n)\)
to \(S^\circ\).

\begin{lemma}\label{lem:phase}
On \(\mathcal T\) write \(n=\epsilon e_3\), with \(\epsilon=\pm1\),
in the physical frame of \(X\), and let \(m_{\mathrm{phys}}\) be the
physical direction on \(Y\), so \(O m_{\mathrm{phys}}=n\).
In parallel frames along the surfaces in \(\mathcal T\) we have
\begin{equation}\label{eq:phase-rates}
 S^\circ_s=0,\qquad |S^\circ|^2=\tfrac12(1+\epsilon\beta\cdot m_{\mathrm{phys}}).
\end{equation}
These identities hold for all allowed parameters. In the limit
\(\rho_Y\to0\), with \(h_Y=\rho_Y^3\) and the first sphere
fixed, we have
\[
               S^\circ_t=b_0\,n\times S^\circ,\qquad b_0=1/4 .
\]
The convergence holds with the first two surface derivatives.
\end{lemma}
\begin{proof}
In the first physical frame the axis \(n=\epsilon e_3\) is constant
and the normal has derivative
\(s_3 n\times p\) along the first geodesic. In the parallel
frame its derivative is \(k n\times p\). Since \(n\) is constant
in both frames, the difference determines the full connection
matrix as cross product with \((k-s_3)n\).

The convention \(2\dot g g^{-1}\) for the horizontal lift gives
\[
                       g_s=(s_3-k)n g/2 .
\]
This equation holds for every choice of the second flag.

Project the quaternion \(d\) to the complex line
\(\operatorname{span}(1,n)\), writing the result as
\(z_d=\operatorname{Re}d+\mathrm i(\operatorname{Im}d\cdot n)\).
On \(n^\perp\) use multiplication by \(\mathrm i\) given by
\(n\times\). Then \(S^\circ=\mathrm i z_d p\) there. Right multiplication
of \(d\) by \(n\) multiplies \(z_d\) by \(\mathrm i\).
Since \(\mathbf k\) commutes with \(n\), the phase rate of \(S^\circ\)
in the \(s\) direction in the parallel frame is
\[
 k-\frac{s_3-k}{2}+\epsilon\varphi_s
     =\frac{3k-s_3}{2}-\frac{3k-s_3}{2}=0.
\]
Here we used the defining equation for \(\varphi\).

The computation multiplies \(z_d\) by the indicated rate and
therefore applies at \(z_d=0\) as well. For a unit quaternion \(d\)
and a unit imaginary \(n\), the quaternion multiplication rules give
\[
 2\big((\operatorname{Re}d)^2+(\operatorname{Im}d\cdot n)^2\big)-1
             =n\cdot\operatorname{Ad}_d n .
\]
In \eqref{eq:phase} the last right factor commutes with \(n\).
It follows that \(\operatorname{Ad}_d n=\operatorname{Ad}_{D_0}
m_{\mathrm{phys}}\), which gives the norm formula.

On the round second sphere with \(h_Y=0\), \(m_{\mathrm{phys}}\)
is a constant unit axis and the physical normal rotates at unit
speed about it. The connection vector is
\((l_0-1)m_{\mathrm{phys}}\). Differentiating \(g=g_1g_2^{-1}\)
gives
\[
        g_t=(l_0-1)g m_{\mathrm{phys}}/2,\qquad
        d_t=(1-l_0)d n/2 .
\]
Indeed \(m_{\mathrm{phys}}\bar g=\bar g n\).
This gives the stated formula for \(S^\circ_t\). Smooth dependence of the
geodesic and the horizontal lift on the initial flag and parameters
gives the convergence of derivatives, uniformly on the compact flag
space.
\end{proof}

\subsection{Two primitives on the second sphere}\label{sec:primitive}

We will simultaneously let \(h_Y=\rho_Y^3\) tend to zero
and \(r=\rho_Y^{-18}\) tend to infinity. For this reason we take
a high but fixed order in the approximation below.
All estimates on \(\mathcal T\) use the fixed physical coordinates
\((p,g,q,\epsilon)\) subject to \(p_3=0\) and
\(q\cdot O^{-1}e_3=0\). These constraints are independent of the
parameters. They give precisely \(\mathcal T\), since they determine
the aligned flag on \(Y\) from \(m_{\mathrm{phys}}=O^{-1}n\).

\begin{lemma}\label{lem:primitive}
There is a smooth family of linear maps \(Q^\circ\) of the common
angular input on \(M\) such that along \(\mathcal T\), with
\(T^\circ=S^\circ(n)\times n\), the values \(Q^\circ=Q^\circ(n)\)
satisfy
\begin{equation}\label{eq:approximate}
 Q^\circ\perp n,\quad (Q^\circ)_s=0,\quad
 (Q^\circ)_t=-T^\circ+O(\rho_Y^{64}),\qquad
 Q^\circ\longrightarrow S^\circ/b_0 .
\end{equation}
The estimates hold with every fixed number of surface derivatives.
\end{lemma}
\begin{proof}
Use the flow \(\phi_t\) of the unit geodesic on \(Y\) with the
horizontal lift of the comparison quaternion. During this flow
the first physical frame is fixed. At \(\rho_Y=h_Y=0\) it takes
time \(4\pi\) to return the second flag with \(g\) replaced by
\(-g\), since \(g_t=-g m_{\mathrm{phys}}/4\) and that axis is
constant. This sign change is the only property of the return map
that we use. The flow for every parameter commutes with that sign
change.

Write \(U_t f=f\circ\phi_t\) for functions valued in the first
physical three-space. Put \(B=(I+U_{4\pi})/2\). For every \(j\)
and every smooth \(f\) odd under \(g\mapsto-g\),
\[
             \|B f\|_{C^j}\le C_j\rho_Y\|f\|_{C^{j+1}} .
\]
Indeed the time-\(4\pi\) map is \(O(\rho_Y+h_Y)\) from its round
value in each \(C^j\) norm, by smooth dependence of the flow on
the two parameters on a fixed compact time interval. Use the
mean value estimate in a finite system of charts. The result is
still odd. For an odd scalar or vector function with uniformly
bounded derivatives put
\[
   \mathcal I f=\tfrac12\int_0^{4\pi}
                   U_t\Big(\sum_{j=0}^{63} B^j\Big)f\,dt .
\]
Then
\[
    (\mathcal I f)_t=(B-I)\Big(\sum_{j=0}^{63}B^j\Big)f
                    =-f+B^{64}f=-f+O(\rho_Y^{64})
\]
with any fixed number of derivatives. The bound in \(C^a\)
uses finitely many derivatives of \(f\), up to order \(a+64\).
Take \(Q^+=\mathcal I T^\circ\).
The vector is perpendicular to \(n\) and parallel along the
\(s\) flow. For the latter claim the two lifted flows commute,
since they come from the separate factors before the diagonal
quotient. Changing the first frame by parallel transport acts on
all the vectors under the integral by the same rotation.
Lemma~\ref{lem:phase} gives \((T^\circ)_s=0\).
At the round second sphere \(B\) is zero on odd functions, and
\((S^\circ)_t=-b_0T^\circ\) with \(U_{4\pi}S^\circ=-S^\circ\).
The integral consequently tends to \(S^\circ/b_0\).

Reversing both flags fixes the point and changes the sign of
\(n\). It reverses both flows and leaves \(T^\circ\) unchanged.
Let \(\iota\) denote this involution. Take the odd part
\((Q^+-Q^+\circ\iota)/2\) to obtain \(Q^\circ\).
All four conclusions in \eqref{eq:approximate} are preserved.
Indeed \((F\circ\iota)_t=-F_t\circ\iota\) for functions with
values in the fixed first frame, and simultaneous reversal
negates \(S^\circ\) but fixes \(T^\circ\). The corresponding
rule for parallel \(s\)-differentiation follows by reversing
the parallel transport.
For the extension, the conditions \(p_3=0,\ q\cdot O^{-1}e_3=0\)
define a smooth closed submanifold of \(M\), since the two
differentials are independent in the \(p,q\) variables.
There are only the two possible angular inputs \(n=\pm e_3\)
there in \(\mathcal T\). Extend the vector for the positive choice
by a fixed tubular projection and cutoff, and multiply by the
linear functional \(n_3\) in the first physical frame. This gives
the desired global map and agrees on both oriented copies.
\end{proof}

Set \(Q=\alpha Q^\circ\) as above. We use the same integral
once more to cancel the last term of \eqref{eq:weak}.
Compute \(D_Y=G\cdot Q+lH_Y+(J_Y)_t\) as in \eqref{eq:shift}
on \(\mathcal T\), with \(G=f_2,\ H_Y=q\cdot S_Y,\ J_Y=y\cdot S_Y\).
Under simultaneous reversal \(\iota\), \(D_Y\) changes sign while
\(\mathfrak t_Y\) is unchanged. Also \(D_Y\) is odd under
\(g\mapsto-g\), since \(Q\) and \(S_Y\) are odd under that change.
The scalar
\[
      P_Y^+=\mathcal I(\mathfrak t_Y D_Y),\qquad
      P_Y=\tfrac12(P_Y^++P_Y^+\circ\iota)
\]
satisfies
\begin{equation}\label{eq:primitive2}
    P_Y=O(\rho_Y|\alpha|),\qquad
    (P_Y)_t=-\mathfrak t_Y D_Y+O(\rho_Y^{64}|\alpha|),\qquad
    (P_Y)_s=0 .
\end{equation}
In fact the input to \(\mathcal I\) is odd under \(\iota\),
so this time the even projection retains the prescribed derivative.
It is also constant along the \(s\)-flow. All factors in \(D_Y\)
are parallel in that direction, and \(\mathfrak t_Y\) is a
second-sphere scalar. The commutation of the flows proves the
last equality. Uniform bounds on the first integral defining
\(Q^\circ\) hold in every fixed order, since it is a finite sum of
integrals over fixed time intervals of a smooth family on a compact
space. Thus \(D_Y=O(|\alpha|)\) and
\(\mathfrak t_Y=O(\rho_Y)\) in every fixed order needed for the
second application of \(\mathcal I\). This justifies both estimates,
including their surface derivatives.
The angular vector \(P_Y n\) is odd under \(\iota\).
Extend it to a global linear map \(\mathcal J_Y^{\mathrm{pr}}(n)\) as
in the proof of Lemma~\ref{lem:primitive}. Use an extension
linear in the amplitude \(\alpha\).

For \(q\) the transported normal, set
\begin{equation}\label{eq:ycol}
\begin{aligned}
 H_Y&=q\cdot S_Y,\qquad
 Z_Y=\tfrac{45}{4}q H_Y+\tfrac{135}{16}(S_Y-qH_Y),\\
 j_Y&=Z_Y+30h_Y d_Y(v)^\sharp H_Y+\mathcal J_Y^{\mathrm{pr}}(n),\\
 b_0&=1/4,\qquad \nu=-1/4,\qquad d_1=15/4,\qquad
        \Lambda=\frac{d_1^2(1+\nu^2)}{8\nu^2}.
\end{aligned}
\end{equation}
With \(S=S_X+S_Y\) and \(j_1,j_2\) given by \eqref{eq:columns},
this completes the first-order tensor \(H\).

\section{The second-order tensor}\label{sec:assembly}

\subsection{Obtaining two second derivatives from one mixed block}

By \eqref{eq:theta} a scalar depending only on \(s\) contributes
half its \(ss\) derivative, and one depending only on \(t\)
contributes half its \(tt\) derivative. For any smooth choice
of \(C\), taking \(\Theta=-C/c_e\) gives
\[
  \mathcal L_e(-C/c_e)=-C_{st}-(C_{ss}+C_{tt})/(2c_e).
\]
As \(e\to0\) this tends to \(-C_{st}\). The following elementary
fact deals with terms containing both normal directions.

\begin{lemma}\label{lem:transfer}
Work on an aligned surface in parallel frames, with \(n\)
constant, \(q_s=0\) and \(y=q\times n\). Suppose
\(P_s=-S_X\times n\), \(P,S_X\) are perpendicular to \(n\)
and independent of \(t\), and \(q_t=-l_0 y\) with \(l_0\ne0\)
constant.
Then
\begin{equation}\label{eq:transfer}
 \tfrac12((q\cdot P)^2)_{ss}
      =\tfrac12(|P|^2/2)_{ss}-(C_X^o)_{st},
 \qquad C_X^o=\frac{2(q\cdot P)(q\cdot S_X)-P\cdot S_X}{4l_0}.
\end{equation}
The corresponding identity for \(((p\cdot Q)^2)_{tt}/2\)
holds upon interchanging \(s,t\), \(q,p\), \(P,Q\), \(S_X,S_Y\)
and \(l_0,k_0\). We write \(C_Y^o\) for the resulting mixed entry.
\end{lemma}
\begin{proof}
Put \(L=(y\cdot P)(q\cdot P)\).
Since \(y_t=l_0q\), \(L_t=2l_0((q\cdot P)^2-|P|^2/2)\).
The other derivative is
\(L_s=P\cdot S_X-2(q\cdot P)(q\cdot S_X)\).
Thus \(C_X^o=-L_s/(4l_0)\), proving the formula. The exchanged
calculation uses \(x_s=k_0p\) and \(Q_t=-S_Y\times n\).
\end{proof}

We will also use the precise dependence on the actual speeds.
Keep the denominators \(4l_0,4k_0\) in the definitions of
\(C_X^o,C_Y^o\). Set
\[
     H_X^o=(q\cdot P)^2-|P|^2/2,\qquad
     H_Y^o=(p\cdot Q)^2-|Q|^2/2 .
\]
When \(q_t=-l(t)y,\ p_s=-k(s)x\), the same calculation gives
\[
\begin{aligned}
 \tfrac12 (H_X^o)_{ss}+(C_X^o)_{st}
          &=\tfrac12(1-l/l_0)(H_X^o)_{ss},\\
 \tfrac12 (H_Y^o)_{tt}+(C_Y^o)_{st}
          &=\tfrac12(1-k/k_0)(H_Y^o)_{tt}.
\end{aligned}
\]
For instance \(L_t=2l(t)H_X^o\) and \(L_{sst}=2l(t)(H_X^o)_{ss}\).
No derivative of a speed occurs here. These equalities use just
the indicated derivatives of the primitive relations at the point.

\subsection{Complete prescription}

Use \(f=-8/9,\ g_*=3/4\) and set
\[
         c_X^o=U_Y-g_*,\qquad c_Y^o=U_X+f .
\]
Here \(c_i^o\) is a constant and \(C_i^o\) is the quadratic
expression of Lemma~\ref{lem:transfer}.
The extra scalar corrections on the two sides are
\begin{equation}\label{eq:extra}
\begin{aligned}
 L_X&=B_b(n)+\tau d_X(u)G_0+
   \frac{2\tau}{h_X}\big(n\cdot J_0(n)-P_{V_H}\big)+\tau^2 Q^{\mathrm{harm}}(n),\\
 L_Y&=\Lambda H_Y^2+\frac{\lambda_0\alpha^2}{\rho_Y^2}D(N_Y),
 \qquad D(N_Y)=-(\beta\cdot N_Y)^2,\qquad\lambda_0=1/10.
\end{aligned}
\end{equation}
The quadratic \(Q^{\mathrm{harm}}\) is specified by two integrations
on the first sphere in \eqref{eq:harmonics}. To evaluate \(N_Y\)
on a common input first apply \(O^{-1}\).
For \(C_*\) use its full definition \eqref{eq:desired} with
the actual \(R,F,G,k,l\). Define
\begin{equation}\label{eq:realize}
\begin{aligned}
 B^o&=P\cdot(R_X+\tfrac r2 I)P-2j_X\cdot P+V_X^2
                  +\tfrac12 c_X^o |P|^2+L_X,\\
 A^o&=Q\cdot(R_Y+\tfrac r2 I)Q-2j_Y\cdot Q+J_Y^2
                  +\tfrac12 c_Y^o |Q|^2+L_Y,\\
 \Theta&=B^o+A^o-\frac{1}{c_e}
         \big(C_*+c_X^o C_X^o+c_Y^o C_Y^o\big).
\end{aligned}
\end{equation}
To make \(V_X^2,J_Y^2\) genuine angular quadratic forms everywhere,
use the expressions
\[
          V_X^2=|S_X|^2-(p\cdot S_X)^2,\qquad
          J_Y^2=|S_Y|^2-(q\cdot S_Y)^2 .
\]
They agree on all aligned unit flags because \(S_X(n),S_Y(n)\)
lie in \(n^\perp\) by skew symmetry. For clarity, whenever a
tangent angular input is required in a one-sphere expression,
first use \(\Pi_p n\) on \(X\) or \(\Pi_{q_{\rm phys}}O^{-1}n\)
on \(Y\), where \(q_{\rm phys}\) denotes the point of the second
sphere before transport. For example, to extend \(P_{V_H}\) use
the linear expression \(-d\gamma^0(Jb)/2\) for \(t_A'\)
in \eqref{eq:jacobi-ode} and the quadratic expression
\((p\times n)\cdot A n\) for \(t_A\), with the projected input.
The momentum polynomials themselves use their stated extensions
to all of \(\mathbb R^3\). In \eqref{eq:desired} the column maps
are linear and the curvature vectors \(F,G\) are independent of
the input by \eqref{eq:signed-curvature}. Hence all the remaining
terms are homogeneous quadratic polynomials in \(n\).
The coefficients of
\(\Theta\) are global smooth tensors for fixed positive
parameters. This completes \(Q_2\) through \eqref{eq:subspace}.

\begin{center}\small
\begin{tabular}{@{}p{.20\linewidth}p{.43\linewidth}p{.29\linewidth}@{}}
\toprule
Part & Data & Equations\\
\midrule
Targets & Base metrics and group coordinate &
 \eqref{eq:base}, \eqref{eq:physical}, \eqref{eq:middle}, \eqref{eq:preserve}\\[3pt]
\(Q_e\) & Base metrics, connections, quotient and coupling &
 \eqref{eq:base}, \eqref{eq:connection}, \eqref{eq:speeds},
 \eqref{eq:vertical-cometric}, \eqref{eq:quotient}, \eqref{eq:coupling}\\[3pt]
\(H\) & First sphere and conformal fields &
 \eqref{eq:Xmap}, \eqref{eq:fit}, \eqref{eq:harmonic-data}\\[3pt]
 & Second sphere and quaternion &
 \eqref{eq:phase}, Lemma~\ref{lem:primitive}, \eqref{eq:ycol}\\[3pt]
 & Mixed blocks & \eqref{eq:horizontal-change}, \eqref{eq:vertical-change}, \eqref{eq:columns}\\[3pt]
\(Q_2\) & Scalar corrections and polarization &
 \eqref{eq:desired}, \eqref{eq:transfer}, \eqref{eq:extra},
 \eqref{eq:realize}, \eqref{eq:harmonics}, \eqref{eq:subspace}\\
\bottomrule
\end{tabular}
\end{center}

The three diagonal restrictions of \eqref{eq:deformation} in
the product coordinates \eqref{eq:physical} are precisely
\begin{equation}\label{eq:targets}
 Q_{e,\delta}|_{\pi_X^*T^*X}=g_{\rho_X}^{-1},\quad
 Q_{e,\delta}|_{\pi_G^*T^*S^3}=b_G^{-1},\quad
 Q_{e,\delta}|_{\pi_Y^*T^*Y}=g_{\rho_Y}^{-1}
\end{equation}
under the pullback identifications. These are exact identities by
\eqref{eq:preserve}. For fixed earlier choices, the tensor
is positive definite for sufficiently small \(|\delta|\) by
compactness and positivity at \(\delta=0\).

\section{Reduction to estimates on the two spheres}\label{sec:limits}

We first explain exactly where we will need the limiting formulas.
The coordinates \eqref{eq:shift}, followed by
\begin{equation}\label{eq:scaling}
   W_i=a_i+\frac{\eta_i}{h_i}n,\quad a_i\perp n,\qquad
   z_i=\bar z_i-\frac{\eta_i}{h_i}\mathfrak t_i,\quad
   \widetilde Z=\sqrt r\,Z,
\end{equation}
give an invertible affine change of the ten plane variables.
Here the angular tilt \(a_i\) and the corresponding scalar tilt
\(z_i\) are indexed by \(i=X,Y\). The eigenvalues of \(A_0\)
are indexed by integers. In \eqref{eq:scaling} we work either at
\(\alpha=0\) or on \(\mathcal T\), where \(P,Q\perp n\).
For neighborhoods one may simply split \(W_i\) along \(n\) and
\(n^\perp\) after the affine change even if \(Q^\circ\) is no
longer perpendicular to \(n\). The two \(h_i\), \(e\), and \(r\) are fixed and strictly positive
when the change of variables is made.

We study two expressions in these coordinates.
\begin{enumerate}
\item The full test \(\mathcal F_e\) at \(\alpha=0\), with all
aligned flags allowed. We require convergence with two flag
derivatives.
\item The quadratic form in \(\alpha\) and the normal variables at
\(\mathcal T\) with zero tilts. In the terms of degree one in
\(\alpha\), only first derivatives transverse to that set are needed.
Terms of degree two in \(\alpha\) are needed only on that set.
\end{enumerate}
For clarity, write the test after the affine changes as
\[
    F^{(0)}_e(b)+\alpha F^{(1)}_e(b)+\alpha^2 F^{(2)}_e(b),
\]
where \(b\) collects the flag and the ten scaled plane coordinates.
The degree is at most two since the first deformation data are
affine in \(\alpha\), the second data are quadratic, and the
changes of plane coordinates are affine in \(\alpha\). Denote by
\(Z_0\) the zero section over \(\mathcal T\) in these coordinates
at \(\alpha=0\). The vanishing of \(F^{(0)}_e,dF^{(0)}_e\)
and \(F^{(1)}_e\) on \(Z_0\) at fixed parameters will be
verified in Sections~\ref{sec:leading} and~\ref{sec:final}.
For \(b_0\in Z_0\) and a normal variable \(u\), the full
quadratic term at \((b_0,0)\) is therefore
\[
 \tfrac12 d^2 F^{(0)}_e(b_0)[u,u]
       +\alpha\,dF^{(1)}_e(b_0)[u]+\alpha^2 F^{(2)}_e(b_0).
\]
Only the first test requires a limit on the whole flag space.
For instance \(\alpha Z\cdot(S^\circ)_{st}/e\) in the second
test uses only the value of \((S^\circ)_{st}\) on \(\mathcal T\),
where it is identically zero. Any transverse derivative of that
factor has total degree at least three after multiplication by
\(\alpha Z\). No estimate on such derivatives uniform as
\(e\to0\) will be used.

We identify the flag spaces for varying parameters by choosing
the physical unit inputs \(n\perp p,\ m_{\mathrm{phys}}\perp q_{\rm phys}\)
in the two angular frames. The relation \(O m_{\mathrm{phys}}=n\)
is independent of the parameters. The inverse maps \(I_p^{-1}\)
and \(I_q^{-1}\) recover the corresponding unit tangent vectors.
This identifies the domains of the coefficient limits with fixed
compact manifolds, using local orthonormal frames for the tilt
variables. For the second test the flag variations are the two
transverse momenta on \(X\).
The \(Y\) flag, the phase on the first circle and the comparison
angle are free parameters. We may hold the second flag fixed when
varying the first momentum and adjust the comparison smoothly.

\subsection{The limit in the coupling}

Take \(e\to0\) first at fixed \(r,\rho_i,h_i,\tau\). By
Lemma~\ref{lem:pole} we need only examine
\eqref{eq:pole} and \(\mathcal L_e(\Theta)\).
For \(S_X\) the mixed derivative in \eqref{eq:pole} vanishes
identically and the limit is \(Z\cdot(S_X)_{ss}\).
For \(S_Y\) the expression already has the product \(\alpha Z\),
so it is enough to evaluate it on \(\mathcal T\). There
\((S_Y)_s=0\) exactly by Lemma~\ref{lem:phase}, giving
\(Z\cdot(S_Y)_{tt}\) in the limit.

In \eqref{eq:realize}, \(B^o\) is independent of \(t\) on every
aligned surface. The term \(A^o\) is proportional to \(\alpha^2\)
and need only be evaluated on \(\mathcal T\). There all its factors
are independent of \(s\) in parallel frames, by
Lemmas~\ref{lem:phase} and~\ref{lem:primitive}. Consequently
\eqref{eq:theta} tends to
\begin{equation}\label{eq:coupling-limit}
 \tfrac12(A^o)_{tt}+\tfrac12(B^o)_{ss}
            -(C_*+c_X^o C_X^o+c_Y^o C_Y^o)_{st}.
\end{equation}
All other terms have smooth limits. In particular the term of
\(C_*\) bilinear in the two sides has a factor from \(X\) which
vanishes all along \(\mathcal T\) at zero tilt. In its linear
variation away from \(\mathcal T\) only this factor needs to be
differentiated. The term \(lP\cdot S_X/2\) is quadratic in the
first data and \(kQ\cdot S_Y/2\) is quadratic in the second.

To be precise about using the shift identity on the second test,
after removing the two terms of Lemma~\ref{lem:pole}, the
remaining formula is quadratic in the first normal data, their
surface derivatives and the plane variables.
All of these vanish on \(\mathcal T\) at zero plane variables
and \(\alpha=0\). Hence its quadratic term uses only their first
variations. These are the variations of \(P,S_X,j_X\) on the
first side and the values of \(Q,S_Y,j_Y\) on \(\mathcal T\)
on the second, with the amplitudes included. A first variation
of a first-side vector perpendicular to \(n\) and vanishing on
\(\mathcal T\) is still perpendicular to the central \(n\).
Its variation of the identity \(P_s=-S_X\times n\) uses only the
central \(n\) for the same reason. All derivatives can be taken
on smoothly parametrized surfaces, using parallel frames based
at their origins. Thus the algebra of Proposition~\ref{prop:shift}
applies to these first variations, with the error from
\eqref{eq:approximate} treated next. Scalar corrections \(L_X,L_Y\)
are kept separately in \eqref{eq:coupling-limit}.

\subsection{The weak angular direction of the second sphere}

Take \(\rho_Y\to0\) with \(h_Y=\rho_Y^3,\ r=h_Y^{-6}\)
and \(\rho_X,h_X,\tau\) fixed. In this section a superscript
\(0\) on a limiting scalar side expression means evaluation at
the round sphere, retaining the differentiated momentum terms.
The tilts must first be shifted as in \eqref{eq:scaling}.

\begin{lemma}\label{lem:weaklimit}
For both tests, at \(Z=0\), the limiting expression as \(e\to0\)
and then \(\rho_Y\to0\) is obtained as follows.
\begin{enumerate}
\item Use the right side of \eqref{eq:identity} in the shifted
variables and add \((L_X)_{ss}/2+(L_Y)_{tt}/2\), taking the scaled
limits just described. For the second test take the quadratic
terms at the central flags.
\item In the second test also add an error depending only on
\(\alpha^2\) and the central flag. It is bounded by
\(C(\rho_X+h_X+h_X^2/\rho_X^2)\alpha^2\), independently of \(r\)
and of \(\tau\).
\end{enumerate}
For the first test convergence is in \(C^2\) in the flags,
coefficient by coefficient in the scaled variables.
\end{lemma}

\begin{proof}
We first justify use of \eqref{eq:primitives} before taking a limit
in a possibly singular expression. At \(\alpha=0\) these identities
are exact. For the second test the only defect is in \(Q_t=-T_Y\).
The first and second \(t\) derivatives of \(Q\) in the calculation
may be replaced by \(-T_Y,-(T_Y)_t\) with errors
\(O(\rho_Y^{64})|\alpha|\) by \eqref{eq:approximate}. The \(s\)
derivative and mixed derivative vanish identically.
We substitute only the derivatives at the given point, leaving
the value of \(Q\) unchanged. In \eqref{eq:second-coefficient}
and \eqref{eq:coupling-limit}, a bound for the resulting coefficient
error is
\[
           C(\rho_X,h_X,\tau)\rho_Y^{64} r^2 h_Y^{-2}
             =O(\rho_Y^{22}).
\]
Here is a count of the factors before cancellation. The first
columns and their surface derivatives are \(O(r)\) in coefficients
by \eqref{eq:columns}. The tilts in \eqref{eq:scaling} cost at most
\(C/h_Y\). The velocities and the four first derivatives of
velocities in \eqref{eq:second-coefficient} therefore cost at most
\(Cr/h_Y\). The gradients in that equation cost at most \(C/h_Y\).
Two velocities can be paired in the bracket with \(D^{-1}\) bounded,
while the factor \(D\) in the gradient term pairs only two gradients.
The remaining terms have at most one factor of \(R\) or its surface
derivatives. The scalar correction containing \(\rho_Y^{-2}\)
is independent of \(Q\). This proves the stated bound by bilinearity.
It is also valid in the presence of the displacement
\(Z=\widetilde Z/\sqrt r\). Thus we may use the exact differential
identities in the algebra before taking the limit.

Next compare \eqref{eq:coupling-limit} with the left side of
\eqref{eq:identity} and the two extra scalar corrections. We give
the difference explicitly. Define
\[
\begin{aligned}
 \Delta R_X&=R_X-rI/2-U_Xpp^t,& \Delta F&=F-fp,\\
 \Delta R_Y&=R_Y-rI/2-U_Yqq^t,& \Delta G&=G-g_*q,
\end{aligned}
\]
\[
\begin{aligned}
 \Phi_X(Q)&=Q\cdot\Delta R_X Q+(p\cdot Q)(\Delta F\cdot Q),\\
 \Phi_Y(P)&=P\cdot\Delta R_Y P-(q\cdot P)(\Delta G\cdot P).
\end{aligned}
\]
Here \(f=-8/9\), \(g_*=3/4\), and the second sphere matrices are
transported. Directly from \eqref{eq:desired} and \eqref{eq:realize},
\[
 B^o-B_*-L_X=-\Phi_Y(P)-c_X^o H_X^o,\qquad
 A^o-A_*-L_Y=-\Phi_X(Q)-c_Y^o H_Y^o.
\]
In particular the growing scalar part of \(R\) cancels identically.
Subtract
\(\tfrac12(A_*+L_Y)_{tt}+\tfrac12(B_*+L_X)_{ss}-(C_*)_{st}\)
from \eqref{eq:coupling-limit}. The variable-speed identities
following Lemma~\ref{lem:transfer} give the difference
\[
\begin{aligned}
 -\tfrac12\big(&(\Phi_Y(P))_{ss}
                   +c_X^o(1-l/l_0)(H_X^o)_{ss}\big)\\
 -\tfrac12\big(&(\Phi_X(Q))_{tt}
                   +c_Y^o(1-k/k_0)(H_Y^o)_{tt}\big).
\end{aligned}
\]
In the second test this formula is understood on the first
variations described above, with the primitive error already bounded.

The first line tends to zero with two flag derivatives for fixed
first-side parameters. Indeed \(\Delta R_Y,\Delta G,l-l_0\)
are \(O(\rho_Y)\) in the required smooth norms by
\eqref{eq:remainder} and \eqref{eq:signed-curvature}. These
quantities are independent of \(s\) in parallel frames.
The second line vanishes in the first test. In the second test
it is \(O(\rho_X+h_X+h_X^2/\rho_X^2)\alpha^2\).
For this, \(\Delta R_X,\Delta F,k-k_0\) are independent of \(t\)
and have the indicated bound by \eqref{eq:base-curvature},
\eqref{eq:signed-curvature} and \eqref{eq:vertical-cometric}.
The values of \(Q,Q_t,Q_{tt}\) on \(\mathcal T\) are bounded
by \(C|\alpha|\) independently of the first-side parameters.
Indeed the \(t\)-flow used to define \(Q^\circ\) keeps \(p\)
fixed, and the factor \(\exp(\mathbf k\,\varphi(p))\) has unit
norm. This proves the second assertion without any estimate
involving \(\tau\).

For the remaining limits on \(Y\), use \eqref{eq:weak} with
\(V=W_Y,\ z=z_Y,\ D=D_Y,\ j_*=j_Y\). By \eqref{eq:remainder}
and \eqref{eq:Gbound} the matrix term and the vector \(G_h'\)
have limits determined by
\[
   R_Y-rI/2\longrightarrow U_Yqq^t,\qquad
   G_{h_Y}\longrightarrow \tfrac12\big((v\cdot m_{\mathrm{phys}})q\big)_t.
\]
Also \((n\cdot E_{h_Y} n)_{tt}\to0\), by \eqref{eq:remainder}
and \eqref{eq:motion}. The remaining scalar derivatives are
exactly
\[
 T_{11}''=\kappa W^2(F_1^2+\lambda\Psi|_{a=b=1}),\qquad
       \rho_Y^{-2}D(N_Y)_{tt}=W^2D(N_Y).
\]
All these operations converge with flag derivatives. At \(\alpha=0\)
the final term in the first identity of \eqref{eq:weak} is zero
on \(Y\).
For the second test, \(n\cdot Z_Y=0\) along the entire central
surface. Thus \eqref{eq:primitive2} gives
\[
 \frac{\eta_Y}{h_Y}\big((\mathfrak t_Y D_Y)_t+(n\cdot j_Y)_{tt}\big)
  =30\eta_Y(d_Y(v)H_Y)_{tt}
       +O(\rho_Y^{64}/h_Y)|\alpha\eta_Y|.
\]
The replacement of the derivatives of \(Q\) in \(D_Y\) is
within the same error. The bounded coefficients of the bracket
on the right of \eqref{eq:identity} follow from the second line
of \eqref{eq:weak} on each side, since each \(j_i'\) is bounded.
This proves every claimed limit.
\end{proof}

\subsection{Moving the two angular axes apart}

\begin{lemma}\label{lem:Z}
In the same limits as in Lemma~\ref{lem:weaklimit},
the bracket square on the right of
\eqref{eq:identity} tends to zero and the sole additional term
from \(Z=\widetilde Z/\sqrt r\) is \(|\widetilde Z|^2/4\).
The convergence for the first test is in \(C^2\) in the flags.
\end{lemma}

\begin{proof}
At \(Z=0\) the vector in the bracket on the right of
\eqref{eq:identity} has bounded coefficients independent of \(r\),
as the derivatives of \(rI\) vanish. The scaled \(Y\) terms were
checked in Lemma~\ref{lem:weaklimit}. Thus the inverse of \(R\)
makes this loss \(O(1/r)\).

To track the other terms, replace \(S\) by \(S+Z\) in
\eqref{eq:limiting-data}, leaving \(j_1,j_2\) unchanged.
The added horizontal columns are \(-Z\cdot y,Z\cdot x\),
depending only on \(t,s\), respectively. The gradient changes by
\((-kp\cdot Z,lq\cdot Z,Z\times n)\).
Its added angular component is constant. Therefore the large
angular velocities in the second line of
\eqref{eq:second-coefficient} see no new angular derivatives.
The only terms in the fourth line involving the new horizontal
columns pair with scalar tilts. The possibly large coefficients
\(F\cdot A_v\) and \(G\cdot B_v\) in \(\mathcal P,\mathcal Q\)
are multiplied by \(V_t\) and \(-J_s\), unchanged by the new
columns. The other scalar combinations use only
\(F\cdot B_v\) and \(G\cdot A_v\). These and the scalar tilts
are \(O(1/h_Y)\) in coefficients at the fixed first-side
parameters. Every new term here has at least one factor
\(Z=\widetilde Z/\sqrt r\). Thus even the bound
\(O(1/(\sqrt r h_Y^2))=O(h_Y)\) suffices for the error.
The term \eqref{eq:pole} has the bounded coefficients computed
above after the \(e\) limit.

For the angular parts use the notation in the proof of
Proposition~\ref{prop:shift}. With or without \(Z\), the sum of
the angular parts of \(L_c,L_d\) is \(RT+C+D\), where \(C,D\)
now use the changed scalar \(w,z\). The difference of the
angular parts is \(R(T_X-T_Y)+C-D\).
In these expressions \(C,D\) have coefficients \(O(1/h_Y)\)
since \(R_s,R_t\) are bounded. The cross term of this difference
in the bracket square has no remaining factor of \(r\) because
the bracket uses \(R^{-1}\). Its change is again
\(O(1/(\sqrt r h_Y^2))\).
For \(T_Z=Z\times n\), the terms with a remaining large factor
are thus exactly
\[
   -\tfrac12 (RT)\cdot T_Z
    +\tfrac14\big((T+T_Z)\cdot R(T+T_Z)-T\cdot RT\big)
     =\tfrac14 T_Z\cdot R T_Z .
\]
These formulas use \eqref{eq:primitives}, valid up to the errors
estimated in Lemma~\ref{lem:weaklimit}. Since \(R=rI+O(1)\), the
result follows. Bounds here may depend on \(\rho_X,h_X,\tau\),
which remain fixed during this limit.
\end{proof}

\noindent
The iterated limit of the first test is now
\begin{equation}\label{eq:first-test}
       \mathcal A_X(\tau)
                  +\mathcal B_Y^0(a_Y,\bar z_Y,\eta_Y,0)
                  +|\widetilde Z|^2/4 ,
\end{equation}
where \(\mathcal B_Y^0\) is the limit of \eqref{eq:side-form}
with its differentiated momentum terms retained. It controls
\(|a_Y|^2+\bar z_Y^2+\eta_Y^2\) uniformly by \eqref{eq:side-bound},
because \(F_1^2+P(N_Y)\) is bounded below.
The first expression is
\begin{equation}\label{eq:active}
       \mathcal A_X(\tau)
       =\mathcal B_X^*(W_X,z_X;D_X,j_X)+\tfrac12 (L_X)_{ss}.
\end{equation}
It has no dependence on the second flag. In particular all
terms involving \(Q^\circ\) are absent from the first test.
For the second test we take the quadratic term of this same
expression in its normal variables, that is, one half of the
corresponding Hessian. Its independence of \(\alpha\) is important
in the last step.

\section{The estimate on the first sphere}\label{sec:leading}

Throughout this section take \(\alpha=0\) and suppress the subscript
\(X\) in \(h,\rho,a,\eta,d\). Thus \(W_X=a+(\eta/h)n\).
Use \(z_*=\bar z_X,\ \sigma=-1,\ f=f_1,\ C=\eta d(v)+d(u)\).

\subsection{Reduction to three axes}

\begin{proposition}\label{prop:axes}
At \(\tau=0\) the first term of \eqref{eq:first-test} satisfies
\begin{equation}\label{eq:axes-bound}
 \mathcal A_X(0)\ \ge\ c_8\mathcal D_X,\qquad
 \mathcal D_X=|a|^2+z_*^2+(\eta F_1+F_2)^2+(1+\eta^2)P(N_X).
\end{equation}
Here \(c_8>0\) is uniform for small \(\rho>0\) and then small
\(h>0\). The zero set consists precisely of the axis circles,
with \(a=0,\ z_*=0,\ \eta=-u_i\) on axis \(i\). The normal
Hessian is positive definite.
\end{proposition}
\begin{proof}
Use \eqref{eq:weak} with \(D=d(u)\), \(j_*=J_b\). The
singular term with \((\mathfrak t d(u))'\) cancels the
second derivative of \(n\cdot J_u(n)\), by Lemma~\ref{lem:column}
and \eqref{eq:Pprime}. Define \(m_*=(\eta I+D_u)n\) in
the physical frame. The remaining terms give
\[
\begin{aligned}
 \mathcal A_X(0)={}& K z_*^2-z_*(f\cdot a+C)'
                   +\tfrac14(f\cdot a+C)^2\\
  &+\tfrac12 a\cdot R_h'' a+a\cdot(\eta G_h'+J_b'')\\
  &+\tfrac12(\eta^2 T_{11}+2\eta T_{12}+T_{22})''
                           +\tfrac12(m_*\cdot\overline E_h m_*)'' .
\end{aligned}
\]
Indeed the tangent restriction of \(\overline E_h\) is that of
\(E_h\), while \(n\cdot pp^t=0\) and \(n\cdot T_{12}n=T_{12}(N)\).
We compare this formula to \(\mathcal B_X(a,z_*,\eta,1)\)
of \eqref{eq:side-form}.

For the vector term we claim
\[
  \big|\eta G_h'+J_b''-\mu\sigma(p C)''\big|
      \le C_{11}(\rho+h/\rho^2)\sqrt{\mathcal D_X}.
\]
For the moment homogenize the formula by replacing \(J_b''\)
by \(\zeta J_b''\) and \(C\) by \(\eta d(v)+\zeta d(u)\)
with \(\eta^2+\zeta^2=1\). On this compact space the difference
is \(O(\rho+h/\rho^2)\) with one flag and parameter-direction
derivative, by \eqref{eq:Gbound}, Lemma~\ref{lem:column},
\eqref{eq:fit} and \eqref{eq:error-C}. At the zeros of
\(F^2+P\) we have \(\eta=-u_i\zeta\) on an axis \(i\).
In this comparison primes on the first two terms are for
\(\gamma=\gamma^0+h\chi_v\), and those on the model term
\(\mu\sigma(pC)''\) are for \(\gamma^0\). The frames have
the same initial basis. Changing the speed in one or two frame
derivatives of a uniformly bounded smooth vector costs \(O(h)\)
in these norms by \eqref{eq:transport}.
Along that whole axis geodesic \(\mathfrak t=0\) and \(R^0 n\)
is a constant multiple of the parallel vector \(n\), by
\eqref{eq:baseweak}. Thus \(G_h'=((R_h-R^0)n)''/h\).
The difference vanishes there by \eqref{eq:fit-axis} and the
vanishing of \(C\). The mean value estimate and homogeneity give
the claim, since \(F^2+P\) controls squared distance to these
zeros on the normalized space.

The last scalar term is \(O(\rho+h/\rho^2)\mathcal D_X\).
Indeed the constant physical part \(\mu vv^t\) in
\eqref{eq:Eextension} has zero derivative, and \(m_*\) and
its first two physical time derivatives are bounded by
\(C\sqrt{\mathcal D_X}, C\rho\sqrt{\mathcal D_X},
C\rho^2\sqrt{\mathcal D_X}\), respectively. This follows by the
same normalization, since \(m_*=0\) on the indicated axes with
\(\eta=-u_i\), and the derivatives use \eqref{eq:motion}.
The remaining matrix and scalar errors are
\(O(\rho+h/\rho^2)\mathcal D_X\) by \eqref{eq:remainder},
\eqref{eq:signed-curvature} and \eqref{eq:error-C}.
Applying \eqref{eq:side-bound} proves \eqref{eq:axes-bound}.
At the indicated zeros every term vanishes, since
\(\eta F_1+F_2\) and \(C\) vanish along the axis,
\(m_*=0\), and all scalar momentum corrections are constant there.
For the normal Hessian write \(N=\epsilon e_i+\xi+O(|\xi|^2)\),
\(\xi\perp e_i\), and \(\eta=-u_i+\eta_1\).
The quadratic term of \(\mathcal D_X\) is
\[
 |a|^2+z_*^2+\big(\epsilon\eta_1+(u-u_i v)\cdot\xi\big)^2
                         +(1+u_i^2)|\xi|^2 .
\]
It is positive definite with a uniform lower bound for either
orientation and every point of the three circles. This proves the
Hessian assertion.
\end{proof}

\subsection{A harmonic on the first two axes}\label{sec:harmonic}

In the calculations of limiting coefficients below, take \(h=0\)
after forming the quadratic test in \(\tau\) at an axis.
Thus \(f=f^0\) and \(\gamma=\gamma^0\). We first record a fact
concerning \(D_1\) in \eqref{eq:x-height}.

For an oriented axis \(i\) write \(N=\epsilon e_i\),
\(\epsilon=\pm1\). Let \(\langle\,\cdot\,\rangle_i\) denote the
mean over its unit-time period \(2\pi/\omega_i\).
For functions on these circles we compare norms after rescaling
to phase of period \(2\pi\).

\begin{lemma}\label{lem:harmonic}
On each of the first two axis circles
\(\|D_1-G_0\|_{H^1}=O(\rho)\) and
\begin{equation}\label{eq:harmonic-mean}
\left\langle D_1^2-\frac{(D_1')^2}{K}\right\rangle_i
                     =\rho(a_3-a_i)+O(\rho^2).
\end{equation}
On axis 3, \(D_1,G_0,J_0\) vanish identically.
\end{lemma}
\begin{proof}
On axes 1 and 2, respectively, the transverse direction in physical
coordinates is \(\epsilon(1-\rho a_i)e_i\), by
\eqref{eq:base-curvature}. Lemma~\ref{lem:conformal} implies
\[
 D_1=\sigma\epsilon p_2+O(\rho)\ \text{ on axis 1},
      \qquad D_1=\sigma\epsilon p_1+O(\rho)\ \text{ on axis 2}
\]
in \(C^1\) in unit time. The displayed leading terms equal
\(G_0\) by \eqref{eq:harmonic-data}. The
assertions on axis 3 follow from reflection in the first equator
and \eqref{eq:harmonic-data}.

For the mean calculation take \(j=2\) on axis 1 and \(j=1\)
on axis 2. The two physical coordinates on the circle are \(p_j,p_3\).
Use the phase \(\theta=\omega_i s\) in unit time \(s\), choosing
the origin on the axis circle. Write \(p_j^0,p_3^0\) for the
round coordinate functions of this phase with the same orientation
and starting point. They are first harmonics, and
\(p_j-p_j^0,\ p_3-p_3^0=O(\rho)\) in every fixed smooth norm,
by the speed formula of Section~\ref{sec:base}.
The form
\[
 (u,v)\mapsto\big\langle uv-u'v'/K\big\rangle_i
\]
at \(\rho=0\) annihilates the first harmonic in either entry by
integration by parts. In fixed phase its change as a bounded form
on \(H^1\) is \(O(\rho)\) by \eqref{eq:base-curvature}. It follows that replacing \(D_1\)
by \(\sigma\epsilon p_j^0\) costs \(O(\rho^2)\) in the
quadratic mean. We have
\((d p_j^0/ds)^2=\omega_i^2(p_3^0)^2\) and
\(\omega_i^2=1+\rho a_i+O(\rho^2)\).
In the next display the coordinates inside the averages are
evaluated at \(\rho=0\). Thus
the term of order one in \(\rho\) is
\[
\begin{aligned}
 &\rho\left(-\frac{a_i}{2}+
       4\left\langle(a_jp_j^2+a_3p_3^2)p_3^2\right\rangle_i\right)\\
 &\qquad=\frac{\rho}{2}(-a_i+a_j+3a_3)=\rho(a_3-a_i).
\end{aligned}
\]
We used \(\langle p_j^2p_3^2\rangle_i=1/8\),
\(\langle p_3^4\rangle_i=3/8\) and \(a_1+a_2+a_3=0\).
In particular the leading coefficient is strictly positive for
both circles.
\end{proof}

\subsection{Allowing the momenta and the planes to move}

We compute the quadratic terms in \(\tau\) and the normal
variations at each zero of Proposition~\ref{prop:axes}.
By \eqref{eq:Pprime} and \eqref{eq:weak} the part with a factor
\(1/h\) after inclusion of \eqref{eq:extra} is exactly
\begin{equation}\label{eq:singular-active}
          \frac{\tau(1+\eta)}{h}(n\cdot J_0(n)-P_{V_H})'' .
\end{equation}
On each of the first two axes \(1+\eta=0\) at the central zero
and \(n\cdot J_0(n)-P_{V_H}=0\) along the axis, as
\(\mathfrak t=\mathfrak t'=0\). Their product vanishes to second
order in the normal variables. On axis 3 the latter scalar
vanishes to second order by itself, since
\(\mathfrak t,\mathfrak t',a_{V_H},\phi_H\) all vanish there.
Taking surface derivatives
preserves these orders, since the axes are invariant under
\eqref{eq:motion}. Consequently \eqref{eq:singular-active} makes no
contribution to the joint quadratic test at any axis, for every
fixed \(h>0\). This is why \(h\) is fixed before \(\tau\).

The remaining linear terms in \(\tau\) at a central zero vanish
as well. The transverse expression and its first time derivative
vanish there, as do \(a\) and \(z_*\). The last term in
\eqref{eq:harmonic-data}, contracted with \(\eta n/h\), and
the correction with \(d(u)G_0\) give \(\tau(C G_0)''/2=0\).
Thus the first \(\tau\) derivative vanishes \emph{before} taking
the limit in \(h\). All other coefficients of the joint quadratic
form extend continuously to \(h=0\).

Denote the variation of the two transverse components
of \(N\) and of \(\eta\) by \(\xi\). Put a dot on \(C\) for its
first variation at the axis with \(\eta=-u_i\). A prime after the
dot differentiates the resulting variation of geodesic data in
unit time. Estimate \eqref{eq:error-C} gives
\begin{equation}\label{eq:dot-bounds}
|\dot C|\le C_9|\xi|,\qquad
      |\dot C'|+|\dot C''|\le C_9\rho|\xi|.
\end{equation}

Indeed, along a smooth variation with initial velocity \(\xi\),
both \(F\) and \(\sqrt P\) are \(O(|t|\,|\xi|)+o(|t|)\)
at variation time \(t=0\). Divide \eqref{eq:error-C} by
\(|t|\), use the ordinary derivative of \(F\) for the first
bound, and pass to the limit.
The choice of lift of \(\xi\) along the axis circle is immaterial
since \(C\) vanishes there identically. Write \(a\) for the first
variation of the perpendicular tilt.

Minimize in the scalar horizontal tilt \(z_*\) in \eqref{eq:weak}. For
\(D=C+f\cdot a+\tau D_1\) the relevant terms are
\[
 K\big(z_*-D'/(2K)\big)^2+
            \tfrac14\big(D^2-(D')^2/K\big).
\]
In the quadratic form at an axis we take the first variation
of \(z_*\) and use \(D=\dot C+f\cdot a+\tau D_1\).
In \eqref{eq:harmonic-cross}--\eqref{eq:harmonic-scalar} below
the coefficients are evaluated in the limit \(h\to0\) at fixed
\(\rho\), as specified at the start of Section~\ref{sec:harmonic}.
In particular the term
\[
 \frac{h\tau}{2}\,a\cdot\big(d(v)^\sharp G_0\big)''
\]
from the perpendicular part of the last column in
\eqref{eq:harmonic-data} tends to zero. Its pairing with the
parallel part \(\eta n/h\) is retained.
At \(\tau=0\) the remaining form in \((\xi,a)\) after this
minimization is bounded below by \(c_{10}(|\xi|^2+|a|^2)\)
independently of small \(\rho\), by \eqref{eq:axes-bound} and the nonvanishing
of \(F_1\) on the three axes. The coefficient of \(\tau\) linear
in these variables is
\begin{equation}\label{eq:harmonic-cross}
\begin{aligned}
 \mathcal{R}_i(\xi,a)={}&
 \tfrac12\big(\dot C D_1-\dot C' D_1'/K+(\dot C G_0)''\big)\\
 &+a\cdot\big(J_0''+\tfrac12 D_1 f-\tfrac1{2K}D_1' f'\big).
\end{aligned}
\end{equation}
Indeed the cross terms of \(D^2-(D')^2/K\) give the displayed
terms with \(D_1,D_1'\), and \(a\cdot(\tau J_0)''\) supplies
\(\tau a\cdot J_0''\). The \(h\tau\) term in \eqref{eq:harmonic-data} paired with
\(\eta n/h\) and the linear term of \eqref{eq:extra} give
\(\tau(\eta d(v)G_0+d(u)G_0)''/2\). Its first variation is
\(\tau(\dot C G_0)''/2\), because \(C\) vanishes along the circle.
The pure coefficient of \(\tau^2\) is
\begin{equation}\label{eq:harmonic-scalar}
\tfrac14\big(D_1^2-(D_1')^2/K\big)
                                   +\tfrac12(Q^{\mathrm{harm}})'' .
\end{equation}

\begin{lemma}\label{lem:smallcross}
Give \(\xi\) its Euclidean norm in the specified three components
and \(a\) its Euclidean angular norm. On each of axes 1 and 2,
\(\langle\|\mathcal R_i\|^2\rangle_i=O(\rho^2)\) in the dual norm.
On axis 3 the functional vanishes.
\end{lemma}
\begin{proof}
On axes 1 and 2,
\[
 G_0''=-G_0+O(\rho),\qquad
 G_0'=\begin{cases}
          -\sigma p_3+O(\rho) & (i=1),\\
           \sigma p_3+O(\rho) & (i=2).
       \end{cases}
\]
These formulas hold with either orientation and in any fixed
smooth norm, by \(s_i(p)=1+O(\rho)\).

Expand \((\dot C G_0)''\) in \eqref{eq:harmonic-cross}. The coefficient of \(\dot C\)
in the first line is \((D_1+G_0'')/2\), of \(L^2\)-norm
\(O(\rho)\). The coefficients of \(\dot C'\) and \(\dot C''\)
are bounded in \(L^2\). Apply \eqref{eq:dot-bounds} to estimate the first line.
For the second line, at \(h=0\) equation \eqref{eq:harmonic-data} gives
\[
\begin{aligned}
 J_0&=\tfrac{\sigma}{2}(G_0p-k_0 G_0'x)+O(\rho),\\
 J_0'&=\tfrac{\sigma}{2}
     \big((1-k_0^2)G_0'p-k_0(G_0+G_0'')x\big)+O(\rho)
                   =\tfrac12 G_0'f+O(\rho)\quad\text{in }C^1 .
\end{aligned}
\]
Consequently the coefficient vector of \(a\) is
\(\tfrac12(G_0''+D_1)f+\tfrac12(G_0'-D_1'/K)f'+O(\rho)\)
in \(L^2\). Lemma~\ref{lem:harmonic} gives the required bound.
On axis 3 the functions and all the time derivatives that multiply
the variations vanish.
\end{proof}

\subsection{A periodic correction and the remaining circle}

For each of axes 1 and 2 of \(X\) define
\[
 B_i^{\mathrm{harm}}=
 \tfrac14\big(D_1^2-(D_1')^2/K\big)
                 -\frac{\|\mathcal R_i\|^2}{2c_{10}} .
\]
It is a smooth function of position on the circle with the same
value for both orientations. Indeed reverse the momentum and the
two momentum variations, leaving \(\eta\) unchanged.
Then \(G_0,D_1,\dot C,J_0\) change sign, \(f\) stays fixed, and
each time derivative contributes an additional sign. Thus the
first line of \eqref{eq:harmonic-cross} is unchanged and the coefficient of \(a\) changes
sign. The norm is invariant. By \eqref{eq:harmonic-mean} and
Lemma~\ref{lem:smallcross},
\[
       \big\langle B_i^{\mathrm{harm}}\big\rangle_i
       =\tfrac{\rho}{4}(a_3-a_i)+O(\rho^2)>0
\]
for sufficiently small \(\rho\).

Let \(b_i\) be the unique periodic function of mean zero solving
\[
        \tfrac12 b_i''=\big\langle B_i^{\mathrm{harm}}\big\rangle_i
                                  -B_i^{\mathrm{harm}} .
\]
The right side has mean zero in unit geodesic time. Integrate
once, choose the constant so that this primitive has mean zero,
and integrate again, fixing the final mean. The homogeneous
equation has only constants as periodic solutions, giving
uniqueness. Reversal preserves the second derivative and the
time mean, so the two orientations give the same \(b_i\) as a
function of position. Extend \(b_i\) smoothly to the base by projection
in a tubular neighborhood and multiplication by a cutoff equal to
one near the circle. On this base use
\begin{equation}\label{eq:harmonics}
Q^{\mathrm{harm}}(n)=
             N_1^2 b_1(p)+N_2^2 b_2(p).
\end{equation}

Its restriction to an axis \(j=1,2\) is \(b_j\)
along the full geodesic, since \(N_j^2=1\) there.
It vanishes quadratically in the momentum near the third axis.
Thus even at intersections of base circles their prescriptions do
not interfere.

\begin{proposition}\label{prop:third}
For the choices in \eqref{eq:order} through \(e\), the test
\(\mathcal F_e\) at \(\alpha=0\) is nonnegative and its only
zeros are on \(\mathcal T\) with \(A=B=Z=0\).
Its normal Hessian is positive definite there.
\end{proposition}

\begin{proof}
First consider \eqref{eq:first-test} after the limits
\(e\to0\) and then \(\rho_Y\to0\) with \(r=\rho_Y^{-18}\).
The loss from the linear coefficient \eqref{eq:harmonic-cross}
in the limiting quadratic test as \(h\to0\) is bounded by
\[
 |\tau\mathcal R_i(\xi,a)|\le
       \tfrac{c_{10}}2(|\xi|^2+|a|^2)
         +\tau^2\frac{\|\mathcal R_i\|^2}{2c_{10}} .
\]
On the first two axes \eqref{eq:harmonic-scalar} and
\eqref{eq:harmonics} leave
\(\tau^2\langle B_i^{\mathrm{harm}}\rangle_i\) after this loss.
The completed square controls the scalar tilt. With
\eqref{eq:first-test} this proves positive definiteness in the
normal variables and \(\tau\) on the first two axes, uniformly
over the second flags. It persists for fixed sufficiently small
\(h>0\) by the coefficient convergence just proved.

At the third axis all first data in \eqref{eq:Xmap},
\eqref{eq:x-height} and \eqref{eq:harmonic-data} vanish on the
whole geodesic. Each term of \(L_X\) vanishes to second order
in transverse momentum. In particular \(T_{22}\) is quadratic
in \(N_1,N_2\), both \(d_X(u)\) and \(G_0\) vanish, and
\(n\cdot J_0(n)-P_{V_H}\) vanishes quadratically. The new
term involving \(\overline E_h\) in \(B_b\) vanishes quadratically
as well, because \(D_u n=0\). For fixed \(h>0\)
the value and differential of \eqref{eq:first-test} stay zero on
this set for all \(\tau\), with positive normal Hessian for small
\(\tau\). Thus Lemma~\ref{lem:compact} and compactness off the
three axes give the claimed conclusion for \eqref{eq:first-test}
when \(\tau>0\) is sufficiently small.

The return to finite parameters requires exact stationarity.
On \(\mathcal T\), at zero tilts the first normal data vanish
along the whole surface for \(\alpha=0\), since
\(P,S_X,j_X\) do. In \eqref{eq:realize} the entries containing
these data are products of two such factors, except \(L_X\)
which already has the required vanishing. All terms from the
second side are zero. Surface derivatives preserve this order.
The expression \eqref{eq:pole} has the additional factor \(Z\).
Hence both value and differential are zero there for fixed
\(e,\rho_Y,r\) by Section~\ref{sec:fixed}. This verification also
applies in each intermediate limit. By the \(C^2\) convergence
proved in Section~\ref{sec:limits} and the observation following
Lemma~\ref{lem:compact}, choose \(\rho_Y>0\) small with
\(h_Y=\rho_Y^3,\ r=h_Y^{-6}\), then \(e>0\) small. These choices give the same
zero set and a positive normal Hessian for \(\mathcal F_e\).
Here is the uniformity argument for the ten unbounded plane
variables in this passage. The quadratic part of
\(\mathcal A_X(\tau)\) in \((a,z_*,\eta)\) is independent of
\(\tau\). In \eqref{eq:active} the data \(D_X,j_X\) enter only the
linear and constant terms in the shifted variables, and \(L_X\)
is independent of those variables. Dividing \eqref{eq:axes-bound}
by the square of a common dilation and letting the dilation tend
to infinity gives a lower bound
\[
 c_8\big(|a|^2+z_*^2+\eta^2(F_1^2+P(N_X))\big)
\]
for this quadratic part. The angular factor has positive minimum.
The second sphere has the same control by \eqref{eq:side-bound},
and the last term of \eqref{eq:first-test} controls
\(\widetilde Z\). Thus the completion of squares in
Section~\ref{sec:calculus} applies, first when returning from
\(\rho_Y=0\), and then at the chosen \(\rho_Y\) when returning
from \(e=0\). At each step the minimizing section over
\(\mathcal T\) is identically zero by stationarity, and the
minimized functions converge in \(C^2\). At \(\mathcal T\)
the shifts vanish, so the original tilts are indeed zero.
\end{proof}

\section{Strict positivity and all three projections}\label{sec:final}

We apply Lemma~\ref{lem:compact} to the test \(\mathcal F_e\)
with parameter \(\alpha\). At \(\alpha=0\) the only zeros are
given by Proposition~\ref{prop:third}.
The first derivative in \(\alpha\) is zero there at fixed
parameters. The first normal data and the tilts vanish,
\eqref{eq:pole} contains \(Z\), and the mixed products in \(C_*\)
that are linear in \(\alpha\) contain \(P,S_X\) or \(j_X\).
These factors vanish along the full central surfaces. Every other
term of \eqref{eq:realize} depending on \(\alpha\) is quadratic
in \(\alpha\).

\subsection{The calculation for the second sphere}

We need the quadratic term in the normal variables and \(\alpha\).
Using Section~\ref{sec:limits}, take \(e\to0\), then
\(\rho_Y\to0\) with \(r=h_Y^{-6}\), at fixed
\(\rho_X,h_X,\tau\). The first term
is the normal quadratic term of \(\mathcal A_X(\tau)\) in the
shifted variables, which has no dependence on \(\alpha\).
There is a term \(|\widetilde Z|^2/4\). Except for the error in
Lemma~\ref{lem:weaklimit} we need only compute the second side of
\eqref{eq:identity} together with \((L_Y)_{tt}/2\) in the scaled
limit.

Use the round values
\[
 l=l_0=1/2,\quad g_*=3/4,\quad G^0=g_*q,\quad
 b_0=1/4,\quad \nu=b_0-l=-1/4.
\]
Here \(H_Y=q\cdot S_Y,\ J_Y=y\cdot S_Y\) carry the amplitude
\(\alpha\). Lemmas~\ref{lem:phase} and~\ref{lem:primitive} imply
\[
  Q=S_Y/b_0,\quad (H_Y)_t=\nu J_Y,\quad
  (J_Y)_t=-\nu H_Y,\quad
  D_Y=(g_*/b_0+l-\nu)H_Y=d_1 H_Y .
\]
In the last equality we used \eqref{eq:shift}.
The scalar \(C_Y=\eta_Yd_Y(v)=\eta_Y v\cdot m_{\mathrm{phys}}\)
is constant along the round geodesic. Denote \(a_Y,\bar z_Y\) by
\(a,z\) during this calculation. Put \(\mathcal D=C_Y+G^0\cdot a\).
The scalar terms of \eqref{eq:weak} become
\[
  z^2-z\big((\mathcal D)_t+d_1(H_Y)_t\big)
                +\tfrac14(\mathcal D+d_1 H_Y)^2 .
\]
Relative to the same terms with \(H_Y=0\) and \(z\) replaced by
\(z-d_1(H_Y)_t/2\), the difference is
\begin{equation}\label{eq:dy-difference}
 \frac{d_1}{2}\big(H_Y \mathcal D-(H_Y)_t(\mathcal D)_t\big)
             +\frac{d_1^2}{4}\big(H_Y^2-(H_Y)_t^2\big).
\end{equation}

We next compute the column contribution in the weak limit.
By \eqref{eq:ycol} and Lemma~\ref{lem:weaklimit} it equals
\[
           a\cdot (Z_Y)_{tt}+30 C_Y(H_Y)_{tt}.
\]
In the plane perpendicular to \(n\) we have
\(Z_Y=\beta_1 q H_Y+\beta_2 y J_Y\) with
\(\beta_1=45/4,\ \beta_2=135/16\). Since \(q_t=-ly,\ y_t=lq\),
the two coefficients solve
\[
 \begin{pmatrix}l^2+\nu^2&2l\nu\\2l\nu&l^2+\nu^2\end{pmatrix}
          \binom{\beta_1}{\beta_2}
         =\frac{d_1g_*}{2}\binom{1}{l\nu}.
\]
Differentiating twice thus gives
\[
         (Z_Y)_{tt}=-\frac{d_1}{2}H_YG^0+
                      \frac{d_1}{2}(H_Y)_t(G^0)_t .
\]
Also \(30(H_Y)_{tt}=-30\nu^2 H_Y=-d_1 H_Y/2\).
These terms cancel precisely the part of \eqref{eq:dy-difference}
linear in \(a,C_Y\). There is no change in the \(R_Y''\) term,
since the vertical tilt was shifted in \eqref{eq:identity} before
this calculation.

The first term of \(L_Y\) contributes
\(\Lambda\nu^2(J_Y^2-H_Y^2)\), and hence the residual is
\begin{equation}\label{eq:completion}
 \begin{aligned}
 \frac{d_1^2}{4}(H_Y^2-\nu^2J_Y^2)
           +\Lambda\nu^2(J_Y^2-H_Y^2)
     &=\frac{d_1^2(1-\nu^2)}{8}(H_Y^2+J_Y^2)\\
     &=\frac{3375}{2048}|S_Y|^2 .
 \end{aligned}
\end{equation}
This identity holds for all orientations and every position
of the two normals. The gain in \eqref{eq:completion} can vanish,
which is why the second term in \(L_Y\) was included.

\begin{lemma}\label{lem:positive-residue}
With \(\lambda_0=1/10\), for both signs \(\epsilon\) and every \(m\in S^2\),
\begin{equation}\label{eq:positive-residue}
 \frac{3375}{4096}(1+\epsilon\beta\cdot m)
             +\frac{\lambda_0}{2}W^2D(m)\ \ge\ 1/10.
\end{equation}
\end{lemma}
\begin{proof}
Write \(m=(x,y,z)\) and \(t=\beta\cdot m=(x+z)/\sqrt2\).
Since \(W(x+z)=-y(x+z)\) and \(Wy=2xz\), we obtain
\[
 W^2D(m)=2(x+z)^2(xz-y^2)=4t^2(xz-y^2).
\]
Here \(xz=t^2-(1-y^2)/2\) and \(y^2\le 1-t^2\). Thus
\[
 \tfrac12 W^2D(m)\ge t^2(3t^2-2)
        =1-4(1-t^2)+3(1-t^2)^2
        \ge 1-8(1+\epsilon t).
\]
As \(3375/4096>8/10\), the result follows. In particular at
\(m=-\epsilon\beta\), where the quaternionic term vanishes,
\(W^2D(m)=2\). The lower bound is attained there.
\end{proof}

Combining \eqref{eq:phase-rates}, \eqref{eq:completion} and
\eqref{eq:positive-residue}, the complete contribution of \(Y\)
to the limiting quadratic test is bounded below by
\begin{equation}\label{eq:strict}
         \mathcal B_Y^0\big(a_Y,\bar z_Y-d_1(H_Y)_t/2,\eta_Y,0\big)
                                      +\alpha^2/10 .
\end{equation}
In particular the additional positive coefficient is present
at the two directions where \(S^\circ=0\).

\subsection{Returning to all planes}

\begin{proof}[Proof of Theorem~\ref{thm:main}]
The error in Lemma~\ref{lem:weaklimit} can be made smaller than
\(\alpha^2/20\) by first taking \(\rho_X\) small, then
\(0<h_X\le\rho_X^3\) small. This order is compatible with all
previous requirements on \(X\). In particular choose \(\rho_X\)
so that the two positive means in Section~\ref{sec:harmonic}
hold, and then \(h_X\) so that the corresponding joint quadratic
tests in \(\tau\) are positive on the first two axes. Choose
\(\tau>0\) sufficiently small to retain the positive normal
Hessian of \(\mathcal A_X(\tau)\) at its third axis and to make
the first test positive off that axis in the limit.

At these fixed first-side parameters the limiting quadratic
test for \(\alpha\) is positive definite. Indeed it is bounded
below by the normal quadratic form of \(\mathcal A_X(\tau)\),
the first term of \eqref{eq:strict}, \(|\widetilde Z|^2/4\)
and \(\alpha^2/20\). The change of variables
\(\bar z_Y\mapsto\bar z_Y-d_1(H_Y)_t/2\) is a linear shift by a bounded
multiple of \(\alpha\). Including \(\alpha\) as a variable, it
has a uniformly bounded inverse. The shifts of
\eqref{eq:shift} are already incorporated in the chosen normal
coordinates \eqref{eq:scaling}. The first-side coefficients can
be large for small \(\rho_X\), but are fixed in the limits that
follow. The bound is therefore strict uniformly on the compact
family of unit normal variables.

By Lemmas~\ref{lem:weaklimit} and~\ref{lem:Z}, we can now choose
\(\rho_Y>0\) sufficiently small with \(h_Y=\rho_Y^3,\ r=h_Y^{-6}\),
and then \(e>0\) sufficiently small, retaining
both this positive definiteness and Proposition~\ref{prop:third}.
Choose them also to satisfy Propositions~\ref{prop:bundle}
and~\ref{prop:aligned}. The restriction on the return map
was needed only on \(\mathcal T\). In particular no global
uniform estimate on the coefficient of \(\alpha/e\) is needed.
Indeed the only term of \eqref{eq:pole} containing both
\(\alpha\) and \(1/e\) has the additional factor \(Z\). Its
quadratic term at \(\mathcal T\) uses \((S^\circ)_{st}=0\)
there. All higher-order terms in the normal variables are
estimated only after \(e\) has been fixed.

For fixed such \(e\), \(\mathcal F_e\) is smooth in all its
variables. Its leading quadratic part in the plane motions is
independent of \(\alpha\), since it comes from the normal
Hessian at \(\delta=0\). It is positive definite uniformly over
the compact aligned family. Hence the minimizing plane variables
stay in a fixed disk for \(\alpha\) in a neighborhood of zero
for these fixed parameters.
At \(\alpha=0\) its only zeros are given by
Proposition~\ref{prop:third}. The first derivative in \(\alpha\)
there is zero, and the full quadratic form in the transverse
variables and \(\alpha\) has just been shown positive definite.
Lemma~\ref{lem:compact} now gives a small fixed \(\alpha>0\)
for which the minimum of \(\mathcal F_e\) over all aligned flags
and all plane motions is strictly positive.

Apply Lemma~\ref{lem:compact} once more, with parameter \(\delta\),
to the sectional curvature on the full bundle of cotangent
two-planes. Its zeros at \(\delta=0\) are the aligned family, with
positive normal Hessian by Proposition~\ref{prop:aligned}.
Its first variation there is zero by Section~\ref{sec:variation}.
Its quadratic test in a local numerator, including all ten
normal directions, is exactly \(\mathcal F_e\). Evaluation with
normal displacement \(\delta u\) tests
\(M_z(u)+L_z(u)+C_z\) in the notation of Lemma~\ref{lem:compact}.
The denominator of the sectional curvature is smooth and strictly
positive on a finite system of normalized plane charts, so the
same lower bound up to a fixed positive factor holds for the
sectional curvature. This gives \(c_*\delta^2\) for all sufficiently
small \(|\delta|\). Evaluating on just one fixed aligned covector
pair gives the upper bound \(C_*\delta^2\) by Taylor's formula,
since both the value and first variation vanish there.
The cometric \eqref{eq:deformation} stays positive definite after reducing
\(\delta_*\) if necessary. Its inverse has strictly positive
sectional curvature on every two-plane when \(0<|\delta|<\delta_*\).
The global section in Section~\ref{sec:quotient}, followed by
\eqref{eq:physical}, identifies the underlying smooth manifold
with the claimed product.

The identities \eqref{eq:targets} give the three Riemannian
submersions by \eqref{eq:basic}. Each parameter \(\rho_X,\rho_Y\)
may be taken as small as desired in the prescribed order, so
both two-sphere metrics may be taken in any smooth neighborhood
of the round metric. In \eqref{eq:middle} the cometric is
\(rI+O(1)\) in each smooth norm, in angular coordinates. Thus
\((r/4)b_G\) approaches the unit round metric on \(S^3\),
since \(2\,d\widehat g\,\widehat g^{-1}\) uses twice the
ordinary unit-sphere speed.

For the real analytic conclusion fix one of these smooth strictly
positively curved metrics. Use the ordinary product splitting of
the cotangent bundle. Its inverse metric has the three prescribed
analytic diagonal blocks. Approximate the other blocks in \(C^2\)
by analytic tensors while keeping these three blocks fixed.
For an explicit approximation embed the three unit spheres in
their Euclidean spaces and extend the remaining blocks by
orthogonal tangent projection to matrices of scalar functions on
the product. Approximate the finitely many entries by finite sums
of products of spherical harmonics. These sums converge in \(C^2\)
for smooth functions. Indeed, by applying powers of the product
Laplacian we obtain convergence in any fixed Sobolev norm, and
Sobolev embedding gives the assertion. Project back to the tangent bundles and
symmetrize the matrix. All these operations are analytic and leave
the three fixed diagonal blocks unchanged. Although the
diffeomorphism \eqref{eq:physical} used to construct the smooth
metric need only be smooth, this approximation is carried out in
\((p,\widehat g,q_{\rm phys})\) on the standard analytic product.
The analytic target blocks there are given by \eqref{eq:base} and
\eqref{eq:middle}, independently of the choice of cutoff functions.
Positive definiteness
and strict positivity of sectional curvature are open in \(C^2\)
on a compact manifold, and inversion is continuous in that topology.
A sufficiently close approximation therefore gives the analytic
example and completes the proof.
\end{proof}

\subsection{Separate and joint projections}\label{sec:joint}

For clarity, a joint projection to two factors requires their
mixed block to be independent of the omitted coordinate, even if
the target is allowed an arbitrary metric. This fails here for
each of the three choices. First fix \(e>0\) and set \(\delta=0\).
The \(XY\) block in \eqref{eq:coupling} varies with \(O\) at
fixed \(p,q\). Formula \eqref{eq:physical} allows \(O\) to take
every value in \(\mathrm{SO}(3)\) by varying \(\widehat g\).

For the other two cases consider the \(XG\) block. At \(e=0\)
it depends only on \(p,\widehat g\), by pullback to the first
bundle. On inputs \(n\) and a spatial group covector \(w\) its
change at nonzero \(e\) is
\[
    -e\, n\cdot O\mathcal U_{h_Y}^{\,t}
                        H_{h_Y}^t\widehat O^t w .
\]
In fact the horizontal part on \(Y\) of the pulled-back group
covector is the negative of the last three factors applied to
\(w\), by \eqref{eq:lifted-velocity}. The correction
\eqref{eq:preserve} has a vertical slot on each side, so does
not enter this block. For \(\widehat g=1,\ p=e_1,\ n=w=e_3\),
the coefficient of \(e\) tends to
\(-\tfrac12 e_3\cdot\Pi_q e_3\) as the two sets of preliminary
parameters go to zero. It has different values at \(q=e_1,e_3\).
For the \(YG\) block take \(\widehat g=1,\ q=e_1\) and the
corresponding inputs \(e_3,e_3\). The coefficient now tends to
\(\tfrac23 e_3\cdot\Pi_p e_3\), with different values at
\(p=e_1,e_3\). These strict differences persist in the stated
order of choices, including for sufficiently small \(|\delta|\)
and under sufficiently close analytic approximation. This calculation
concerns the present family alone.

\paragraph{Verification of algebra.}
The accompanying file \texttt{Verify-three-projections.py} checks the
Jacobi cancellation \eqref{eq:weak}, the momentum polynomial
\eqref{eq:ratio}, the mixed block in
\eqref{eq:subspace}, the coefficients of the last square completion
and the scalar correction \eqref{eq:positive-residue}.
It verifies the column identities in \eqref{eq:baseweak} and
the round coefficients in \eqref{eq:remainder}. Independently of
\eqref{eq:inverse}, it differentiates the covariant metric in
product coordinates and evaluates the curvature using Christoffel
symbols. These checks of \eqref{eq:single-plane} use twelve rational
examples at \(h=0\) and the second Taylor coefficient in \(h\)
for the round model at each limiting speed, with \(T_{11}\)
omitted in the round model.

The program also checks \eqref{eq:identity} and
\eqref{eq:transfer} as polynomial identities. It differentiates
in parallel frames, taking \(n=e_3,\ p=e_1\) at the point and
reducing by \(q_1^2+q_2^2=1\). For the two bracket vectors \(u,v\)
it verifies \(u-v=R(T_X-T_Y)\) before replacing the difference
of their squared \(R^{-1}\) norms by
\((T_X-T_Y)\cdot(u+v)\). As a separate check, the program evaluates
both sides of \eqref{eq:identity} directly on 60 rational choices
of derivatives, including parallel and opposite normals. The
proof in Section~\ref{sec:shift} is independent of the program.
The program also evaluates the curvature directly from
Christoffel symbols in seven dimensions. Six local polynomial
metrics test \eqref{eq:second-coefficient} and the fixed-coupling
formula in Section~\ref{sec:fixed}. Five more local calculations
test \eqref{eq:identity} from the same starting point. A separate
symbolic calculation checks the normal data \eqref{eq:limiting-data}
and the rotation term \eqref{eq:pole}.

Finally, in four physical product charts the program compares
the round angular model with \eqref{eq:completion}, retaining the
finite-\(r\) bracket loss and omitting the separate momentum
correction. It tests the limiting longitudinal entries exactly
and checks the finite-coupling mixed block at
\(r=10^4,\ e=10^{-16}\) against this expression with absolute
tolerance \(10^{-7}\) in the quadratic coefficient. The arithmetic
in these comparisons is rational.

As a further comparison, the same four charts include a nonzero
rotation field on \(X\) and simultaneous motion in all eight
tilts and both directions of the comparison axis. At
\(e=1/7,1/13,-1/5,2/9\), respectively, the program compares
the full fixed-coupling formula of Section~\ref{sec:fixed}
with the Christoffel calculation in product coordinates,
using the corrected vertical block. These four comparisons are
exact. All the chart calculations use local data.
The estimates and the choices of parameters in the proof do not
depend on these finite tests.

\bigskip
\noindent
\begin{minipage}{\linewidth}
\pdfbookmark[1]{Author information}{author-info}
\hrule height 0.35pt
\vspace{9pt}
\raggedright
\textsc{Chongqing University of Technology}\par
\smallskip
\begin{tabular}{@{}l@{\hspace{1.5em}}l@{}}
Kefeng Liu & \href{mailto:kefengliu@cqut.edu.cn}{\texttt{kefengliu@cqut.edu.cn}}\\[2pt]
Hao Xu & \href{mailto:haoxu@cqut.edu.cn}{\texttt{haoxu@cqut.edu.cn}}
\end{tabular}
\end{minipage}
\end{document}